\documentclass[12pt,letterpaper,reqno]{amsart}
\usepackage[T1]{fontenc}
\usepackage{lmodern}
\usepackage{amsmath,amssymb,mathtools}
\usepackage{esint}
\usepackage[letterpaper,textwidth=448pt,textheight=652pt,centering,headsep=12pt]{geometry}
\usepackage[expansion=false]{microtype}
\usepackage[hidelinks,unicode]{hyperref}

\numberwithin{equation}{section}
\newtheorem{theorem}{Theorem}[section]
\newtheorem{proposition}[theorem]{Proposition}
\newtheorem{lemma}[theorem]{Lemma}
\newtheorem{corollary}[theorem]{Corollary}
\theoremstyle{definition}

\theoremstyle{remark}
\newtheorem{remark}[theorem]{Remark}

\newcommand{\RR}{\mathbb R}
\newcommand{\CC}{\mathbb C}
\newcommand{\SSph}{\mathbb S}
\newcommand{\HH}{\mathcal H}
\newcommand{\M}{\mathcal M}
\newcommand{\Ccal}{\mathcal C}
\newcommand{\Ecal}{\mathcal E}
\newcommand{\LL}{\mathcal L}

\newcommand{\Pcal}{\mathcal P}

\newcommand{\Hcal}{\mathcal H}
\newcommand{\Jcal}{\mathcal J}
\newcommand{\Id}{\mathrm{Id}}
\newcommand{\dd}{\mathrm d}
\newcommand{\Div}{\operatorname{div}}
\newcommand{\Tr}{\operatorname{Tr}}
\newcommand{\Mmass}{\mathbf M}
\newcommand{\restr}[1]{\big\vert_{#1}}
\newcommand{\avg}[1]{\left\langle #1\right\rangle}
\newcommand{\norm}[1]{\left\|#1\right\|}

\DeclareMathOperator{\spec}{spec}
\DeclareMathOperator{\spt}{spt}
\DeclareMathOperator{\Lip}{Lip}
\DeclareMathOperator{\HS}{HS}
\allowdisplaybreaks[2]

\newcommand{\mm}{\mu}
\newcommand{\ssph}{\mathbb S^2}

\newcommand{\ten}{\mathcal T}
\newcommand{\Def}{\mathfrak d}
\newcommand{\perpgrad}{\nabla_{\!w}^{\perp}}
\newcommand{\CT}{\mathcal V}
\newcommand{\dir}{\mathcal A}
\newcommand{\Sph}{\mathcal S}
\newcommand{\Lstar}{\mathrm{Lip}^*}

\newcommand{\sqrmean}[2]{\left(\fint_{#1}#2\right)^{1/2}}
\newcommand{\mdist}{\operatorname{dist}}

\DeclareMathOperator{\osc}{osc}
\newcommand{\mc}{\mathfrak M}

\title[Continuous harmonic extensions in the three-ball]
{Continuous harmonic extensions and the relaxed\\ Dirichlet energy in the three-ball}
\author{Hongzhe Tao}
\author{Junbao Zhou}
\author{Wenming Zou}
\address{Department of Mathematical Sciences, Tsinghua University,\newline
No.~1 Tsinghua Garden, Beijing 100084, People's Republic of China}
\email[Hongzhe Tao]{\href{mailto:taohz25@mails.tsinghua.edu.cn}{taohz25@mails.tsinghua.edu.cn}}
\email[Junbao Zhou]{\href{mailto:zjb23@mails.tsinghua.edu.cn}{zjb23@mails.tsinghua.edu.cn}}
\email[Wenming Zou]{\href{mailto:zou-wm@mail.tsinghua.edu.cn}{zou-wm@mail.tsinghua.edu.cn}}
\date{}
\hypersetup{pdftitle={Continuous harmonic extensions and the relaxed Dirichlet energy in the three-ball},
pdfauthor={Hongzhe Tao, Junbao Zhou, and Wenming Zou},
pdfsubject={Harmonic maps into the two-sphere and Brezis's Open Problems 4.1 and 4.2},
pdfkeywords={harmonic maps, minimal connections, relaxed Dirichlet energy}}
\begin{document}

\begin{abstract}
Let \(B\subset\RR^3\) be the unit ball. For every smooth map \(g:\partial B\to\ssph\) of degree zero, we prove the existence of an extension \(u\in C^\infty(\overline B;\ssph)\) satisfying
\begin{align*}
 -\Delta u&=|\nabla u|^2u\quad\text{in }B,\qquad
             u=g\quad\text{on }\partial B\,,\\
 \int_B|\nabla u|^2\,\dd x
   &=\min_{\substack{v\in H^1(B;\ssph)\cap C(\overline B;\ssph)\\
                    v|_{\partial B}=g}}\int_B|\nabla v|^2\,\dd x\,.
\end{align*}
We prove boundary regularity for relaxed minimizers and show that their interior tangent maps are constant, with nonzero tangent energy measures carried by lines of integer multiplicity. Mean-square polynomial approximation to every order characterizes interior regularity and holds at every point of positive density of a minimizing pair. We also exhibit families of smooth surjective traces, open in the uniform topology, for which the relaxed minimizer is unique and the continuous and Sobolev energy infima differ. These results resolve Brezis's Open Problems 4.1 and 4.2.
\end{abstract}

\maketitle

\section{Introduction}\label{sec:intro}

\subsection{The two Dirichlet problems}

Let \(B=B_1(0)\subset\RR^3\). A map \(g\in C^\infty(\partial B;\ssph)\)
extends continuously to \(\overline B\) precisely when \(\deg g=0\).
Such data also admit a smooth extension. In the mid-1980s Schoen asked
whether the degree condition suffices for a harmonic extension
that is continuous on \(\overline B\). In Brezis's formulation
\cite{Brezis}, Open Problem 4.1 asks for a continuous solution of
\begin{equation}\label{eq:main-D}
 \begin{cases}
 -\Delta u=|\nabla u|^2u &\text{in }B,\\
 |u|=1 &\text{in }B,\\
 u=g &\text{on }\partial B .
 \end{cases}
\end{equation}
Open Problem 4.2 asks whether the Dirichlet integral attains its
infimum among continuous Sobolev extensions. Throughout the paper
\(g\) is smooth with degree zero. We use the trace class
\[
 H^1_g=H^1_g(B;\ssph)
   =\{v\in H^1(B;\RR^3): |v|=1\ \text{a.e.},\ \Tr v=g\}
\]
and write
\begin{equation}\label{eq:intro-minimum}
 \begin{gathered}
 E(v)=\int_B|\nabla v|^2\,\dd x,\qquad
 \Ccal_g=H^1_g\cap C(\overline B;\ssph),\\
 m_{H^1}(g)=\min_{v\in H^1_g}E(v),\qquad
 m(g)=\inf_{v\in\Ccal_g}E(v).
 \end{gathered}
\end{equation}
A minimizer of \(m(g)\) satisfies the weak form of the harmonic
map equation for every \(\xi\in C_c^\infty(B;\RR^3)\),
\begin{equation}\label{eq:first}
 \int_B\nabla u:\nabla\xi\,\dd x
 =\int_B|\nabla u|^2u\cdot\xi\,\dd x .
\end{equation}
Thus the second problem implies the first. Theorem~\ref{thm:all-data}
gives a smooth extension that solves both problems for every such
\(g\), including surjective data.

\subsection{Singularities and relaxation}

The work of Schoen and Uhlenbeck~\cite{SU}, \cite{SUbd} gives smoothness
near a smooth boundary with smooth trace and at most isolated
interior singularities for Dirichlet minimizers in dimension
three. Brezis, Coron and Lieb~\cite{BCL} related the energy of
sphere-valued maps to the charges of point defects and the
lengths of connections between them. Positive and negative
charges can occur at distinct points even when \(\deg g=0\).

Hardt and Lin~\cite{HardtLin} gave smooth degree-zero data with
\[
                    m_{H^1}(g)<m(g).
\]
For such data every minimizer in \(H^1_g\) has an interior
singularity. Mazowiecka and Strzelecki~\cite{MazowieckaStrzelecki}
proved a density result for this strict inequality in the
\(W^{1,p}\) topology, \(1\le p<2\). Weak limits in \(H^1_g\)
preserve the sphere constraint and the trace. In minimizing over
\(\Ccal_g\), weak convergence can lose continuity as well as
Dirichlet energy. The strict inequality therefore makes it
necessary to analyze the continuous-class infimum directly.

The choice of variational class matters also for regularity of the
equation. Rivi\`ere~\cite{Riviere} constructed everywhere
discontinuous weakly harmonic maps into spheres. Evans~\cite{Evans}
proved partial regularity for stationary harmonic maps into spheres.
Lin~\cite{Lin} studied concentration for sequences of stationary
harmonic maps. Lin and Rivi\`ere~\cite{LinRiviere} proved energy
quantization for sphere targets and a ray balance for blow-downs of
entire stationary maps with bounded normalized energy. The
two-dimensional concentration studied by Sacks and
Uhlenbeck~\cite{SacksUhlenbeck} appears here on transverse disks.
Our local comparisons use the signed flux of the relaxed pair.

For the fixed-trace problem, Bethuel, Brezis and Coron~\cite{BBC}
identified the relaxation
\begin{equation}\label{eq:intro-relaxed}
 m(g)=\min_{v\in H^1_g}R_g(v),\qquad R_g(v)=E(v)+8\pi L_g(v).
\end{equation}
The minimal connection length \(L_g(v)\) accounts for the
distributional charge of \(v\) relative to the boundary trace.
For finitely many positive charges \(p_1,\ldots,p_k\) and
negative charges \(q_1,\ldots,q_k\), counted with multiplicity
and with no boundary charge, it takes the form
\[
               L_g(v)=\min_{\sigma\in\mathfrak S_k}
                            \sum_{j=1}^k|p_j-q_{\sigma(j)}|.
\]
The dual formula in Section~\ref{sec:prelim} defines \(L_g\)
before any isolation or finiteness of the defects is known.
The compactness theory of Cartesian currents developed by
Giaquinta, Modica and Sou\v{c}ek~\cite{GiaquintaSurvey}, \cite{GMS}
records both the limiting graph and the concentrated energy as a
map with an oriented connection.

Bethuel and Brezis~\cite{BethuelBrezis} studied the subcritical
energies
\[
                 E(v)+8\pi\lambda L_g(v),\qquad 0\le\lambda<1 .
\]
At the critical weight \(\lambda=1\), a degree-one conformal
sphere on a transverse slice and a unit connection have the
same cost per unit length. Giaquinta, Hong and Yin~\cite{GHY}
obtained a partially regular minimizer at this weight.
For axially symmetric maps, Hardt, Lin and Poon~\cite{HLP}
studied the structure of minimizers. Martinazzi~\cite{Martinazzi}
constructed examples with nonzero connection at higher axial
weights and prescribed outer annular data. Dai, Wang and
Wang~\cite{DWW} proved finiteness of the singular set for
signed meridional minimizers of weight \(k\ge2\), with continuous
\(H^1\) degree-zero trace in that class. Martinazzi and
Rivi\`ere~\cite{MR} asked about constancy of tangent maps and of
degree-zero homogeneous maps that locally minimize the relaxed
energy. In the tangent-pair formulation the signed connection
charge balances the angular degree.

\subsection{The local regularity question}

An interior blow-up may have a constant map even when the
rescaled energy has a nonzero limit. We work with a map \(u\)
and an oriented connection \(J\). The two components enter the
same flux condition. A local replacement fixes the trace of
\(u\) and the normal component of the total flux, including
on the end disks of a comparison cylinder. In particular
the flux of a shrinking sphere can converge to that of a unit
of connection.

Our local results classify the tangent pairs and characterize
regularity through mean-square polynomial approximation.
Proposition~\ref{prop:all-orders} provides the estimates of all
finite orders at every point of positive density.
Proposition~\ref{prop:common} gives convergence of the resulting
expansion on one ball and yields the analytic representative in
Theorem~\ref{thm:graph}.
Together with boundary regularity, these results give the global
smooth attainment theorem. Smoothness and degree zero are the
only assumptions on \(g\) in Theorem~\ref{thm:all-data}.

\subsection{Main results}\label{sec:main}

For a minimizer of \(R_g\), Proposition~\ref{prop:pair} supplies
an oriented connection from a fixed-trace recovery sequence.
For this minimizing pair \((u,J)\) put
\begin{equation}\label{eq:main-measure}
 \mm=|\nabla u|^2\,\dd x+8\pi\|J\|,\qquad
 \Theta(a)=\lim_{r\downarrow0}\frac{\mm(B_r(a))}{r},\qquad
 \Sigma=\{a\in B:\Theta(a)>0\}.
\end{equation}
Here \(\|J\|\) denotes the total variation measure. We call a point
regular for \(u\) if \(u\) agrees almost everywhere with a smooth map
on a neighborhood. This definition allows the connection to meet
that neighborhood.

For \(a\in B\) write \(u_{a,s}(x)=u(a+sx)\). Let \(P_{j,s}\)
be the orthogonal projection of \(u_{a,s}\) in \(L^2(B_1)\)
onto the \(\RR^3\)-valued polynomials of degree at most \(j\).
We suppress \(a\) in the notation for the projection. Put
\[
                 D_j(a,s)=\|u_{a,s}-P_{j,s}\|_{L^2(B_1)} .
\]
The projection \(P_{j,s}\) is scale dependent. The polynomial \(P_j\)
in \eqref{eq:jets} is fixed at \(a\) for all sufficiently small \(r\).

\begin{theorem}\label{thm:graph}
Let \((u,J)\) be a minimizing pair and \(a\in B\).
The following are equivalent.
\begin{enumerate}
\item The point \(a\) is regular for \(u\).
\item For every integer \(j\ge0\) there is an \(\RR^3\)-valued
polynomial \(P_j\) of degree at most \(j\) such that
\begin{equation}\label{eq:jets}
 \sqrmean{B_r(a)}{|u(x)-P_j(x-a)|^2\,\dd x}
                   \le C_j r^{j+1}\qquad (0<r<r_j).
\end{equation}
\item For an unbounded set of integers \(j\ge0\) there exist
\(c_j,s_j>0\) such that
\begin{equation}\label{eq:ratio}
       \|u_{a,s}-P_{j,s}\|_{L^1(B_1)}
                  \ge c_j D_j(a,s)\qquad (0<s<s_j).
\end{equation}
\end{enumerate}
In this case \(u\) is real analytic near \(a\). No uniformity in
the order \(j\) is assumed for the constants or radii.
\end{theorem}

Condition (3) controls concentration of the normalized remainder
on sets of small volume. Both conditions are intrinsic to the map
at \(a\).

For a measure \(\lambda\), \(F_\#\lambda\) is its push-forward under
\(F\), defined by \((F_\#\lambda)(A)=\lambda(F^{-1}(A))\) on Borel sets.
A tangent pair at \(a\) is a subsequential limit under
\(x\mapsto (x-a)/r\) as \(r\downarrow0\). The map is rescaled by
composition with the inverse change of variables, and the full flux
is pushed forward as a one-current. The rescaled energy measure is
\(r^{-1}(x\mapsto(x-a)/r)_\#\mm\). This convention assigns any lost
graph area to the limiting connection.

\begin{theorem}\label{thm:structure}
Let \((u,J)\) be as in Proposition~\ref{prop:pair} for any relaxed
minimizer \(u\).
\begin{enumerate}
 \item For some \(\rho>0\), \(u\) is smooth and \(J=0\) on
 \(\{x\in\overline B:\mdist(x,\partial B)<\rho\}\).
 \item At \(p\in B\) every tangent map is constant. If \(\Theta(p)=0\),
 the tangent connection vanishes, and \(u\) is smooth with \(J=0\)
 near \(p\). Otherwise every tangent connection is an oriented line
 \(\ell\) through \(0\), with integer multiplicity \(m\ge1\)
 independent of the sequence of scales. For every Borel set
 \(A\subset\RR^3\),
 \[
     \mm_\infty(A)=8\pi m\,\HH^1(A\cap\ell),\qquad \Theta(p)=16\pi m .
 \]
 Here \(\HH^1(A\cap\ell)\) is the length of \(A\cap\ell\).
\end{enumerate}
\end{theorem}

Let \(v_i\in C^\infty(\overline B;\ssph)\) have trace \(g\)
and satisfy \(E(v_i)\to m(g)\). Write \(\mc\) for the set of
weak star limits of subsequences of \(|\nabla v_i|^2\,\dd x\)
on \(\overline B\) and put
\begin{equation}\label{eq:defC}
 C_r(v)=\sup_{a\in\overline B}\frac1r
                   \int_{B_r(a)\cap B}|\nabla v|^2\,\dd x,\qquad
 q(\lambda)=\max_{a\in\overline B}\lim_{s\downarrow0}
                              \frac{\lambda(B_s(a))}{s}.
\end{equation}

\begin{theorem}\label{thm:main}
For every such sequence,
\begin{equation}\label{eq:two-limits}
 \begin{split}
 \lim_{r\downarrow0}\liminf_{i\to\infty} C_r(v_i)
       &=\min_{\lambda\in\mc}q(\lambda),\\
 \lim_{r\downarrow0}\limsup_{i\to\infty} C_r(v_i)
       &=\max_{\lambda\in\mc}q(\lambda).
 \end{split}
\end{equation}
Both quantities belong to \(16\pi\mathbb N_0\). For a fixed trace
\(g\) the following assertions are equivalent.
\begin{enumerate}
\item The infimum \(m(g)\) is attained in \(\Ccal_g\).
\item Some minimizing pair satisfies \eqref{eq:jets} at every point of
its positive-density set, or equivalently \eqref{eq:ratio} there.
\item Some smooth minimizing sequence satisfies
\[
       \lim_{r\downarrow0}\liminf_{i\to\infty} C_r(v_i)<16\pi .
\]
\item For some smooth minimizing sequence and some \(0<r<1\),
\[
       \liminf_{i\to\infty} C_r(v_i)+C_g r<16\pi ,
\]
where \(C_g\) is the constant in Lemma~\ref{lem:uniform}.
\end{enumerate}
If one of these conditions holds, there is a solution
\(u\in C^\infty(\overline B;\ssph)\) of \eqref{eq:main-D} with
\(E(u)=m(g)\).
\end{theorem}

In \eqref{eq:two-limits} the radius is fixed as \(i\to\infty\),
and the maximizing center can move with \(i\).
The threshold \(16\pi\) is the density of a multiplicity-one line
in \eqref{eq:main-measure}. The last condition in the theorem
uses a single radius with a trace-dependent correction.

The universal attainment statement also admits a reduction to a
class of analytic traces.

\begin{theorem}\label{thm:reduce}
For smooth degree-zero data on the unit ball, the following universal
assertions are equivalent.
\begin{enumerate}
 \item The infimum \(m(g)\) is attained in \(\Ccal_g\) for every \(g\).
 \item Every relaxed minimizer for every \(g\) is smooth on \(\overline B\).
 \item The infimum \(m(g)\) is attained for every real-analytic \(g\)
 with \(m_{H^1}(g)<m(g)\) and a unique relaxed minimizer.
\end{enumerate}
For an individual trace, \(m_{H^1}(g)=m(g)\) implies that every relaxed
minimizer is smooth on \(\overline B\).
\end{theorem}

The next result gives a quantitative uniqueness estimate for a
family of boundary values. We use the notation
\[
 w=x_1+ix_2,\qquad z=x_3,\qquad D_r=\{w\in\CC: |w|<r\}
\]
and the oriented stereographic coordinate
\[
 \Sph(a)=\frac{(2\Re a,2\Im a,1-|a|^2)}{1+|a|^2},\qquad
 \Sph(\infty)=-e_3 .
\]
Here \(\Re a\) and \(\Im a\) are the real and imaginary parts of
\(a\in\CC\).
Holomorphicity of a sphere-valued map on a plane domain is understood
with respect to this chart.

\begin{theorem}\label{thm:open}
Let \(H\) be holomorphic into \(\ssph\) on a neighborhood of
\(\overline{D_1}\), \(U(w,z)=H(w)\) and \(g=\Tr U\). There exist
\(c,\delta>0\) depending only on \(U\) such that each
\(f\in C^\infty(\partial B;\ssph)\) with \(\|f-g\|_\infty<\delta\)
admits an extension \(U_f\in C^\infty(\overline B;\ssph)\) satisfying
\begin{equation}\label{eq:main-gap-ineq}
 R_f(v)-E(U_f)
 \ \ge\ c\big(\norm{\nabla(v-U_f)}_2^2+8\pi L_f(v)\big)
 \qquad\text{for every }v\in H^1_f(B;\SSph^2).
\end{equation}
In particular, \(U_f\) is the unique relaxed minimizer and realizes
\(m(f)\). If \(m_{H^1}(g)<m(g)\), then \(m_{H^1}(f)<m(f)\) after decreasing
\(\delta\).
\end{theorem}

The size of the neighborhood depends on \(U\) through the uniform
stability estimate, and is independent of the tangential derivatives
of \(f\). Diebou Yomgne and Koch~\cite{DiebouKoch} studied
uniform Dirichlet perturbations of strictly stable harmonic maps.

\begin{corollary}\label{cor:examples}
Given distinct \(a_1,\ldots,a_N\in D_1\), \(N\ge2\), there exists a
rational function \(F\) whose zeros in \(\overline{D_1}\) are precisely
the \(a_j\), all simple, such that the traces
\[
 g_\varepsilon=\Tr U_\varepsilon,\qquad
 U_\varepsilon(w,z)=\Sph(F(w)/\varepsilon)
\]
are smooth, surjective and of degree zero. For
\(\ell_j=\{(a_j,z):|z|<\sqrt{1-|a_j|^2}\}\) and \(\varepsilon\downarrow0\),
\begin{gather}
 m_{H^1}(g_\varepsilon)=O_F(\varepsilon),\qquad
 m(g_\varepsilon)\longrightarrow
  16\pi\sum_{j=1}^N\sqrt{1-|a_j|^2}, \label{eq:strict-gap-limit}\\
 |\nabla U_\varepsilon|^2\,\dd x\rightharpoonup
  8\pi\sum_{j=1}^N\HH^1\restr{\ell_j} .\label{eq:chord-limit}
\end{gather}
For each sufficiently small fixed \(\varepsilon\), all sufficiently
uniformly close smooth traces \(f\) are surjective, satisfy
\(m_{H^1}(f)<m(f)\) and obey the conclusion of Theorem~\ref{thm:open}.
\end{corollary}

The limiting chords in \eqref{eq:chord-limit} can be prescribed
through their projections \(a_j\). Each sufficiently small fixed
\(\varepsilon\) gives a uniform neighborhood of surjective traces
with a unique relaxed minimizer and a strict energy gap.

For arbitrary smooth degree-zero data we obtain the following
attainment theorem.

\begin{theorem}\label{thm:all-data}
For every smooth \(g:\partial B\to\ssph\) of degree zero, there is
a map \(u\in C^\infty(\overline B;\ssph)\) of trace \(g\) such that
\[
       E(u)=\min_{v\in\Ccal_g}E(v),\qquad
       -\Delta u=|\nabla u|^2u\quad\text{in }B .
\]
\end{theorem}

\subsection{Notation and organization}

We write \(B_r(a)\) for a Euclidean ball, \(B_r=B_r(0)\) and
\(D_r\) for a horizontal disk. The measures \(\LL^k\) and \(\HH^k\)
denote Lebesgue and Hausdorff measure. For a measure \(\lambda\)
we denote its support by \(\spt\lambda\) and its restriction to a
Borel set \(A\) by \(\lambda\restr{A}\), so that
\[
   (\lambda\restr{A})(F)=\lambda(F\cap A)
   \qquad\text{for every Borel set }F .
\]
We write
\[
 \begin{gathered}
 \fint_A f\,\dd x=\frac{1}{|A|}\int_A f\,\dd x,\qquad
 \fint_0^{2\pi} h(\beta)\,\dd\beta
      =\frac{1}{2\pi}\int_0^{2\pi} h(\beta)\,\dd\beta,\\
 X\lesssim Y\ \Longleftrightarrow\ X\le CY,\qquad
 X\asymp Y\ \Longleftrightarrow\ X\lesssim Y\lesssim X .
 \end{gathered}
\]
The constant \(C\) may vary from line to line. Subscripts record
dependence on fixed parameters. The symbol \(N\) denotes the north
pole when used as a target point.

The unit point mass at \(p\) is denoted by \(\delta_p\), so
\(\delta_p(\phi)=\phi(p)\).

For real matrices \(A,B\) of the same size, write
\(A:B=\sum_{i,j}A_{ij}B_{ij}\) for their Frobenius inner product.
For \(a,b,c\in\RR^3\), \(a\times b\) is the Euclidean cross product
oriented by \(e_1\times e_2=e_3\), so
\((a\times b)\cdot c=\det(a,b,c)\).
For vector fields \(U,V\), take \(U\times\nabla V\) column by column.
Its \(j\)-th column is \(U\times\partial_j V\), and
\[
 \Div(U\times\nabla V)=\sum_{j=1}^3\partial_j(U\times\partial_j V).
\]

Sections~\ref{sec:prelim} and~\ref{sec:boundary} establish comparison for
pairs and boundary regularity. Sections~\ref{sec:tangents}
and~\ref{sec:cones} classify interior tangent pairs.
Sections~\ref{sec:flat}--\ref{sec:radius} prove the polynomial regularity
criterion, and Section~\ref{sec:reduction} proves the required estimates
at every order and deduces smooth attainment. Section~\ref{sec:attainment}
proves stability near holomorphic traces. Section~\ref{sec:multiplicity}
compares angular fillings at different multiplicities. For the
log-epiperimetric inequality for ordinary harmonic maps see
Caniato and Parise~\cite{CaniatoParise}.

\section{Relaxation and comparison}\label{sec:prelim}

Local comparisons must account for both the map and the connection.
The sum of their normal fluxes is the boundary functional used when
two pairs are joined.

\subsection{The first variation and the boundary functional}

Let \(u\) attain \(m(g)\) in \(\Ccal_g\). Given
\(\xi\in C_c^\infty(B;\RR^3)\), the normalized perturbation
\(u_t=(u+t\xi)/|u+t\xi|\) belongs to \(\Ccal_g\) for
\(|t|\|\xi\|_\infty<1\). Minimality and \(u\cdot\partial_i u=0\) give
\[
 0=\tfrac12 \frac{\dd}{\dd t} E(u_t)\big|_{t=0}
   =\int_B\nabla u:\nabla(\xi-(u\cdot\xi)u)\,\dd x
   =\int_B(\nabla u:\nabla\xi-|\nabla u|^2u\cdot\xi)\,\dd x .
\]
This proves \eqref{eq:first}. For a sphere-valued Sobolev map \(v\) write
\[
 D_j(v)=v\cdot(\partial_kv\times\partial_l v)
 \quad ((j,k,l)\text{ cyclic}),\qquad \int_{\ssph}\omega=4\pi ,
\]
where \(\omega\) is the oriented area form. For a differential form
\(\alpha\), \(F^*\alpha\) denotes its pullback by \(F\). In particular,
\[
 (g^*\omega)_x(\xi,\zeta)=\omega_{g(x)}(dg_x\xi,dg_x\zeta)
       \qquad(\xi,\zeta\in T_x\partial B).
\]
On forms, \(\dd\) is the exterior derivative.
The fixed-trace relaxation formula of Bethuel, Brezis and Coron~\cite{BBC}, in the normalization of Brezis~\cite{Brezis}, reads
\begin{equation}\label{eq:relaxation}
 \begin{split}
 m(g)&=\min_{v\in H^1_g(B;\SSph^2)}R_g(v),\\
 4\pi L_g(v)&=\sup_{\norm{\nabla\phi}_\infty\le1}
 \left|\int_{\partial B}\phi\,g^*\omega-
           \int_B D(v)\cdot\nabla\phi\,\dd x\right|.
 \end{split}
\end{equation}
It suffices to test smooth functions on \(\overline B\). The formula
also gives a continuous fixed-trace recovery sequence for any
\(v\in H^1_g\), weakly convergent to \(v\) with energy tending to
\(R_g(v)\).

For a finite vector measure \(J\) on \(\overline B\), put
\(\Pcal(v,J)=D(v)\,\dd x+4\pi J\). The normal flux of this measure
must agree with the area form of the boundary map. In weak form,
the full trace condition is
\begin{equation}\label{eq:full-trace}
 \int_{\overline B}\nabla\phi\cdot\dd\Pcal(v,J)
       =\int_{\partial B}\phi\, g^*\omega .
\end{equation}
The total variation \(\Mmass(J)=\|J\|(\overline B)\) enters the
cost of the pair. The dual formula in \eqref{eq:relaxation} and
\eqref{eq:full-trace} give, also for real vector measures,
\[
 m(g)\le R_g(v)\le E(v)+8\pi\Mmass(J).
\]
For a sphere trace \(f\in H^1(\ssph;\ssph)\) and an integer
zero-current \(S\), \(S(\phi)\) denotes the action on a scalar test
function, so \(S(1)\) is its total signed weight. When
\(\deg f+S(1)=0\), define the least cost with the corresponding normal
flux by
\begin{equation}\label{eq:angular-inf}
  \Hcal(f,S)=\inf\big\{E(v)+8\pi\Mmass(K):
              \Tr v=f,\ \Pcal(v,K)(\nabla\phi)=\sigma_{f,S}(\phi)\big\},
\end{equation}
where the equality is for every smooth \(\phi\), and
\(\sigma_{f,S}(\phi)=\int_{\partial B}\phi\,f^*\omega+4\pi S(\phi)\).
Here \(K\) may be a finite vector measure. For a surface map \(f\),
\(df\) is its tangential differential and \(\|df\|_2^2
=\int |df|^2\,\dd A\), with the area measure of the surface.
On \(\ssph\) this integral is denoted by \(E_{\ssph}(f)\).
The conical extension and the radial connection have cost \(E_{\ssph}(f)+8\pi\Mmass(S)\).

Write \([\ssph]\) for the integration current over the oriented
target sphere, \([\ssph](\beta)=\int_{\ssph}\beta\) on two-forms.
The product \(J\times[\ssph]\) carries this sphere fibre over the
oriented connection \(J\).

\begin{proposition}\label{prop:pair}
Each relaxed minimizer \(u\) admits an integer rectifiable \(J\) on the
closed ball that satisfies \eqref{eq:full-trace} and
\(\Mmass(J)=L_g(u)\). The graph of \(u\) with the vertical current
\(J\times[\SSph^2]\), continued by a fixed smooth exterior extension of
\(g\), is a local limit of graph currents. The energy measures of a
recovery subsequence converge to \(\mm\) on the closed ball.
\end{proposition}

\begin{proof}
Apply the fixed-exterior representation and recovery theorems
of Giaquinta, Modica and Sou\v{c}ek~\cite{GMSDirichlet} on a ball
larger than \(B\). They give a closed current
\(G_u+J\times[\ssph]\) with \(\Mmass(J)=L_g(u)\) and smooth
recovery with the same exterior. Multiply their energy measures
by two and subtract the fixed exterior contribution to obtain
convergence to \(\mm\) on \(\overline B\).
Testing graph convergence on \(\xi(x)\wedge\omega\) gives
\(D(v_i)\,\dd x\rightharpoonup\Pcal(u,J)\). Taking
\(\xi=\dd\phi\) in closedness and applying Stokes on the prescribed
exterior gives \eqref{eq:full-trace}.

For a minimizing sequence in \(\Ccal_g\), fix a cluster measure and
pass to a weak \(H^1\) limit along its subsequence. The strong
approximation below permits smooth fixed-exterior graphs with
\(H^1\) error \(o(1)\), preserving the energy cluster. Cartesian
compactness~\cite{GMS} gives a limit of the same form. The inequalities
\[
 m(g)\le E(u)+8\pi\Mmass(J)\le\lim_i E(v_i)=m(g)
\]
give energy convergence. The energy-measure theorem
in~\cite{GMSDirichlet} therefore identifies the limit as \(\mm\).
\end{proof}

Two consequences of the current representation will be used below.
A continuous fixed-trace map has closed graph after exterior
continuation, by local mollification and projection. Smooth
fixed-exterior recovery of that graph~\cite{GMSDirichlet} is strong
in \(H^1\), since its Dirichlet energies converge without a vertical
term. Also, a mean-zero target factor satisfies
\[
 \int_{\ssph}b\,\omega=0
 \quad\Longrightarrow\quad b\,\omega=\dd\beta,\qquad
 v^*(b\,\omega)=\dd(v^*\beta).
\]
The pullback identity follows by strong ambient \(H^1\) approximation
after extending \(\beta\)~\cite{GMS}.

A pair from Proposition~\ref{prop:pair} minimizes among all replacements
which preserve the graph trace and the full flux. The following
rotation formula is useful for such replacements. If \(A\) is a smooth
rotation field and \(A^{-1}\partial_i A=a_i\times\cdot\), then
\begin{equation}\label{eq:exact-rotation}
 (Av)^*\omega-v^*\omega
     =-\dd\left(\sum_i(a_i\cdot v)\,\dd x_i\right).
\end{equation}
Here \(\dd x_i\) are the coordinate one-forms, and \(a_i\times\cdot\)
acts by \(q\mapsto a_i\times q\).
Indeed, writing \(v_i=\partial_i v\), the \(ij\)-component is
\[
 a_i\cdot v_j-a_j\cdot v_i+(a_i\times a_j)\cdot v
   =\partial_j(a_i\cdot v)-\partial_i(a_j\cdot v)
\]
by \(\partial_i a_j-\partial_j a_i+a_i\times a_j=0\).
This holds distributionally for \(v\in H^1\).
For equal traces, the difference of the one-forms extends by zero
in \(H^1\), so rotations preserve full flux matching.

We will also use the exact fixed-trace equality
\begin{equation}\label{eq:length-invariance}
 L_f(Aw)=L_g(w),\qquad A|_{\partial B}g=f .
\end{equation}
By \eqref{eq:exact-rotation} and Stokes,
\[
 \int_B (D(Aw)-D(w))\cdot\nabla\phi\,\dd x
     =\int_{\partial B}\phi(f^*\omega-g^*\omega).
\]
Thus the two residuals in \eqref{eq:relaxation} agree on every test,
which proves \eqref{eq:length-invariance}.

\subsection{Slicing and a shell comparison}\label{subsec:shell}

A spherical shell joins the map traces of two pairs, and a vector
measure can correct the mismatch in their normal fluxes. In a
half-ball we extend the maps by their common constant on the lower
half-ball and slice on the full sphere. This includes any connection
on the flat face.

Let \(\rho=|x|\), \(n=x/|x|\) away from zero. The connection
slice \(\langle J,\rho,s\rangle\) is the signed zero-current on
\(\partial B_s\) for almost every \(s\). For a rectifiable connection
\(J=m\,t\,\HH^1\restr{\Gamma}\) with multiplicity \(m\) and unit
orientation \(t\), it is
\[
 \langle J,\rho,s\rangle
   =\sum_{x\in\Gamma\cap\partial B_s}
        m(x)\operatorname{sgn}(t(x)\cdot n(x))\,\delta_x .
\]
The graph contributes the normal density \(D(u)\cdot n\) against
surface area. If \(\Div\Pcal=0\), the signed normal trace on
almost every radius \(s\), transported to the unit sphere, is
\begin{equation}\label{eq:trace-slice}
 F_s=(x\mapsto x/s)_\#
        \big((D(u)\cdot n)\HH^2\restr{\partial B_s}+
                       4\pi\langle J,\rho,s\rangle\big).
\end{equation}
To verify \eqref{eq:trace-slice}, test across the plane with a smooth
radial truncation of \(\phi\).
Coarea, with signed slices, gives for a.e. \(s\)
\[
 \int_{B_s}\nabla\phi\cdot\dd\Pcal=F_s(\phi(s\,\cdot)),\qquad F_s(1)=0 .
\]
In particular the equator contributes no extra term. For
\(I\Subset(0,\infty)\), insert \(\chi(\rho)\psi(n)\),
\(\chi\in C_c^\infty(I)\), \(\psi\in C^\infty(\ssph)\), and put
\(\Pcal_{\tan}=(\Id-n\otimes n)\Pcal\). Then
\begin{equation}\label{eq:slice-BV}
 \big|D_s(F_s(\psi))\big|(I)
 \le\|\nabla_{\ssph}\psi\|_\infty
       \int_{\{\rho\in I\}}\rho^{-1}\,\dd|\Pcal_{\tan}| .
\end{equation}

For a radius \(s\) in a compact subinterval of \((0,\infty)\) and
\(0<d<s/2\), two \(H^1\) sphere traces \(f,h\) can be joined on the
shell \(s-d<\rho<s\) by a sphere-valued \(H^1\) map \(W\) with
\begin{equation}\label{eq:shell-energy}
 E(W)\le C d\big(\norm{df}_2^2+\norm{dh}_2^2\big)
           + C d^{-1}\norm{f-h}_2^2.
\end{equation}
Here \(E(W)\) is the energy on the shell. Affine radial
interpolation gives an ambient map \(Z\) with the energy bound
on the right of \eqref{eq:shell-energy}. The trace-preserving
projection of Hardt, Kinderlehrer and Lin~\cite{HardtKinderlehrerLin}
gives \(E(W)\le C E(Z)\). For half-balls use the constant
continuation below the plane, which the projection fixes.

Retain the exterior pair on \(\rho>s\). Place an inner pair with
trace \(h\) and angular flux \(F\) at \(\rho=s-d\). For the shell
map \(W\), adding the two boundary functionals leaves the residual
\begin{equation}\label{eq:residual}
  F_s\big(\phi(s\,\cdot)\big)-F\big(\phi((s-d)\,\cdot)\big)
                   -\int_{\mathrm{shell}}D(W)\cdot\nabla\phi\,\dd x .
\end{equation}
Write \(\mathcal R(\phi)\) for \eqref{eq:residual} on the closed
ball or half-ball. Hahn--Banach and Riesz representation give
\[
 |\mathcal R(\phi)|\le A\|\nabla\phi\|_\infty
 \quad\Longrightarrow\quad
 \mathcal R(\phi)=4\pi J_{\rm res}(\nabla\phi),\qquad
 4\pi\Mmass(J_{\rm res})\le A .
\]
If \(F_s\rightharpoonup F\) with bounded variations, Arzel\`a--Ascoli
gives uniform convergence on the normalized unit Lipschitz class. In
\eqref{eq:residual} the change of radius costs \(O(d)\|\nabla\phi\|_\infty\),
and the graph term costs at most \(\tfrac12 E(W)\|\nabla\phi\|_\infty\).
Consequently
\[
 4\pi\Mmass(J_{\rm res})\le O(d)+o(1)+\tfrac12 E(W),\qquad
 E(W)+8\pi\Mmass(J_{\rm res})\le 2E(W)+O(d)+o(1).
\]
For a constant inner graph the outer normal flux can also be
estimated directly in the dual Lipschitz norm. The correction
\(J_{\rm res}\) may be real-valued by \eqref{eq:relaxation}.

\section{Boundary regularity in the ball}\label{sec:boundary}

Small scaled energy excludes the connection and gives regularity.
At the boundary, a first blow-up leaves a possible line in the
tangent plane. The moment of the energy in the inward direction
will exclude that possibility.

\subsection{First variations and small energy}

For a Euclidean pair let
\begin{equation}\label{eq:stress}
 \dd\mathcal G_{ij}
   =\big(|\nabla u|^2\delta_{ij}
            -2\partial_i u\cdot\partial_j u\big)\dd x
       +8\pi\,t_i t_j\,\dd\|J\| ,
 \qquad
 \operatorname{tr}\mathcal G=\mm ,
\end{equation}
where \(t\) is the unit orientation of the connection. For a
variation field \(X\), \(DX=(\partial_j X_i)_{i,j=1}^3\) and the
matrix contraction extends to the stress measure by
\[
 DX:\dd\mathcal G=\sum_{i,j=1}^3(\partial_j X_i)\,\dd\mathcal G_{ij}.
\]
For the simultaneous domain variation of the graph and connection,
\(\int DX:\dd\mathcal G=0\) in the interior~\cite{GMSDirichlet}.
The radial dissipation measure is
\begin{equation}\label{eq:radial-diss}
 \dd\gamma=2|\partial_\rho u|^2\dd x+
                   8\pi(1-|t\cdot n|^2)\dd\|J\|,
 \qquad n=x/|x|.
\end{equation}
The interior monotonicity identity~\cite{GMSDirichlet} follows by
testing with \(X=x\varphi(\rho)\). In distributions,
\(D(\mm(B_r)/r)=r^{-1}\rho_\#\gamma\), with open-ball values
at exceptional radii.

Flatten \(\partial B\) at \(p\) by a smooth chart with isometric
differential at \(p\). Rotate \(g\) to a constant and extend by
that constant below the plane. The chart and rotation act on the
continued Cartesian current, preserving the oriented sphere
factor of the connection. Closedness follows from the exterior
extension and \eqref{eq:exact-rotation}.
Write \(w,I\) for the new pair and \(\mm,\mathcal G,\gamma\) for
its Euclidean measures. The transformed graph density is
\[
 a^{ij}(y)\,
  \big(\partial_iw+C_i(y)w\big)\cdot
  \big(\partial_j w+C_j(y)w\big),\qquad
 a(0)=\Id,
\]
where the coefficients and their necessary derivatives are smooth
and bounded. The line length has the associated smooth metric.
Write \(B_s^+=B_s\cap\{y_3>0\}\) in the flattened coordinates \(y\).
Testing the physical cost with a field \(X\) supported in \(B_s\)
changes the Euclidean first variation by at most
\begin{equation}\label{eq:chart-error}
 C\int (s|DX|+|X|)\,\dd\mm+
 C\int_{B_s^+} (|\nabla w|+1)(|DX|+|X|)\,\dd y .
\end{equation}
Indeed \(a-\Id=O(s)\), \(Da,C_i,DC_i=O(1)\), and the line metric
has the same first-order control. Push forward the continued pair,
including the part of \(I\) on the plane. Fill the new layer by the
constant map. After subtracting the energy density of the constant
extension, this layer has zero cost. Let \(E_{\rm pair}\) denote the
physical graph energy plus \(8\pi\) times the physical connection
length. Its first variation under the deformation generated by \(X\)
is denoted by \(\delta E_{\rm pair}(X)\). It satisfies
\[
    X_3=0\ \Longrightarrow\ \delta E_{\rm pair}(X)=0,\qquad
  X_3\ge0\ \Longrightarrow\ \delta E_{\rm pair}(X)\ge0,
\]
where the conditions on \(X_3\) refer to its trace.

For a nonnegative, nonincreasing smooth cutoff \(\varphi\)
equal to one on \([0,1/2]\) and zero on \([1,\infty)\), put
\(M_\varphi(r)=\int\varphi(\rho/r)\,\dd\mm\). A tangential
radial test and \(|\nabla w|\le r|\nabla w|^2+C/r\) in
\eqref{eq:chart-error} give
\begin{equation}\label{eq:bd-monotone}
 \left|M_\varphi-rM_\varphi'
           +\int -(\rho/r)\varphi'(\rho/r)\,\dd\gamma\right|
              \le C(rM_\varphi+r^2M_\varphi'+r^2).
\end{equation}
In particular \(e^{Cr}(1+M_\varphi(r)/r)\) is nondecreasing
for a suitable \(C\). It also follows by integration that
\begin{equation}\label{eq:bd-diss}
 \mm(B_r)\le C_p r,\qquad
         \int_{B_{r_0}}\rho^{-1}\,\dd\gamma<\infty
\end{equation}
on a small fixed neighborhood. For the second conclusion, integrate
the inequality for \((M_\varphi/r)'\) and use Tonelli in the
dissipation term, where
\(\int_0^{r_0}r^{-2}[-(\rho/r)\varphi'(\rho/r)]\,\dd r\)
is comparable to \(1/\rho\) at small \(\rho\).
The almost-monotonic estimate can be used at any nearby boundary
center with uniform chart bounds.

\begin{lemma}\label{lem:epsilon}
There exist \(\varepsilon_0,r_0>0\) and \(\vartheta\in(0,1)\) such that, for a minimizing pair in an interior ball or a flattened boundary half-ball,
\[
 0<s<r_0,\qquad s^{-1}\mm(B_s)<\varepsilon_0
 \quad\Longrightarrow\quad u\in C^\infty(B_{\vartheta s}),\qquad \|J\|(B_{\vartheta s})=0.
\]
At the boundary the hypothesis uses the continued pair, and the conclusion concerns the upper half-ball up to its flat face. The thresholds and the scaled interior estimates are uniform under fixed smooth bounds on the chart and the trace.
\end{lemma}

\begin{proof}
In the interior, the small-energy result for Cartesian minimizers
in~\cite{GMSDirichlet} removes the connection and gives ordinary
Dirichlet minimality in a smaller ball. Schoen and
Uhlenbeck's H\"older estimate~\cite{SU} and the scalar ratio equations
below bound the rescaled gradient on a smaller ball. The Bochner
inequality and the mean-value estimate there give
\(\sup|\nabla u|^2\le C r^{-3}\mm(B_r)\) on a fixed fraction of \(B_r\).

At the boundary let \(r\) be the initial radius. For
\(y\in B_{\vartheta r}\) and small \(\vartheta>0\),
\eqref{eq:bd-monotone} and interior monotonicity give
\[
 \sup_{0<s<\vartheta r}s^{-1}\mm(B_s(y))
      \le C\big(r^{-1}\mm(B_r)+r\big)<16\pi
\]
after reducing the thresholds. Near the boundary, compare first
with balls centered at the closest boundary point, then apply
interior monotonicity below the distance to the boundary.
Integer rectifiability gives
\[
 \liminf_{s\downarrow0}s^{-1}\mm(B_s(y))\ge16\pi
         \quad\text{for }\|J\|\text{-a.e. }y .
\]
Hence \(J=0\) in the smaller ball. We may decrease \(\vartheta\)
further in the regularity argument.

At a good radius \(s\) let \(f=w(s\,\cdot)\) on the upper hemisphere, with flat trace \(c\). Extend \(f-c\) oddly, add \(c\), and write \(V\) for the Poisson extension of \(\widehat f\). Then \(|\widehat f|\ge1\) and \(\|d\widehat f\|_2^2=2\|df\|_2^2\). With \(P_x\) the normalized Poisson measure in unit coordinates and \(\bar f_x\) the average over the cap of radius \(1-|x|\) centered in the direction of \(x\),
\[
 1-|V(x)|^2\le\int|\widehat f-V(x)|^2\,\dd P_x
 \le\int|\widehat f-\bar f_x|^2\,\dd P_x
 \le C\sum_{j\ge0}2^{-j}(1+j)^2\|d\widehat f\|_2^2 .
\]
The last estimate uses Poincar\'e on the successive doubled caps and the Poisson kernel bound on their differences.
Oddness of \(V-c\) gives the constant value \(c\) on the plane.
The harmonic extension of a mode of degree \(l\ge1\) has energy \(sl\) times its squared angular norm. Thus
\[
 E(V;B_s^+)=\tfrac12E(V;B_s)
 \le \tfrac s4\|d\widehat f\|_2^2,\qquad
 E(V/|V|;B_s^+)\le(\tfrac12+o(1))s\|df\|_2^2
\]
as \(\|df\|_2\to0\). The normalized graph has no charge. Its spherical
normal trace is that of \(f\), by strong \(H^1\) convergence of
the radial traces of the Poisson extension and composition with
normalization. The flat trace is constant and has zero area
form. Since \(I=0\) in the region, this graph comparison preserves
the full flux.

Put \(A(s)=\int_{B_s^+}|\nabla w|^2\). Young's inequality
bounds the metric and mixed errors by a small multiple of the
energy plus \(Cs^3\). When \(A'(s)\) is small, so is the angular energy of the trace,
and the normalized Poisson graph gives the comparison. For larger
\(A'(s)\), the smallness of \(A(s)/s\) already bounds \(A(s)\)
by \(\tfrac23 sA'(s)\). Thus for a.e. \(s\),
\[
 A(s)\le\tfrac23 sA'(s)+Cs^3
 \quad\Longrightarrow\quad (s^{-3/2}A(s))'\ge-C s^{1/2}
 \quad\Longrightarrow\quad A(s)\le C s^{3/2}.
\]
For \(d=\mdist(x,\partial B)\) compare with a boundary half-ball
at scale \(d\), then apply the interior estimate below that scale.
Uniformly on a smaller chart,
\[
 \int_{B_s(x)\cap B}|\nabla u(y)|^2\,\dd y\le Cs^{3/2}
 \quad\Longrightarrow\quad u\in C^{0,1/4}
\]
by Morrey's inequality. Compactly supported target rotations give
\(\Div(u\times\nabla u)=0\). In a cap where \(u^3>0\), set
\(q_i=u^i/u^3\), \(i=1,2\). The components of the conservation
law give
\[
 \Div\big((u^3)^2\nabla q_i\big)=0.
\]
These uniformly elliptic scalar equations, with the smooth ratio
traces on the boundary, give the asserted smoothness and scaled
bounds by Schauder estimates and elliptic bootstrapping.
\end{proof}

\subsection{Tangents at the boundary}

The inward first variation identifies the support of the limiting
energy. Once the support lies in the plane, spherical slicing
reduces the comparison to matching the signed endpoints of radial
connections.

\begin{lemma}\label{lem:bd-tangent}
At a boundary point \(p\) with no zero-density subsequence, every
sequence of scales admits a subsequence with
\[
 \mm_i\rightharpoonup8\pi m\,\HH^1\restr{\ell},\qquad
 m\in\mathbb N,\quad m\ge1,\quad \ell\subset T_p\partial B .
\]
Here \(\ell\) is a line through the origin. The maps converge locally
smoothly to \(g(p)\) off \(\ell\), up to the tangent plane.
\end{lemma}

\begin{proof}
In the flattened chart let \(\mm_i\rightharpoonup\mm_0\).
For every fixed annulus \(A\), \eqref{eq:bd-diss} gives
\(\sup_i\mm_i(A)<\infty\) and \(\gamma_i(A)\to0\). Take
\(X=e_3\chi(\rho)\) with \(\chi\ge0,\ \chi'\le0,\ \spt\chi'\subset A\).
The chart errors vanish, and Cauchy--Schwarz bounds the radial
error by \(C_\chi\sqrt{\mm_i(A)\gamma_i(A)}\). Hence
\[
 0\le\int\chi'(\rho)\frac{y_3}{\rho}\,\dd\mm_0\le0
 \quad\Longrightarrow\quad \spt\mm_0\subset\{y_3=0\}.
\]
The weak limit has zero energy above the plane and trace \(c\).
Testing with \(X=y\psi(y)\) gives
\[
 \int(\psi+y\cdot\nabla\psi)\,\dd\mm_0=0,\qquad
 \dd\mm_0=\dd\rho\,\dd\lambda(n),
\]
with \(\lambda\) supported on the equator. Linear growth excludes
an atom at zero.

The continued Cartesian currents have locally bounded mass.
By Cartesian compactness~\cite{GMS} their limit has flux \(4\pi K\)
with \(K\) integer rectifiable. On \(A\), \eqref{eq:radial-diss} gives
\[
 |\Pcal_{i,\tan}|(A)\le C\sqrt{\mm_i(A)\gamma_i(A)}\to0 .
\]
Thus \(K\) is radial. Closedness tested with \(\chi(\rho)\psi(n)\),
slicing and \(2|\Pcal_i|\le\mm_i\) yield
\[
 K=n\,\dd\rho\,S(\dd n),\qquad S(1)=0,\qquad 8\pi\|K\|\le\mm_0 ,
\]
where \(S\) is an integer zero-current on the equator. In polar
coordinates the formula for \(K\) acts on a compactly supported
test field \(\xi\) by
\[
 K(\xi)=\int_0^\infty\int_{\ssph\cap\{n_3=0\}}
             \xi(\rho n)\cdot n\,\dd S(n)\,\dd\rho .
\]

Fix a compact interval of positive radii about \(1\).
For each smooth \(\psi\), \eqref{eq:slice-BV} controls the
variation of \(s\mapsto F_{i,s}(\psi)\), which tends to zero.
The radial limit gives convergence of its mean to \(4\pi S(\psi)\).
Coarea and strong \(L^2\) convergence select \(s_i\to s_*>0\) with
\[
 \begin{gathered}
  f_i=w_i(s_i\,\cdot)\to c\ \text{in }L^2,\qquad
  \|df_i\|_2^2+\Mmass(\langle I_i,\rho,s_i\rangle)\le C,\\
  F_{i,s_i}\rightharpoonup4\pi S .
 \end{gathered}
\]
For the last limit use a countable dense family of tests and the
uniform mass bound.

Fill \(B_{s_i-d}\) by the constant, using \eqref{eq:shell-energy}
to reach \(f_i\). For fixed \(d\) the shell satisfies
\(E(W)=O(d)+o_i(1)\). Its graph flux contributes at most \(E(W)/2\)
to \eqref{eq:residual}, while the outer normal flux satisfies
\[
 \sup_{\Lip\phi\le1}|F_{i,s_i}(\phi(s_i\,\cdot))|
 \longrightarrow4\pi s_*\|S\|_{\Lstar}.
\]
Here the distance is chordal. The metric errors are \(o_i(1)\) and \(\mm_0\) gives no mass to spheres. Minimality, first as \(i\to\infty\) and then as \(d\downarrow0\), yields
\[
 8\pi\Mmass(S)\le\lambda(1)\le8\pi\|S\|_{\Lstar}
 \le 8\pi\sum_{j=1}^{\Mmass(S)/2}|p_j-q_j|\le 8\pi\Mmass(S)
\]
for every matching of the positive and negative units. Thus every opposite pair is antipodal. The nonzero density excludes \(S=0\), whence \(S=m(\delta_e-\delta_{-e})\) and
\(\mm_0=8\pi m\HH^1\restr{\ell}\).
On compact subsets away from \(\ell\), apply
Lemma~\ref{lem:epsilon} on finitely many small balls with arbitrarily
small scaled energy. This gives the asserted smooth convergence,
including up to the flattened boundary. Reversing the flattening
preserves it.
\end{proof}

\subsection{The physical height moment}\label{subsec:height}

Suppose there is no zero-density subsequence at the boundary point.
Translate it to zero in the physical coordinates, with \(n=e_3\)
inward and \(y=x_3\ge|x|^2/2\) on the ball. The rescaled charts
tend to their differentials, so Lemma~\ref{lem:bd-tangent} applies
in these coordinates. Put
\[
 M(r)=\int_{B_r(0)}y\,\dd\mm .
\]
The annulus \(B_r\setminus B_{r/2}\) has energy of order \(r\)
and height at least \(r^2/8\). The rescaled height vanishes on the
first tangent line. Consequently
\begin{equation}\label{eq:height-bounds}
                    c r^3\le M(r)=o(r^2).
\end{equation}
Both bounds hold on all sufficiently small scales, since every
sequence has a subsequence with the tangent structure just proved.

Fix \(3<q<4\). Call a dyadic radius \(r\) a record if \(M(r)/r^q\)
is at least every value at larger dyadic radii starting at
a fixed small \(r_0\). There are infinitely many records by
\eqref{eq:height-bounds}. Along a record sequence \(r_j\downarrow0\)
write
\begin{equation}\label{eq:height-scale}
 \begin{split}
  \mm_j&=r_j^{-1}(x\mapsto x/r_j)_\#\mm,\qquad
  \mathcal G_j=r_j^{-1}(x\mapsto x/r_j)_\#\mathcal G,\\
  \lambda_j^2&=M(r_j)/r_j^2,\qquad
  \Lambda_j=y\mm_j/\lambda_j^2,\qquad
  T_j=y\mathcal G_j/\lambda_j^2 .
 \end{split}
\end{equation}
In the first line of \eqref{eq:height-scale}, \(\mm\) is the energy
measure in \eqref{eq:main-measure} and \(\mathcal G\) the stress in
\eqref{eq:stress}. The dilation \(x\mapsto x/r_j\) pushes
\(\mathcal G\) forward entry by entry. Thus on a Borel set \(A\),
\(\mm_j(A)=\mm(r_j A)/r_j\) and
\(\mathcal G_j(A)=\mathcal G(r_j A)/r_j\).
Here \(y\) is the third coordinate after dilation.
By construction \(\lambda_j^2\ge c r_j\), \(\lambda_j\to0\),
\(\Lambda_j(B_1)=1\), and for fixed \(R\ge1\)
\(\Lambda_j(B_R)\le (2R)^q\) for large \(j\).
Pass to weak limits \(\Lambda,T\) on compact sets, and to a
first-scale tangent line \(\ell\) in the \(y=0\) plane.
We have \(|T|\le C\Lambda\) and \(\operatorname{tr}T=\Lambda\).

We show that \(\Lambda,T\) are supported on \(\ell\).
With \(u_j(x)=u(r_jx)\) after translation, let
\(Z_j=(u_j-g(0))/\lambda_j\). By the first-scale result, off the
line the maps are smooth up to the varying boundary, there is
no connection, and \(u_j\to g(0)\) locally smoothly. The difference
satisfies
\begin{equation}\label{eq:height-linear}
 \Delta Z_j=-\sum_i u_j(\partial_i u_j\cdot \partial_i Z_j).
\end{equation}
Off the line, the boundary trace tends to zero in every smooth
norm since \(r_j/\lambda_j\to0\). On a boundary cylinder \(Q\)
away from \(\ell\), let \(s\) be the vertical distance from its
lower face and \(c_j\) the upper-half mean of \(Z_j\).
The bound from \eqref{eq:height-scale} is \(\int_Q s|\nabla Z_j|^2\le C_Q\).
Use upper-half Poincar\'e and
\[
 |Z_j(x',s)-Z_j(x',t)|^2
       \le \log(t/s)\int_s^t v|\partial_v Z_j(x',v)|^2\,\dd v
             \qquad (s<t).
\]
Average in the upper heights \(t\) and integrate in \(s\), using
\(\int_0^t\log(t/s)\,\dd s=t\), to get
\[
 \|Z_j-c_j\|_{L^2(Q)}^2\le C_Q\int_Q s|\nabla Z_j|^2\le C_Q .
\]
If \(|c_j|\to\infty\), set \(V_j=Z_j/|c_j|\) along that subsequence.
Identifying the smooth boundary graphs gives
\[
 V_j\to c_*\ \text{in }L^2(Q),\qquad |c_*|=1,\qquad
 \Tr V_j\to0\ \text{on the lower face}.
\]
Test \eqref{eq:height-linear} with a cutoff times \(V_j-b_j\),
where \(b_j\to0\) smoothly extends this trace. On a smaller
cylinder \(Q'\) meeting the face,
\[
 \|V_j\|_{H^1(Q')}\le C_Q(\|V_j\|_{L^2(Q)}+\|b_j\|_{H^1(Q)}) .
\]
Weak trace continuity forces \(c_*=0\). Thus \((c_j)\) is bounded.
Overlapping balls propagate the \(L^2\) bounds. Since the first-order
coefficients tend smoothly to zero off \(\ell\), elliptic estimates give
\[
 Z_j\to Z\ \text{in }C^1_{\rm loc}\text{ off }\ell,\qquad
 \Delta Z=0\ (y>0),\quad Z=0\ (y=0,\ x\notin\ell).
\]
Moreover \(\int_{B_R\cap\{y>0\}}y|\nabla Z|^2\le(2R)^q\) for \(R\ge1\).
The same vertical estimate gives \(Z\in L^2_{\rm loc}\) up to the plane.

Let \(\widetilde Z\) be the odd reflection. It is harmonic off
\(\ell\). For an odd test \(\psi\), take an even cutoff \(\chi_\delta\)
equal to one near \(\ell\) and supported in its \(2\delta\)-tube.
Since \(|\psi|\le C\delta\) there and the local tube volume is
\(O(\delta^2)\),
\[
 |\langle\widetilde Z,\Delta\psi\rangle|
 \le\|\widetilde Z\|_{L^2(\spt(\chi_\delta\psi))}
       \|\Delta(\chi_\delta\psi)\|_2
 \le C_\psi\|\widetilde Z\|_{L^2(\spt(\chi_\delta\psi))}\to0 .
\]
Even tests vanish by parity. Hence \(\Delta\widetilde Z=0\) on \(\RR^3\).

For a component \(v\) of \(\nabla\widetilde Z\) set \(W=yv\). Then \(\Delta W=2\partial_yv\), so \(\Delta^2W=0\). The interior estimate for biharmonic functions gives, for \(R>1+|x|\),
\[
 |\nabla W(x)|\le CR^{-5/2}\|W\|_{L^2(B_R(x))}
 \le CR^{-2}\left(\int_{B_{2R}} |y|\,|v|^2\right)^{1/2}
 \le CR^{(q-4)/2}\longrightarrow0 .
\]
Since \(W=0\) on the plane, \(v=0\). Oddness gives \(\widetilde Z=0\), so local \(C^1\) convergence off \(\ell\) implies \(\spt\Lambda,\spt T\subset\ell\).

To determine the stress \(T\) on the line, use inward variations
of the physical ball. Let \(X\) be smooth with inward speed
\(f=-X\cdot\nu\ge0\) on \(\partial B\) and tangential part
\(X^\top=X-(X\cdot\nu)\nu\). Such a field satisfies
\begin{equation}\label{eq:inward}
 \int DX:\dd\mathcal G\ge
 -\int_{\partial B}\left(f|D_\tau g|^2+
             |D_\tau g[X^\top]|^2/f\right)\dd A .
\end{equation}
Assume \(X^\top=0\) on \(\{f=0\}\), with quotient zero there.
First take \(f\) strictly positive on \(\partial B\) and push
the entire pair forward by \(F_s=\Id+sX\). Parametrize the inner
face of the remaining layer as a normal graph over \(\partial B\).
Its width and trace increment in these coordinates are
\[
 w_s=sf+O(s^2),\qquad \Delta g_s=-sD_\tau g[X^\top]+O(s^2).
\]
Short geodesic interpolation gives
\[
 E_{\rm layer}
   =\int_{\partial B}\big(w_s|D_\tau g|^2+|\Delta g_s|^2/w_s\big)\dd A
       +o(s).
\]
Including the boundary part of \(J\),
\[
 ((F_s)_\#\Pcal)(\nabla\phi)=\Pcal(\nabla(\phi\circ F_s))
   =\int_{\partial B}(\phi\circ F_s)g^*\omega .
\]
The layer contributes the opposite flux on the inner face and the
prescribed flux on \(\partial B\). Minimality, divided by \(s\)
as \(s\downarrow0\), gives \eqref{eq:inward}. Add a positive constant
\(\delta\) to the inward speed and let \(\delta\downarrow0\), using
monotone convergence for the term with denominator \(f+\delta\).
For fields vanishing on the boundary, this applies to both \(X\)
and \(-X\).

For the constant inward direction \(n=e_3\), \(\dd T_j\,n\)
is a vector measure with entries \(\sum_k n_k\,\dd(T_j)_{ik}\).
In scaled coordinates \(y=r_j|x|^2/2\) on the boundary.
Test with \(X=(y^2-r_j^2|x|^4/4)\psi a\) for a constant vector \(a\).
After division by \(\lambda_j^2\),
\[
 2\int\psi\,a\cdot\dd T_j\,n
 =-\int y(a\otimes\nabla\psi):\dd T_j+O_{a,\psi}(r_j^2/\lambda_j^2)
 \longrightarrow0 ,
\]
since \(\spt T\subset\ell\) and \(r_j/\lambda_j\to0\). Thus \(Tn=0\).

For \(\eta\in C_c^\infty(\RR^2)\) extend \(\eta(x')^2\) from the
lower graph constantly along short normals, cutting off smoothly
away from it. The extensions \(\phi_j\) have fixed compact support,
\(\partial_\nu\phi_j=0\) on the boundary and \(\phi_j\to\eta^2\) in
\(C^2\) near the plane. Use \(X=\phi_j n-y\nabla\phi_j\),
which vanishes outside the chosen neighborhood of the lower graph.
The Hessian \(D^2\phi_j\) is taken in all three coordinates. Since
\(\nabla y=n\), the part
\(n\otimes\nabla\phi_j-\nabla\phi_j\otimes n\) of \(DX\) is
skew-symmetric and has zero contraction with the symmetric measure
\(\dd\mathcal G_j\).
On the support of this field on that graph,
\[
 \begin{gathered}
 DX:\dd\mathcal G_j=-y D^2\phi_j:\dd\mathcal G_j,\qquad
 f\ge\eta^2/2,\\
 |X^\top|\le C_\eta r_j|\eta|(|\eta|+|\nabla\eta|),\qquad
 |D_\tau g_j|\le C r_j ,
 \end{gathered}
\]
where \(g_j\) denotes the rescaled trace. Identify the plane \(y=0\)
with \(\RR^2\). Let \(T_{\tan}=(T_{ab})_{a,b=1}^2\) be the tangential
block of \(T\) on the plane, and let \(D^2_{\tan}\) be the Hessian in
\(x_1,x_2\). The normalized error in \eqref{eq:inward} is
\(O_\eta(r_j^2/\lambda_j^2)=o(1)\), hence
\[
              \int D^2_{\tan}(\eta^2):\dd T_{\tan}\le0 .
\]
The distributional double divergence on the plane is defined by
\[
 \langle\Div_{\tan}\Div_{\tan}T_{\tan},\psi\rangle
    =\int D^2_{\tan}\psi:\dd T_{\tan} .
\]
Every nonnegative smooth compactly supported test follows by
using \(\eta=\chi\sqrt{\psi+\epsilon}\) with \(\chi=1\)
on a neighborhood of the support of \(\psi\), then
\(\epsilon\downarrow0\). It follows that the distribution
\(\Div_{\tan}\Div_{\tan}T_{\tan}\) is a nonpositive measure
supported on \(\ell\).

Take \(\ell=\{(x_1,0,0)\}\). A compactly supported test equal
to \(x_2^2\psi(x_1)\) near \(\ell\) vanishes on the support of
\(\Div_{\tan}\Div_{\tan}T_{\tan}\). Its Hessian there gives
\(2\int\psi\,\dd T_{22}=0\) for arbitrary \(\psi\).
Since \(Tn=0\), the remaining diagonal component is
\(T_{11}=\operatorname{tr}T=\Lambda\). Testing with a function
equal to \(\psi(x_1)\) near \(\ell\) now gives
\[
 \int\psi''\,\dd\Lambda\le0\qquad(\psi\ge0).
\]
Every mollification on \(\RR\) is nonnegative and concave, hence
constant. Since the limit charges no sphere,
\[
 \Lambda=c\,\HH^1\restr{\ell},\qquad 2c=\Lambda(B_1)=1 .
\]

The argument applies to a subsequence of any sequence of record
radii. Hence \(M(r/2)/M(r)\to1/2\) along all records.
Fix \(1/4<\vartheta<1/2\). At every sufficiently small record,
\[
 M(r/2)\ge\vartheta M(r)>2^{-q}M(r).
\]
Thus \(r/2\) is again a record. Iteration gives
\[
 \frac{M(2^{-j}r)}{(2^{-j}r)^2}
 \ge (4\vartheta)^j\,\frac{M(r)}{r^2},
\]
contrary to \eqref{eq:height-bounds}. Every boundary point has a
zero-density subsequence. Lemma~\ref{lem:epsilon} and compactness
of \(\partial B\) give the regular neighborhood in
Theorem~\ref{thm:structure}.

\section{Interior tangent pairs}\label{sec:tangents}

Interior monotonicity makes the limiting map and flux radial.
The shell comparison then transfers minimality to the limiting pair
and identifies the limiting energy measure.

\begin{proposition}\label{prop:tangent-compactness}
Let \(p\in B\) and \((u,J)\) be as in Proposition~\ref{prop:pair}.
Along a blow-up subsequence at \(p\) the limiting map, flux and
energy measure satisfy
\[
 \begin{gathered}
 H(x)=h(x/|x|),\qquad K=n\,\dd\rho\,S(\dd n),\qquad \deg h+S(1)=0,\\
 \Pcal_0=D(H)\,\dd x+4\pi K,\qquad
 \mm_0=|\nabla H|^2\,\dd x+8\pi\|K\| .
 \end{gathered}
\]
Here \(h\) is harmonic, \(S\) is an integer zero-current on \(\ssph\),
and \((H,K)\) minimizes under compactly supported changes preserving
the full exterior flux.
\end{proposition}

\begin{proof}
On fixed rescaled annuli \(A\), \eqref{eq:radial-diss} gives
\[
 \gamma_i(A)\to0,\qquad \mm_0(B_R)=\Theta R,\qquad
 H(x)=h(x/|x|).
\]
Interior target rotations preserve admissibility by
\eqref{eq:exact-rotation}. Strong--weak convergence and polar
coordinates yield
\[
 \Div(u_i\times\nabla u_i)=0
 \ \Longrightarrow\ \Div(H\times\nabla H)=0
 \ \Longrightarrow\ -\Delta_{\ssph}h=|\nabla_{\ssph}h|^2h .
\]
Thus \(h\) is smooth by H\'elein~\cite{Helein}.

Let \(e\) and \(\lambda\) be the weak limits of the graph energy
and the unweighted connection mass measures. With \(I_0\) the
weak connection vector limit, let \(4\pi b\) be the defect in
the graph area vector. In the local quadratic estimate of~\cite{BBC},
the mixed terms with \(\nabla H\) converge to zero against vector
tests, and the quadratic term is bounded by
\(\tfrac12|\nabla(u_i-H)|^2\). Thus
\[
 8\pi|b|\le e-|\nabla H|^2\dd x,\qquad |I_0|\le\lambda,
 \qquad |\nabla H|^2\dd x+8\pi|K|\le\mm_0,
 \qquad K=I_0+b.
\]
Apply Cartesian compactness~\cite{GMS} to the rescaled closed
currents \(G_{u_i}+J_i\times[\ssph]\), whose local masses are
bounded by the local pair energies plus the base volume.
Testing on \(\xi(x)\wedge\omega\) identifies the vertical
current with \(K\).
The tangential component of \(K\) vanishes by
\eqref{eq:radial-diss}. In the punctured space \(D(H)\dd x\) is
closed and radial. The full flux is closed even at zero,
so the same radial test as in Lemma~\ref{lem:bd-tangent}
gives the ray representation for \(K\). Its slice \(S\)
is integer and finite. The radial test centered at zero gives
the stated balance with the angular degree.

Apply coarea and \eqref{eq:slice-BV} as in the boundary tangent
argument to select \(s_i\to s_*>0\) with bounded angular energy
and slice mass. At these radii,
\[
 f_i=u_i(s_i\,\cdot)\longrightarrow h\quad\text{in }L^2,\qquad
 F_{s_i}\rightharpoonup h^*\omega+4\pi S .
\]
Let \((v,I)\) on \(B_1\) have these limiting boundary data. Scale it to \(B_{s_i-d}\) and use \eqref{eq:shell-energy} and \eqref{eq:residual} in the outer shell. For its cost \(A=E(v)+8\pi\Mmass(I)\) we obtain
\[
 s_*\Theta\le(s_*-d)A+O(d),\qquad
 \Theta\le A\quad(d\downarrow0).
\]
For \((v,I)=(H,K)\), the measure bound gives \(A\le\Theta\).
Hence equality holds, and homogeneity gives equality on every
ball centered at zero. Since the difference of the two measures
is nonnegative, it vanishes. The inequality \(\Theta\le A\) on
each rescaled ball proves the claimed local minimality.
\end{proof}

\subsection{The allowable angular maps}

For nonconstant \(h\) in Proposition~\ref{prop:tangent-compactness},
the Hopf differential is holomorphic on the sphere, hence zero.
Thus \(h\) is conformal, and its orientation is fixed off the branch
points. Reflecting the target and reversing the connection if
necessary, take \(h\) holomorphic with \(d=\deg h>0\).

For opposite radial units ending at \(a,b\), chord replacement gives
\(2\le|a-b|\le2\), hence \(b=-a\). If both signs occur, all units
belong to two antipodal groups. Testing with \(X=a\chi(|x|)\)
for a constant vector \(a\) gives
\begin{equation}\label{eq:cone-balance}
 \int_{\SSph^2}\theta |dh|^2\,\dd A+
             8\pi\sum_j a_j=0 ,
\end{equation}
where the radial segment directions \(a_j\) are listed with
unsigned multiplicities. Since \(E_{\SSph^2}(h)=8\pi d\) and
\(\left|\int\theta |dh|^2\right|<8\pi d\) for a nonconstant
holomorphic map, antipodal groups whose multiplicities differ
by \(d\) are impossible. The balance \(\deg h+S(1)=0\) now
forces exactly \(d\) inward segments. When \(h\) is constant,
the chord comparison and zero balance already give the
zero connection or one oriented line with integer multiplicity.

\begin{lemma}\label{lem:branch}
For a nonconstant minimizing cone of positive angular degree,
each inward segment has a direction which is a branch point of \(h\).
\end{lemma}

\begin{proof}
We use a dipole comparison~\cite{HLP}, \cite{Riviere}, \cite{MR}
with the ends of the removed unit fixed. The quantitative energy
change will also be used in Proposition~\ref{prop:jets}. Take a cylinder along
the inward segment with outward axis \(e_3\), and write \(H=Oe_3\)
for a smooth target rotation \(O\).
Write \(N=e_3\), and let
\[
 d_0(z)=O^{-1}\big(H_1-H\times H_2\big)(0,z).
\]
At a direction where \(dh\ne0\), positive conformality gives
\(H_1=-H\times H_2\ne0\). On a sufficiently short interval
\((a,b)\) choose a constant unit horizontal vector \(\xi\) with
\(\Re(\overline{d_0}\xi)>0\), using the complex notation in that
plane. Set \(p=\epsilon (z-a)(b-z)\xi\) and
\[
 V(w,z)=\mathcal S(\chi(|w|)p(z)/\bar w),
\]
where \(\chi=1\) on a fixed inner disk and vanishes near the side
wall. Replace the original graph by \(OV\) and remove one
inward unit segment between the two heights. The slice degree
of \(V\) is \(-1\), and its area converges to \(-4\pi\delta_0\)
at the ends. This agrees with the removed segment, while the
map traces coincide. Rotation changes the flux by the exact
form \eqref{eq:exact-rotation}, with the difference having
zero trace on the cylinder.

Here \(V_j=\partial_jV\) for \(j=1,2\), and
\(\nabla_w V=(V_1,V_2)\) is the gradient at fixed \(z\).
Put \(Y=V-N\) and \(D_V=V_1-V\times V_2\). Integration with
\(r=|p|t\) gives
\begin{equation}\label{eq:dipole-errors}
 \int\big(|Y|^2+r^2|\nabla_w V|^2+|D_V|^2+|V_z|^2\big)
                         \le C\epsilon^2(1+|\log\epsilon|).
\end{equation}
Indeed the cutoff contributes \(O(|p|^2)\) on a fixed annulus, and
\[
 \int |V_z|^2\,\dd A\le C|p'|^2\big(1+\log^+(1/|p|)\big),
 \qquad \int_a^b |\log((z-a)(b-z))|\,\dd z<\infty .
\]

Test the common flux with \(z\). The removed segment has zero
oriented cost. With \(O^{-1}O_j=a_j\times\cdot\), the two graph
squares after rotation are
\[
 |D_V+Z_1(V)|^2+|V_z+a_3\times V|^2,\qquad
 Z_1(V)=a_1\times V-V\times(a_2\times V).
\]
Subtract their values at \(N\). By \eqref{eq:dipole-errors} the
mixed and Taylor remainders are bounded by
\[
 C\int(|Y|^2+|Y|\,|D_V|+|Y|\,|V_z|)
 \le C\epsilon^2(1+|\log\epsilon|).
\]
Since
\[
 D_V=\partial_1Y-N\times\partial_2Y-Y\times V_2,
\]
the linear terms other than \(-2Z_1(N)\cdot(Y\times V_2)\)
give the first variation of the graph energy plus \(2\int D_3\)
at \(H\). The area term has zero variation for the fixed side
trace, and harmonicity eliminates the tangential energy variation.
For the normal component, integrate by parts and use
\(N\cdot Y=-|Y|^2/2\) to obtain a bound \(C\int |Y|^2\). Replacing
\(Z_1(N)(w,z)\) by \(d_0(z)\) in the remaining nonlinear term
costs at most \(C\int r|Y||\nabla_w V|\).

For a target vector \(b\) in this frame, write
\(b^\perp=b_1+i b_2\) for its projection onto the first two
coordinates identified with \(\CC\).
On the inner disk \(D_R\), \(D_V=0\) and horizontal integration
by parts gives
\[
 \int_{D_R}(Y\times V_2)^\perp\,\dd A
  =\int_{\partial D_R}e^{-i\theta}Y^\perp\,\dd s
  =4\pi p\,\frac{R^2}{R^2+|p|^2}.
\]
The outer annulus contributes \(O(|p|^2)\).
The resulting energy difference is
\[
 -8\pi\epsilon\int_a^b (z-a)(b-z)
                     \Re(\overline{d_0(z)}\xi)\,\dd z
                   +O(\epsilon^2(1+|\log\epsilon|)).
\]
It is negative for sufficiently small \(\epsilon\), which is
inconsistent with local minimality.
\end{proof}

\section{Exclusion of nonconstant cones}\label{sec:cones}

At an inward branch direction, the angular map has a rational
coordinate with quadratic decay at infinity. A deformation of its
inverse images lowers the longitudinal energy. The comparison on
paraboloids realizes this gain while matching the original flux.

\subsection{A rank-one estimate for the roots}

Let \(\mathbf1\in\CC^d\) be the column vector with every entry
equal to one. A superscript \({}^*\) on a complex matrix or vector
denotes conjugate transpose.
Let \(D=\operatorname{diag}(x_1,\ldots,x_d)\), \(P=\mathbf1\mathbf1^*/d\)
and \(L=\|D-d^{-1}(\operatorname{tr}D)\Id\|_{\HS}\), with
\(\|\cdot\|_{\HS}\) the Hilbert--Schmidt norm. On the target plane
and the phase circle we use
\[
 \dd\nu(y)=\frac{\dd A(y)}{\pi(1+|y|^2)^2},\qquad
 \avg{f}=\fint_0^{2\pi} f(\alpha)\,\dd\alpha
        =\frac1{2\pi}\int_0^{2\pi}f(\alpha)\,\dd\alpha .
\]
We write \(\spec A\) for the spectrum of a matrix \(A\) and count eigenvalues with algebraic multiplicity.

\begin{lemma}\label{lem:rank-one}
For \(a\ge0\) let \(\xi_j(s,\alpha)\) be the eigenvalues of
\(sD+(1-s)a e^{i\alpha}P\), with multiplicities.
The angular average of their total energy satisfies
\begin{equation}\label{eq:rank-one}
 \avg{\int_0^1\sum_j|\partial_s\xi_j|^2\,\dd s}
  =\norm D_{\HS}^2+a^2-
        \frac a4\int_0^\infty
           \frac{\avg{\mathcal N(D+r e^{i\alpha}P)}}{r^2}\,\dd r
  \ \le\ \norm D_{\HS}^2+a^2-\frac{aL}{16d},
\end{equation}
where \(\mathcal N(A)=\norm A_{\HS}^2-\sum_{\lambda\in\spec A}|\lambda|^2\).
If \(a=0\), the formula is interpreted directly with zero correction.
\end{lemma}

\begin{proof}
First take \(a=1\). Count the roots \(Y_j(w)\) of \(D+wP\) with
multiplicity. Near a branch point \(w_0\), write
\(Y_j(w)=g_j((w-w_0)^{1/q})\) with \(g_j\) holomorphic. Then
\[
 |Y_j'|\le C|w-w_0|^{1/q-1},\qquad
 \Delta_w\sum_j|Y_j|^2=4\sum_j|Y_j'|^2\quad\text{in }\mathcal D' .
\]
Indeed the boundary flux on \(|w-w_0|=\rho\) is \(O(\rho^{1/q})\).
Put \(U(r)=\avg{\sum_j|Y_j(re^{i\alpha})|^2}\).
For \(r=(1-s)/s\) the path roots are \(sY_j\). Differentiating
and changing variables gives the averaged energy
\[
 \int_0^\infty\left\{
 \frac{U(r)}{(1+r)^2}-\frac{U'(r)}{1+r}
                         +\frac14(U''(r)+U'(r)/r)\right\}\dd r .
\]
In this expression \(U(r)=\norm D_{\HS}^2+r^2+f(r)\) with
\(f(r)=-\avg{\mathcal N(D+r e^{i\alpha}P)}\).
In a Schur basis \(\mathcal N\) is the squared Hilbert--Schmidt
norm of the strictly upper triangular part. Write
\([A,B]=AB-BA\) for the matrix commutator. For every normal matrix
\(A\),
\[
 0=\operatorname{tr}\big(\operatorname{diag}(1,\ldots,d)[A,A^*]\big)
   =\sum_{i<j}(j-i)(|A_{ji}|^2-|A_{ij}|^2).
\]
Apply this to the centered \(D\) and to \(P\) in the Schur basis of \(D+wP\). Their lower parts cancel after multiplication of \(P\) by \(w\), so \(0\le-f(r)\le C_d\min(L^2,r^2)\). With smooth cutoffs at \(b,B\), integration by parts gives the correction
\[
 \tfrac14\int_b^B f(r)r^{-2}\,\dd r+O_d(b+L^2/B).
\]
Let \(b\downarrow0\) and \(B\uparrow\infty\). The polynomial part
integrates to \(\norm D_{\HS}^2+1\). Apply the formula with \(D/a\)
and rescale the eigenvalues by \(a\) to treat \(a>0\).

For the inequality subtract the mean of \(D\), which leaves
\(\mathcal N\) unchanged. Directly,
\(\norm{[D,P]}_{\HS}^2=2L^2/d\), so the averaged squared
commutator of \(A=D+r e^{i\alpha}P\) and \(A^*\) is
\(4r^2 L^2/d\). In a Schur decomposition \(A=E+N_1\)
with \(E\) diagonal, the commutator has Hilbert--Schmidt
norm at most \(4(L+r)\norm{N_1}_{\HS}\). For \(r>0\) the two
Schur bounds are
\[
 \frac{r^2L^2}{4d(L+r)^2}
 \le \avg{\mathcal N(D+r e^{i\alpha}P)}
 \le C_d\min(L^2,r^2).
\]
The lower bound integrated against \((4r^2)^{-1}\) gives
\(L/(16d)\) for \(L>0\). For \(L=0\) the path is normal.
\end{proof}

Suppose \(Q\) is monic of degree \(d\), \(\deg N_0<d\), and the
diagonal of \(D\) consists of the roots of \(Q-N_0/y\).
For \(0<s\le1\) set \(Q_s(W)=s^dQ(W/s)\), \(N_s(W)=s^dN_0(W/s)\)
and \(\gamma=(1-s)a e^{i\alpha}/d\). Extend the coefficients to \(s=0\)
by continuity. The rational map along the path is
\begin{equation}\label{eq:rank-one-map}
 \widetilde Q_s=Q_s-\gamma Q_s',\qquad
 \widetilde N_s=N_s-\gamma N_s',\qquad
 F_s=\widetilde N_s/\widetilde Q_s .
\end{equation}
Indeed \(p_s(W)=\det(W\Id-sD)=Q_s(W)-N_s(W)/y\), and
\[
 \det(W\Id-sD-\gamma\mathbf1\mathbf1^*)=p_s(W)-\gamma p_s'(W)
 =\widetilde Q_s(W)-\widetilde N_s(W)/y .
\]
Let \(G_s\) be the monic greatest common divisor of
\(\widetilde Q_s,\widetilde N_s\), with \(G_s=\widetilde Q_s\) if
\(\widetilde N_s=0\). Set \(k_s=\deg G_s\). Denote its roots by
\(b_1(s),\ldots,b_{k_s}(s)\), and the \(d\) roots of
\(\widetilde Q_s-\widetilde N_s/y\) by \(W_1(s,y),\ldots,W_d(s,y)\)
for \(y\ne0\). Both lists count roots with algebraic multiplicity.
For \(\nu\)-a.e. \(y\), the second list consists of the first list
and the \(d-k_s\) preimages of \(y\) under the reduced map \(F_s\).
Each entry \(b_j(s)\) represents one unit of the sliced connection.
We call such points markers when tracking their positions. In the
holomorphic orientation the unit contributes \(4\pi\delta_{b_j(s)}\).
The sum over these point masses is empty when \(k_s=0\).

Let \(u_s=\Sph(F_s)\). Since \(\Sph^*\omega=4\pi\,\dd\nu\), the
area formula gives, for \(\phi\in C_c(\CC)\),
\begin{equation}\label{eq:complete-area}
 \int_\CC\phi\,u_s^*\omega+4\pi\sum_{j=1}^{k_s}\phi(b_j(s))
   =4\pi\int_\CC\sum_{j=1}^{d}\phi(W_j(s,y))\,\dd\nu(y).
\end{equation}
By continuity of the unordered roots and dominated convergence, the
right side is continuous through collisions and changes in \(k_s\).
On a regular inverse branch of the reduced map,
\(\partial_s u_s=-d_W u_s\,\partial_s W_j\).
Conformality and the same area formula give, for a.e. \(s\),
\[
 \int_\CC|\partial_s u_s|^2\,\dd A+
  4\pi\sum_{j=1}^{k_s}|\partial_s b_j(s)|^2
 =4\pi\int_\CC\sum_{j=1}^{d}|\partial_s W_j(s,y)|^2\,\dd\nu(y).
\]
For antiholomorphic slices the signed area and the point masses in
\eqref{eq:complete-area} have the opposite orientation. The
longitudinal energy identity has the same form.

\subsection{Comparison on paraboloids}

\begin{proof}[Proof of the interior assertion of Theorem~\ref{thm:structure}]
Assume the angular map of a minimizing tangent pair from
Proposition~\ref{prop:tangent-compactness} is nonconstant.
Choose an inward direction \(a_1=-e_3\) and rotate the target so
that its value there is \(N\). The stereographic coordinate on
the domain sphere places \(a_1\) at infinity. By
Lemma~\ref{lem:branch} the rational representative \(F=N_0/Q\)
vanishes there to order at least two. Hence \(Q\) may be taken
monic of degree \(d\ge2\), coprime to \(N_0\), with
\(\deg N_0\le d-2\). For the roots \(x_j(y)\) of \(Q-N_0/y\)
set
\[
 B_0=\int\sum_j|x_j(y)|^2\,\dd\nu(y),\qquad
 G_0=\frac1{16d}\int
        \left(\sum_j|x_j(y)-d^{-1}\sum_kx_k(y)|^2\right)^{1/2}
                            \dd\nu(y).
\]
The first integral is finite by the area formula and
\(F'(W)=O(|W|^{-3})\) at infinity. The second is positive, since
almost every fiber has \(d\) distinct roots.
With \(a=G_0/2\), Lemma~\ref{lem:rank-one} gives a phase for
which
\[
 K_\alpha:=\int_0^1\int\sum_j|\partial_s W_j|^2\,\dd\nu\,\dd s
                          \le B_0-G_0^2/4+G_0^2/16 .
\]
We can avoid the finite set of phases at which the polynomials
in \eqref{eq:rank-one-map} have a common factor for some
\(0<s<1\). In fact, after the change \(W=s\zeta\), a simultaneous
root must be a root of \(N_0'Q-N_0Q'\), and determines a nonzero
value of \(\gamma/s\), which determines its phase. The allowance
of \(G_0^2/16\) in the phase choice suffices, since the average
is at most \(B_0-G_0^2/4\).

Use the coordinates \(W=x_1+ix_2\), \(\tau=|x|+x_3\).
The angular stereographic coordinate is \(W/\tau\).
For \(\tau>0\) put \(J_{\rm vol}=(1+|W/\tau|^2)/2\). Then
\[
 x_3=\tfrac12(\tau-|W|^2/\tau),\qquad
 J_{\rm vol}\nabla_{x_h}\tau=W/\tau,\qquad
 J_{\rm vol}|\nabla\tau|^2=2 .
\]
Let \(J_{\rm pl}\) be the planar Jacobian of the holomorphic slice and \(\dot W_j=\partial_\tau W_j\) on a regular fiber. Conformality and the inverse derivative formula yield
\begin{equation}\label{eq:parab-energy}
 \frac{J_{\rm vol}}{J_{\rm pl}}|\nabla u|^2
 =1+|\dot W_j|^2+|\dot W_j-W_j/\tau|^2
 =1+2|\dot W_j|^2-\partial_\tau(|W_j|^2/\tau).
\end{equation}
Integrate over the fibers against \(4\pi\dd\nu\). Local Puiseux expansions give absolutely continuous branches up to the endpoints on each algebraic piece. The Schur bound and \(B_0<\infty\) control the endpoint sums.

For \(0<\rho<1/2\), set the graph constant on \(\tau\le\rho\),
use the path \eqref{eq:rank-one-map} with
\(s=(\tau-\rho)/(1-\rho)\) on \(\rho<\tau<1\), and use the
original cone on \(\tau\ge1\). At \(\tau=\rho\) the two
complete flux points have multiplicities \(d-1,1\) and
locations
\[
 X_0=(0,0,\rho/2),\qquad
 X_1=(a e^{i\alpha},\,\rho/2-a^2/(2\rho)).
\]
These are the endpoint roots in \eqref{eq:complete-area}.
The graph tends to the constant a.e. and in \(L^2_{\rm loc}\) at
\(\tau=\rho\), so it glues in \(H^1_{\rm loc}\). Apply Stokes's
formula in \(\rho+\epsilon<\tau<1\) and let \(\epsilon\downarrow0\).
With the lower-face orientation, \eqref{eq:complete-area}
tested against \(\phi(W,(\tau-|W|^2/\tau)/2)\) gives the boundary
functional
\[
 -4\pi\big((d-1)\phi(X_0)+\phi(X_1)\big).
\]
Join the inward ray \(a_1=-e_3\) to \(X_1\) and the other rays to \(X_0\). Their endpoint functional cancels this expression.

The original inverse images in \(0<\tau<1\) are \(\tau x_j\).
Thus \eqref{eq:parab-energy}, for the new and old maps, gives
\begin{equation}\label{eq:energy-cancel}
 \frac{\Delta E}{4\pi}
       =-d\rho+\frac{2K_\alpha}{1-\rho}-2B_0+\frac{a^2}{\rho}.
\end{equation}
The change in length on joining \(Ra_j\) to these two points uses
\(|Ra_j-X|-R=-a_j\cdot X+O_X(R^{-1})\). In particular
\[
 \limsup_{R\to\infty}2\Delta\Mmass
          \le-\rho\sum_j(a_j)_3-\frac{a^2}{\rho}.
\]
The terms involving \(a^2/\rho\) cancel in the total cost.
The resulting upper bound divided by \(4\pi\) is
\[
 -\rho\big(d+\textstyle\sum_j(a_j)_3\big)
    +\frac{2}{1-\rho}(\rho B_0-G_0^2/4+G_0^2/16),
\]
which is negative for fixed sufficiently small \(\rho\).

On the annulus \(A_R=\{R<|x|<2R,\ \tau\le1\}\), write the cone
and the replacement as \(\Sph(f_{\rm old})\) and \(\Sph(f_{\rm new})\).
For \(\tau>0\) their stereographic coordinates are
\[
 f_{\rm old}(x)=F(W/\tau),\qquad
 f_{\rm new}(x)=
 \begin{cases}
  0,&0<\tau\le\rho,\\
  F_{(\tau-\rho)/(1-\rho)}(W),&\rho<\tau\le1 .
 \end{cases}
\]
Here \(F=N_0/Q\) is the angular coordinate of the cone. Both
coordinates extend by zero at \(\tau=0\). Since \(|W|^2=\tau(2|x|-\tau)\) and both rational functions have
numerator degree at most \(d-2\) before cancellation,
\[
 |f_{\rm old}|+|f_{\rm new}|\le C_{\rho,a}/R .
\]
Take a smooth radial cutoff \(\chi\) equal to one near \(|x|=R\)
and zero near \(|x|=2R\), with \(|\nabla\chi|\le C/R\). Use the coordinate
\((1-\chi)f_{\rm old}+\chi f_{\rm new}\). The cutoff contributes
\[
 \int_{A_R}|\nabla\chi|^2|f_{\rm old}-f_{\rm new}|^2\,\dd x
       \le C_{\rho,a}R^{-4}|A_R|=O(R^{-1}).
\]
The energy tails vanish by \eqref{eq:parab-energy}. In the cap,
the change in pulled-back area is the exterior derivative of
the difference of the pulled-back primitives. That difference
vanishes at the seam with the exterior cone. Starting the
segments at \(2Ra_j\) preserves the limiting length difference,
so the compactly supported comparison still lowers the cost.
This contradicts Proposition~\ref{prop:tangent-compactness}.

For a constant angular map the charge balance gives \(S(1)=0\).
The opposite-sign chord comparison in Section~\ref{sec:tangents}
then gives zero connection or one oriented line of integer
multiplicity \(m\). In the latter case the pair's energy is
\(\mm_0(B_R)=16\pi mR=\Theta R\), which fixes \(m\) for all subsequences.
When \(\Theta=0\), Lemma~\ref{lem:epsilon} gives regularity and
zero connection near the point.
\end{proof}

\section{From polynomial approximation to a fixed line}\label{sec:flat}

Assume the polynomial approximation in Theorem~\ref{thm:graph}
at a positive-density point and translate that point to the origin.
The signed sphere flux selects a fixed axial direction, and local
minimality imposes a compatibility identity on the formal series
along that axis. We call a quantity flat at zero if it is
\(O_q(s^q)\) as \(s\downarrow0\) for every \(q>0\). The constants
and the range of \(s\) may depend on \(q\).

\subsection{The flux of a trace close to a constant}

For a signed measure of mass zero on \(\ssph\), we denote by
\(\|\cdot\|_{\Lstar}\) its norm on functions with Lipschitz constant
at most one for the chordal distance.

\begin{lemma}\label{lem:grid}
Fix \(M<\infty\) and \(N\in\ssph\). If \(f\in H^1(\ssph;\ssph)\),
\(\int|df|^2\le M\), and \(\|f-N\|_2\le\delta\) with
\(\delta>0\) sufficiently small, there is an integer zero-current \(S\)
on the sphere such that
\begin{equation}\label{eq:quantized}
 \begin{split}
 S(1)&=\deg f,\qquad
 8\pi\Mmass(S)\le \int|df|^2+C_M\sqrt\delta,\\
 \|f^*\omega-4\pi S\|_{\Lstar}&\le C_M\sqrt\delta .
 \end{split}
\end{equation}
\end{lemma}

\begin{proof}
Use a triangulation with edge lengths comparable to \(\rho=\sqrt\delta\),
face diameters at most \(C\rho\) and total edge length at most \(C/\rho\).
One can project a subdivided cube radially onto the sphere. Averaging
over rotations gives a position of the edge set \(G\) such that
\[
 \int_G|\partial_\tau f|^2\le C_M/\rho,\qquad
 \int_G|f-N|^2\le C\delta^2/\rho .
\]
For a fast smooth ambient approximation, rotation averaging gives
\(H^1\) convergence on each edge for almost every rotation. Thus
the face traces agree at vertices, and the one-dimensional
Sobolev bound gives
\[
 \sup_G|f-N|^2\le C_M(\delta^2/\rho^2+\delta/\rho)=o(1).
\]
On a second copy of each face \(Q\), cap the edge values by
short geodesics to \(N\), constant near the center. Write \(A_Q\)
for the cap's signed area. Degrees and cancellation along shared
edges give
\[
 \begin{gathered}
 4\pi d_Q=\int_Q f^*\omega+A_Q,\quad d_Q\in\mathbb Z,\qquad
 \sum_Q A_Q=0,\\
 \sum_Q|A_Q|\le C\int_G|f-N||\partial_\tau f|
   \le C_M\delta/\rho .
 \end{gathered}
\]
Set \(S=\sum_Qd_Q\delta_{a_Q}\) with \(a_Q\in Q\).
The mass bound uses \(2|f^*\omega|\le|df|^2\dd A\).
A normalized unit Lipschitz test has supremum at most two and
oscillation \(O(\rho)\) on each face, so
\[
 \|f^*\omega-4\pi S\|_{\Lstar}\le C_M(\rho+\delta/\rho)=O_M(\sqrt\delta).
\]
\end{proof}

\subsection{A comparison on concentric balls}

Write \(N=e_3\). For a smooth rotation \(O\) near zero put \(h=ON\),
\(V=O^{-1}u\). A fixed rotation of the target is understood so that
\(h(0)=N\). Use the notation
\[
 \mm_V=|\nabla V|^2\dd x+8\pi\|J\|,\quad
 \Pcal_V=D(V)\dd x+4\pi J,\quad
 \eta(s)=\sup_{0<t\le s}\sqrmean{B_t}{|V-N|^2\,\dd x}.
\]
The equality \eqref{eq:exact-rotation} implies
\(\Div\Pcal_V=0\). In the following lemma the constant may depend on
\(O\) and on a local linear bound for the energy. Such a bound follows
from interior monotonicity, uniformly for centers in a compact subball.

\begin{lemma}\label{lem:fixedaxis}
Suppose \(\Theta(0)=16\pi m>0\) and \(\eta(s)\to0\). For every
sufficiently small \(s\) there is a unit vector \(e_s\) such that,
with \(\Pi_e x=x-(x\cdot e)e\),
\begin{equation}\label{eq:smallaxis}
 \frac{(\mm_V-2e_s\cdot\Pcal_V)(B_{s/2})}{s}
 +\frac{1}{s^3}\int_{B_{s/2}}|\Pi_{e_s}x|^2\,\dd\mm_V
                  \le C\eta(s)^{1/2}.
\end{equation}
If \(\eta\) is flat, one fixed \(e\) makes the left-hand side flat.
\end{lemma}

\begin{proof}
Cauchy--Schwarz gives an \(O(s)\) difference between the normalized
masses of \(\mm_V\) and \(\mm\). To retain the higher-order
information in \(\eta\), compare the rotation errors for two
maps with equal traces. On \(B_t\) rescaled to \(B_1\), put
\(O_t(x)=O(tx)\). The estimate is
\begin{equation}\label{eq:crude-rot}
 \left|\big[E(O_t W)-E(W)\big]_{W_1}^{W_2}\right|
 \le Ct\sum_{\alpha=1}^2\|W_\alpha-N\|_2
                                  (1+\|\nabla W_\alpha\|_2).
\end{equation}
Here brackets denote the second value minus the first. Expand the
mixed term using \(O_t^{-1}\partial_jO_t=a_j\times\cdot\) and
\(W=N+(W-N)\). The part with \(N\) is integrated by parts in the
difference. Its boundary term vanishes, and
\(\|a\|_\infty+\|\nabla a\|_\infty\le Ct\).
The remaining terms give \eqref{eq:crude-rot} directly.

At almost every radius \(t\) let \(f_t=V(t\,\cdot)\), let \(S_t\)
denote the signed connection slice on the unit sphere, and put
\[
 b(t)=\int_{\ssph}|df_t|^2+8\pi\Mmass(S_t),\qquad
 D_0(t)=\|f_t-N\|_2,\qquad M(t)=\mm_V(B_t).
\]
Coarea gives \(\dd M\ge b(t)\dd t\), including the possible singular
part of \(\dd M\). The radial extension of the slice and its signed
rays are admissible since \(\deg f_t+S_t(1)=0\).
Their cost after rescaling to the unit ball is \(b(t)\). Rotation back preserves the matching.
Hence \eqref{eq:crude-rot} and minimality give
\[
 \frac{M(t)}t\le b(t)+Ct\{\eta(t)+D_0(t)(1+\sqrt{b(t)})\}.
\]
On \(I_l=(l/2,l)\), \(\int_{I_l}D_0^2\le Cl\eta(l)^2\) and \(\int_{I_l}b\le Cl\). Thus
\[
 \dd(M(t)/t)\ge-C\{\eta(t)+D_0(t)(1+\sqrt{b(t)})\}\dd t,
 \qquad \sum_{j\ge0}2^{-j}t\eta(2^{-j}t)\le2t\eta(t).
\]
Cauchy--Schwarz on each \(I_l\) and summation from zero give
\begin{equation}\label{eq:flat-mon}
             \frac{M(t)}t\ge16\pi m-Ct\eta(t).
\end{equation}
We use the left continuous representative at exceptional radii.

Since \(M(t)/t\to16\pi m\), the average of \(b\) on \((s/2,s)\)
is at most \(16\pi m+o(1)\). A set of relative measure bounded below
has \(b(t)\le16\pi m+2\pi\). On this set select a good radius
with \(D_0(t)\le C_m\eta(s)\). Work in the unit ball at this radius.
Write \(\delta=\eta(s)\) and use Lemma~\ref{lem:grid} on \(f_t\).
Let \(F_t=f_t^*\omega+4\pi S_t\) be the full flux of the rotated
pair. Adding \(S_t\) to the current from Lemma~\ref{lem:grid}
gives a zero-current \(S\) of total charge
zero, mass at most \(2m\) by integrality, and
\begin{equation}\label{eq:approx-sphere}
        \|F_t-4\pi S\|_{\Lstar}\le C\sqrt\delta.
\end{equation}
If \(\delta=0\), one uses \(S=S_t\) and the constant graph directly.

Match the positive and negative units of \(S\) by any collection of
chords of total length \(l\). Fill with \(N\) and this connection,
rescaled to radius \(1-\delta\). By \eqref{eq:shell-energy} the graph
in the intervening shell costs \(O(\delta)\), and its \(L^2\)
distance from \(N\) is \(O(\sqrt\delta)\). The residual in
\eqref{eq:residual} costs \(O(\sqrt\delta)\) by
\eqref{eq:approx-sphere}. Thus \eqref{eq:crude-rot} and
\eqref{eq:flat-mon} give
\begin{equation}\label{eq:all-match}
       16\pi m-C\sqrt\delta\le M(t)/t
                 \le8\pi l+C\sqrt\delta\le16\pi m+C\sqrt\delta .
\end{equation}
For small \(\delta\), \eqref{eq:all-match} and integrality force
exactly \(m\) chords. Each pair of opposite signs occurs in some
matching. Since each chord has length at most two,
\[
 |x-y|\ge2-C\sqrt\delta
 \quad\Longrightarrow\quad |x+y|^2=4-|x-y|^2\le C\sqrt\delta
\]
for all such endpoints \(x,y\). Fix a positive endpoint \(e_s\)
and then a negative endpoint to obtain the asserted proximity to
\(e_s\) and \(-e_s\) for the two sign groups.

For the rest of this calculation all measures are at unit scale.
Testing the flux with \(e_s\cdot x\) gives
\[
 2e_s\cdot\Pcal_V(B_1)=16\pi m+O(\sqrt\delta),
\]
since the defect in the scalar product of two unit vectors is half
their squared distance. With \(e=e_s\), put \(A=\mm_V-2e\cdot\Pcal_V\).
This measure is nonnegative and \(A(B_1)\le C\sqrt\delta\).
Writing \(Q=|\Pi_e x|^2\), test the flux with \((e\cdot x)Q\).
Its boundary value has integral \(O(\sqrt\delta)\) against \(F_t\).
Since \(2|\Pcal_V|\le\mm_V\), we have the measure inequality
\(2|\Pi_e\Pcal_V|\le\sqrt{2 A\,\mm_V}\), interpreted using densities
with respect to \(\mm_V\). It follows that
\[
 \int Q\,\dd\mm_V\le C\sqrt\delta+
       C\left(\int Q\,\dd\mm_V\right)^{1/2} A(B_1)^{1/2}.
\]
This proves \eqref{eq:smallaxis} by restriction and scaling.

For comparable \(s,s'\) with \(s/2\le s'\le s\), the average of
\(2\dd\Pcal_V/\dd\mm_V\) on \(B_{s/4}\), with weight \(\mm_V\),
differs from either chosen vector by at most \(C\eta(s)^{1/4}\).
Indeed \(|v-e|^2\le2(1-v\cdot e)\) if \(|v|\le1\), and the mass
of this ball is bounded below by \(cs\). For flat \(\eta\) the
dyadic sum of these bounds is flat. The vectors converge to one
direction, with an error smaller than every fixed power of \(s\).
Replacing \(e_s\) by that direction proves the last assertion.
\end{proof}

\subsection{Compatibility along the line}

Choose coordinates in which the limiting orientation is \(-e_3\).
For \(W\) with connection \(I\) of unit orientation \(\tau\) write
\begin{equation}\label{eq:oriented}
 \begin{split}
 \Def W&=\partial_1W-W\times\partial_2W,\qquad
 \ten(W)=\Delta W+|\nabla W|^2W,\\
 \dir_W&=\mm_W+2\Pcal_{W,3}\\
  &=(|\Def W|^2+|\partial_z W|^2)\dd x
             +8\pi(1+\tau_3)\,\dd\|I\| .
 \end{split}
\end{equation}
The sign is chosen so that an antiholomorphic slice with a downward
vertical connection has zero transverse cost. For
\(C_t=D_t\times(-t,t)\), \(r=|w|\), put
\begin{equation}\label{eq:excess}
 \Ecal(W;t)^2=\frac{\dir_W(C_t)}{t}+
   \frac{1}{t^3}\left(\int_{C_t}|W-N|^2\,\dd x+
                            \int_{C_t}r^2\,\dd\mm_W\right).
\end{equation}

\begin{proposition}\label{prop:jets}
Suppose \eqref{eq:jets} holds at zero, with \(\Theta(0)>0\).
In suitable orthonormal coordinates the polynomials are the partial
sums \(T_n=\sum_{j=0}^n H_j\) of a formal series \(T\), where \(H_j\)
is homogeneous of degree \(j\), \(H_0=N\), and
\begin{equation}\label{eq:formal}
        |T|^2=1,\qquad \ten(T)=0,\qquad \Def T(0,z)=0
                         \quad\text{as formal series}.
\end{equation}
Let \(h_n=T_n/|T_n|\) and choose \(O_n\) by a fixed smooth section
of \(O_nN=h_n\) near \(N\) in \(SO(3)\). Then
\begin{equation}\label{eq:finite}
                    \Ecal(O_n^{-1}u;t)=\mathcal O_n(t^{n+1})
                             \qquad(t\downarrow0).
\end{equation}
\end{proposition}

\begin{proof}
By \eqref{eq:jets}, \(|u|=1\), and Cauchy--Schwarz,
\[
 \|P_{j+1}(s\,\cdot)-P_j(s\,\cdot)\|_{2;B_1}
  +\big\||P_j(s\,\cdot)|^2-1\big\|_{1;B_1}=O_j(s^{j+1}).
\]
Comparison of homogeneous terms gives compatible coefficients and
\(|T|^2=1\) as formal series.

Choose \(\chi_j=1\) near zero with
\(\|\chi_jH_j\|_{C^{j-1}}\le2^{-j}\), \(j\ge1\).
The normalization of \(N+\sum_{j\ge1}\chi_jH_j\) gives a smooth
\(h=ON\) with Taylor series \(T\). The remainder from \(h\) is flat
in the normalized \(L^2\) norm. Lemma~\ref{lem:fixedaxis} then
gives flatness of \(\Ecal(O^{-1}u;t)\) in the chosen coordinates.

Write \(u_s=u(s\,\cdot)\), \(h_s=h(s\,\cdot)\). For every fixed smooth test supported in \(B_1\),
\[
 u_s\times\nabla u_s-h_s\times\nabla h_s
 =(u_s-h_s)\times\nabla u_s+h_s\times\nabla(u_s-h_s)
 =O_q(s^q)\quad\text{in }\mathcal D'(B_1).
\]
The first term uses the local energy bound and the second is
integrated by parts. The divergence law for \(u_s\) makes every
Taylor coefficient of \(h\times\Delta h\) vanish, hence \(\ten(T)=0\).

For the axial identity in \eqref{eq:formal} set \(O_s(x)=O(sx)\). On the good sphere of the
preceding proof, of physical radius \(t\in[s/2,s]\), the normal flux
after rotation to \(V\) differs from
\(4\pi m(\delta_{-e_3}-\delta_{e_3})\) in \(\Lstar\) norm by a flat
quantity. In these coordinates the actual normalized cost, after
rotating back, is at least
\[
                       16\pi m+E(h_t)-O_q(t^q)
\]
for every \(q\), by \eqref{eq:flat-mon} and \eqref{eq:crude-rot}
with \(W_1=N\) and boundary error \(CtD_0(t)\). For a replacement
in \(B_{3/4}\), keep the \(m\) downward diameters near the sphere.
Join \(N\) to \(f_t\) in the rotated frame. By
\eqref{eq:shell-energy} and \eqref{eq:residual}, for every \(q\),
\[
 d=D_0(t)+e^{-1/t},\qquad
 E(W)+8\pi\Mmass(J_{\rm res})+d\|\nabla O_t\|_\infty^2=O_q(t^q).
\]
Rotation back preserves both traces and costs \(O_q(t^q)\).

If \(\Def h(0,z)\) has a first nonzero term of degree \(p-1\),
there are \(0<a<b<1/2\) and a unit vector \(\xi\perp N\) such that
\[
 \xi\cdot O_t^{-1}\Def h_t(0,z)\ge c t^p\quad(a<z<b).
\]
Remove one downward unit on this interval and insert the graph in
Lemma~\ref{lem:branch} with amplitude \(\epsilon=t^{p+1}\), supported
in a cylinder contained in \(B_{3/4}\). That calculation applies
to \(h_t\) with one additional term, bounded by
\(C\|\ten(h_t)\|_\infty\int|V_{\epsilon}-N|\), from the first
variation, where \(V_{\epsilon}\) is the inserted graph before
rotation. This term is flat. All constants in the other errors
are uniform since the frames are bounded in \(C^2\). The change
in cost is at most
\[
            -c' t^{2p+1}+C t^{2p+2}(1+|\log t|)+O_q(t^q).
\]
For \(q>2p+1\) the negative term dominates. Minimality therefore
forces the formal identity \(\Def T(0,z)=0\).

Finally \(O_n^{-1}O-\Id\) and its first derivative in the scaled
variables on \(C_t\) are \(\mathcal O_n(t^{n+1})\) after rescaling to \(C_1\).
In \eqref{eq:oriented} the rotation changes the derivative terms
by \(O_n(t^{n+1})\) in scaled \(L^2\). The triangle inequality
for the weighted terms in \eqref{eq:excess}, with the same
connection, gives \eqref{eq:finite}.
\end{proof}

\section{A comparison on cylinders}\label{sec:contract}

The expansion estimates require comparisons on cylinders with
centers on the axis. The two end maps can have different degrees,
while the sum of the graph degree and the signed connection
multiplicity is fixed. The heat flow transfers lost degree to
units of connection, so both ends can be joined to the same
middle trace.

\subsection{Heat flow on an end disk}

We regard the plane with coordinate \(\xi\) as the sphere punctured
at infinity. The measure on this sphere is the round area measure.
A negative unit at a point of a slice contributes \(-4\pi\) to
the upward flux and \(8\pi\) to the transverse mass. In a product
with an interval it is realized by a downward vertical segment.

\begin{lemma}\label{lem:flow}
Let \(F^0\in H^1(\ssph;\ssph)\), \(F^0=N\) on \(\{|\xi|\ge2\}\), and
\[
 \deg F^0\le0,\qquad E_{\ssph}(F^0)\le M,\qquad
 y(0)=E_{\ssph}(F^0)+8\pi\deg F^0\le\delta^2 .
\]
For \(\delta\) small the harmonic map heat flow \(F(t)\) converges in
\(L^2\) to an antiholomorphic or constant map \(G\). For some
\(\alpha>0\),
\begin{equation}\label{eq:flows}
 y(t)\le C\delta^2 e^{-2\alpha t},\qquad
 \int_0^\infty e^{\alpha t}\|F_t\|_2^2\dd t+
       \left(\int_0^\infty\|F_t\|_2\dd t\right)^2\le C\delta^2 ,
\end{equation}
where \(y(t)=E_{\ssph}(F(t))+8\pi\deg F(t)\). Retain each lost
negative unit at its point of concentration. The complete area
traces then agree at singular times and at infinity. For
\(0\le\varphi\in\Lip(\ssph)\), set
\[
 W_\varphi(t)=\int_{\ssph}\varphi^2|dF(t)|^2\,\dd A
                  +8\pi\sum_b\varphi(b)^2 ,
\]
counting units with multiplicity. Then
\begin{equation}\label{eq:flow-m}
 W_\varphi(t)^{1/2}\le W_\varphi(0)^{1/2}
               +2\|\nabla\varphi\|_\infty\int_0^t\|F_t\|_2\dd t ,
                 \qquad 0\le t\le\infty.
\end{equation}
There are no new units on \(|\xi|>4\), and on \(|\xi|\ge5\) one has
\begin{equation}\label{eq:outsideflow}
        |F(t)-N|+|dF(t)|_{\ssph}\le C_M\delta\qquad(0<t\le\infty).
\end{equation}
\end{lemma}

\begin{proof}
Use Struwe's flow with restarts at the weak \(H^1\) limit at each
singular time~\cite{Struwe}. The energy inequality gives a strong
right \(H^1\) trace by lower semicontinuity. Each singular time
costs at least one nonconstant harmonic sphere, so the number of restarts is finite.

On a regular interval of nonpositive degree the excess \(y\)
measures the energy above \(8\pi|\deg F|\). For small excess,
Topping's estimate~\cite{Topping} and energy dissipation give
\[
 y\le C\|F_t\|_2^2,\qquad -y'=2\|F_t\|_2^2\ge 2y/C .
\]
Here \(E\) is twice the energy used in~\cite{Topping}.

At a singular time \(t_*\), write \(e_b,4\pi j_b\) for the energy and
signed area lost at \(b\). On good circles surrounding the singular
points the traces converge uniformly with bounded tangential energy.
Joining by short geodesics costs \(o(1)\) in area. The degree formula
and \(2|F^*\omega|\le|dF|^2\,\dd A\) give
\[
 j_b\in\mathbb Z,\qquad e_b\ge8\pi|j_b|,\qquad
 y(t_*^-)-y(t_*)=\sum_b(e_b+8\pi j_b)\ge16\pi\sum_b(j_b)^+ .
\]
The area limit is unique since on regular intervals
\[
 \left|\frac{\dd}{\dd t}\int\phi F^*\omega\right|
       \le C_M\|\nabla\phi\|_\infty\|F_t\|_2 .
\]
The excess is nonincreasing through a singular time. Since
\(y(0)<16\pi\), each \(j_b\le0\). At the restart,
\[
 \deg F(t_*)=\deg F(t_*^-)-\sum_b j_b,\qquad
 E(F(t_*))\le -8\pi\deg F(t_*)+y(0).
\]
If \(\deg F(t_*)>0\), the degree bound for \(E(F(t_*))\) gives
\(y(0)\ge16\pi\). Thus the degree stays nonpositive and the
regular-interval estimate continues. Retain the preceding units
and add \(-j_b\) negative units at each \(b\).
For \(0<\alpha<1/C\), including all downward jumps,
\[
 y(t)\le e^{-2t/C}y(0),\qquad
 2\int_0^\infty e^{\alpha t}\|F_t\|_2^2\,\dd t
       \le y(0)+\alpha\int_0^\infty e^{\alpha t}y(t)\,\dd t .
\]
Cauchy--Schwarz yields \eqref{eq:flows}. Weighted integration by
parts gives
\[
 W_\varphi'\le4\|\nabla\varphi\|_\infty
                     W_\varphi^{1/2}\|F_t\|_2.
\]
The inequality at each loss follows from \(e_b\ge8\pi|j_b|\).
This proves \eqref{eq:flow-m} for finite times.

By \eqref{eq:flows}, \(F(t)\to G\) strongly in \(L^2\). The
strong--weak product rule gives
\[
 y(t)\to0\quad\Longrightarrow\quad G_1=G\times G_2
 \quad\Longrightarrow\quad\Div(G\times\nabla G)=0 .
\]
Thus \(G\) is smooth by H\'elein~\cite{Helein}. Along regular times
tending to infinity, let \(\lambda,\sigma\) be the energy and signed
area defects. For a.e. disk radius about each fixed center,
\[
  \lambda=-2\sigma\ge0,\qquad
  \sigma(D_r)\in4\pi\mathbb Z,\qquad \lambda(D_r)\in8\pi\mathbb N_0 .
\]
Indeed, take summable squared \(L^2\) errors. Coarea and Fatou give
a further subsequence with bounded tangential energy on the circle,
hence uniform convergence and the same degree calculation. Every
point \(b\) with \(\lambda(\{b\})<8\pi\) has a neighborhood
of zero defect. Thus only finitely many integer units occur. The
area variation bound gives uniqueness of the complete trace, and
\eqref{eq:flow-m} passes to infinity.

Use a cutoff in \eqref{eq:flow-m} vanishing on \(\{|\xi|\le2\}\)
and equal to one on \(U=\{|\xi|\ge3\}\). By \eqref{eq:flows},
\[
 \sup_{t\ge0}\int_U(|dF|^2+|F-N|^2)\,\dd A\le C_M\delta^2 .
\]
This excludes concentration there. We use the following local
estimate on nested exterior sets \(U'\Subset U\). Write
\[
 M_{\rm ext}=\|dF^0\|_{\infty;U}
      +\sup_{t\ge0}\big(\|dF(t)\|_{2;U}+\|F(t)-N\|_{2;U}\big).
\]
Suppose \(F^0\) is smooth on \(U\) and \(M_{\rm ext}\) is small.
Struwe's local regularity~\cite{Struwe} applies on \(U\), including
at the initial time. On a fixed spherical ball \(B_R\Subset U\)
take \(b=\|dF^0\|_{\infty;U}\), set \(v=\max(|dF|,b)\) for \(t\ge0\),
and put \(v=b\) for \(-R^2\le t<0\). The traces agree at zero. The Bochner--Kato inequality and the weak maximum
rule give \((\partial_t-\Delta)v\le C(v+v^3)\) for the extended
function \(v\). Its slice \(L^2(B_R)\) norms are \(O(M_{\rm ext})\).
The parabolic estimate of Song and Waldron~\cite{SongWaldron},
started at \(-R^2\), bounds \(|dF|\) by \(C M_{\rm ext}\) on smaller
balls for all \(t\ge0\). Spatial averaging using \(\|F-N\|_{2;U}\)
gives the same bound for \(|F-N|\). These bounds pass to \(G\)
by \(L^2\) convergence and weak star \(W^{1,\infty}\) compactness.
For \eqref{eq:outsideflow} take \(U=\{|\xi|>3\}\) and
\(U'=\{|\xi|\ge5\}\), so the cutoff estimate gives
\(M_{\rm ext}=O_M(\delta)\).
\end{proof}

\subsection{Contraction with the original end traces}

In a fixed open cylinder write \(u_i=O_iV_i\), \(h_i=O_iN\). Assume
\[
 I_i\text{ integer rectifiable},\qquad
 \Div\Pcal(u_i,I_i)=0,\qquad \sup_i\big(E(u_i)+8\pi\Mmass(I_i)\big)<\infty .
\]
Each pair minimizes under replacements with the same map trace and full normal flux.
For \(\delta_i\downarrow0\) assume
\begin{equation}\label{eq:assumptions}
 \begin{gathered}
 \|\nabla O_i\|_\infty+\|\nabla^2O_i\|_\infty=o(1),\qquad
 \|\ten(h_i)\|_\infty+\|\Def h_i(0,\cdot)\|_\infty=o(\delta_i),\\
 \int\dd\dir_{V_i}+\int|V_i-N|^2\,\dd x+\int r^2\,\dd\mm_{V_i}
                                    \le C\delta_i^2 .
 \end{gathered}
\end{equation}
On each compact subset off the axis assume that \(I_i\) vanishes
for sufficiently large \(i\) and \(V_i-N=o(\delta_i)\) in \(C^1\).
All conditions may be imposed locally on slightly larger cylinders.
A good end is a height with an \(H^1\) map trace and the signed
slice formula for the full normal flux, at which the connection
has zero mass on the end plane.

\begin{lemma}\label{lem:contract}
Let the two good end heights \(a_i\to a\), \(c_i\to c\), \(a<c\),
be interior to the cylinder. Suppose the signed slices of \(I_i\)
there have only negative units, at positions \(b\), and that at both
ends \(e=a_i,c_i\) on a fixed disk one has
\begin{equation}\label{eq:ends}
 \int (|\Def V_i|^2+|V_i-N|^2)\,\dd A+ M_{e,i}\le B_0\delta_i^2,\qquad
 M_{e,i}=\int r^2|\nabla_w V_i|^2\,\dd A+8\pi\sum_b |b|^2.
\end{equation}
Then for \(a<z_0<c\) and any strictly interior subcylinder \(C'\)
between the two ends,
\begin{equation}\label{eq:contract}
 \limsup_{i\to\infty}\delta_i^{-2}\left\{
 \dir_{V_i}(C')-\sum_{e=a_i,c_i}\frac{M_{e,i}}{2|e-z_0|}\right\}\le0.
\end{equation}
\end{lemma}

\begin{proof}
Fix \(A\) large. Choose \(d>0\) with \(D_{4Ad}\) in the given disk
and \(2d<\min(z_0-a,c-z_0)\). Cut \(V_i\) to \(N\) across \(d<r<2d\)
in the small target chart. For the capped map \(V_i^0\) the changes
in oriented cost and moments are \(o_d(\delta_i^2)\). Exactness of
the area form on the cap preserves closedness. The upward flux on
a.e. slice is therefore constant,
\[
 \int D_3(V_i^0)\,\dd A+4\pi I_{i,z}(1)=-4\pi m_i,\qquad
 m_i\in\mathbb Z,\qquad |m_i|\le C ,
\]
Here \(I_{i,z}\) is the signed slice. Integrating
\(2|\Pcal|\le\mm\) in height bounds \(|m_i|\).
By \eqref{eq:ends}, the transverse defect at either end is
below the \(16\pi\) needed for positive graph degree.
The graph and the units have signed degree \(-m_i\), so the
capped graph energy is at most \(8\pi m_i+(B_0+o_d(1))\delta_i^2\).

Apply Lemma~\ref{lem:flow} in \(\xi=w/d\) and retain both the
initial negative units and those lost by the flow. For
\(l=d(1-e^{-\alpha t})\), the layer costs on \(|\xi|\le2A\) satisfy
\[
 \begin{aligned}
 C_A d^2\int_0^\infty\frac{\|F_t\|_2^2}{\alpha d e^{-\alpha t}}\,\dd t
       &\le C_{A,B_0}d\delta_i^2,\\
 \int_0^d\int|\Def F|^2\,\dd A\,\dd l
       &\le\int_0^\infty y(t)\alpha d e^{-\alpha t}\,\dd t
        \le C_{B_0}d\delta_i^2 .
 \end{aligned}
\]
The upper layer reverses the height parametrization and keeps the
downward orientation. The strong initial trace gives the original
capped data. Stokes passes to singular and terminal slices by the
mixed energy bounds, using the atoms supplied by Lemma~\ref{lem:flow}.

Rotate the final value at infinity to \(N\), performing the rotation
gradually across the layer. Its angle is \(O_{B_0}(\delta_i)\) by
\eqref{eq:outsideflow}, so this costs \(O_{A,B_0}(d\delta_i^2)\).
Cut the rotated path to \(N\) on \(A<|\xi|<2A\), leaving the initial
data fixed. The same cost bound follows from
\eqref{eq:outsideflow} and the longitudinal estimate. These operations
preserve the units, by \eqref{eq:exact-rotation} and exactness of the
area form on the exterior cap. At the terminal slice \(F^c\), in the
physical variable \(w\), we have
\begin{equation}\label{eq:terminal}
 \int|\Def F^c|^2\le C_{B_0}\delta_i^2/A^2,\qquad
 \sqrt{M(F^c)}\le\sqrt{M_{e,i}+o_d(\delta_i^2)}
                                +C_{A,B_0}d\delta_i .
\end{equation}
In fact the exterior annulus has spherical diameter \(O(1/A)\), so
the terminal oscillation from \(N\) is at most \(C_{B_0}\delta_i/A\).
The uncut terminal map has zero defect. For the moment in
\eqref{eq:terminal}, use \eqref{eq:flow-m} with
\(\varphi=d|\xi|\) up to \(2A\), cut off before \(3A\).
Its spherical Lipschitz constant is \(O_A(d)\).
The units already present at the end stay at fixed \(w=b\)
during the flow. Their weighted mass \(C_{\mathrm{old}}\) is
constant, and
\[
 \left|\sqrt{x^2+C_{\mathrm{old}}}
             -\sqrt{y^2+C_{\mathrm{old}}}\right|\le|x-y|
 \qquad(x,y\ge0).
\]
Thus including the old units preserves the coefficient one
on the initial square-root moment. The terminal cutoff adds
\(O_{B_0}(d\delta_i)\) in that norm. The moment \(M(F^c)\)
includes all terminal units.

In the remaining length \(l_i=|e-z_0|-d\) take a linear function
\(\gamma\) from one to zero. Use \(F^c(w/\gamma)\) and move the
units at \(b^*\) to \(\gamma b^*\). At each height the factor
\(\gamma^{-2}\) in the squared longitudinal derivative cancels
the planar Jacobian \(\gamma^2\). Since
\(\int_0^{l_i}|\gamma'|^2=1/l_i\), the graph cost in the
longitudinal direction is \(l_i^{-1}\int|w\cdot\nabla_w F^c|^2\).
The transverse Gram matrix differs from half its trace times
the identity by at most \(C|\Def F^c||\nabla_w F^c|\). Hence
\[
 \left|\int |w\cdot\nabla_w F^c|^2-
                  \tfrac12\int r^2|\nabla_w F^c|^2\right|
       \le CAd\,\|\Def F^c\|_2\sqrt{M(F^c)} .
\]
The cost of the units is bounded by
\[
 8\pi l_i\sum_{b^*}\left(\sqrt{1+|b^*|^2/l_i^2}-1\right)
 \le\frac{4\pi}{l_i}\sum_{b^*}|b^*|^2 .
\]
The complete flux on each dilated slice is the push-forward
of the signed area of \(F^c\) and its terminal atoms under
\(w\mapsto\gamma w\). It tends to \(-4\pi m_i\delta_0\) as
\(\gamma\downarrow0\), so both halves have the same middle flux
and map trace \(N\). By \eqref{eq:terminal}, the cost from one end
to the middle is at most
\begin{equation}\label{eq:halfcost}
 \frac{M_{e,i}}{2l_i}+C_{A,B_0,l_i}d\delta_i^2+
                 C_{B_0}l_i\delta_i^2/A^2+o_{A,d}(\delta_i^2).
\end{equation}

Let \(A_i\) be the shortest rotation from \(V_i^0\) to \(V_i\)
on \(r\ge d\), extended by the identity elsewhere. Then
\(\|A_i-\Id\|_{C^1}=o_d(\delta_i)\). Apply \(A_i\) to the whole
competitor \(W\). The traces match by \eqref{eq:exact-rotation}.
For the capped competitor the flux test with \(z\) and
\eqref{eq:halfcost} bound the total mass.
In \eqref{eq:oriented}, Cauchy--Schwarz gives
\[
 |\dir_{A_iW}(\mathcal Z)-\dir_W(\mathcal Z)|
 \le C\|\nabla A_i\|_\infty
          \big(\dir_W(\mathcal Z)^{1/2}+\|\nabla A_i\|_\infty\big)
 =o_{A,d}(\delta_i^2),
\]
where \(\mathcal Z\) is the comparison cylinder.
By \eqref{eq:flows}, \eqref{eq:flow-m} and the factor \(\gamma^2\)
in both slice moments under dilation,
\[
 \|W-N\|_2^2+\int r^2\,\dd\mm_W\le C_{A,B_0,d}\delta_i^2 .
\]
The longitudinal contribution is controlled by the oriented cost.
The same bounds hold after \(A_i\). Rotation by \(O_i\) changes
the difference of oriented costs by at most
\[
 C_{A,B_0,d}\left[
 (\|\nabla O_i\|_\infty+\|\nabla^2O_i\|_\infty)\delta_i^2+
 (\|\ten(h_i)\|_\infty+\|\Def h_i(0,\cdot)\|_\infty)\delta_i\right].
\]
Indeed set \(Y=W-N,\ B_i=O_i^{-1}\Def h_i\) in the expansion of
Lemma~\ref{lem:branch}. The zero trace difference gives the tangential
term \(O_i^{-1}\ten(h_i)\) by parts, and \(N\cdot Y=-|Y|^2/2\).
For the transverse term use
\[
 \left|\int B_i\cdot(Y\times W_2)\right|
 \le\|Y\|_2\big(\|B_i(0,\cdot)\|_\infty\|\nabla W\|_2+
                \|\nabla B_i\|_\infty\|r\nabla W\|_2\big).
\]
The other products contain \(|Y|^2\), \(|Y|\,|\Def W|\) or
\(|Y|\,|W_z|\). The same estimate applies to the restored map
\(A_i W\). Testing the matched physical flux with \(z\) identifies
the physical and oriented cost differences.
In \eqref{eq:halfcost}, changing \(l_i\) to \(|e-z_0|\) in
the first denominator costs \(O(d\delta_i^2)\).
Minimality bounds the upper limit in \eqref{eq:contract} by
\(C_{A,B_0}d+C_{B_0}/A^2\), with the limiting ends and \(z_0\)
fixed. Send \(d\downarrow0\) first and then \(A\to\infty\).
\end{proof}

\section{A common radius for the expansions}\label{sec:radius}

The finite-order estimates allow a different radius at each order.
To obtain a common one, increase the radius at order \(n\) until
either the coefficients or one of the error estimates reaches its
bound. Angular estimates control the spherical error, and the
cylinder comparison controls the remaining error near the poles.

\begin{proposition}\label{prop:common}
Suppose a minimizing pair at an interior point satisfies
\eqref{eq:formal} and \eqref{eq:finite} in fixed coordinates at that
point. Fix a sufficiently large integer \(p_*>13\). There are \(a_*>0\) and \(r_*>0\) such that
\[
 \sqrt{n+1}\sum_{l\le n}\|\pi_l H_n\|_{L^2(\ssph)}
                    \le n^{-p_*}a_*^{-n}
\]
for all sufficiently large \(n\), where \(\pi_l\) denotes projection
onto the spherical harmonics of degree \(l\).
Moreover \(u=\sum_{j\ge0}H_j\) almost everywhere on \(B_{r_*}\), where \(r_*=\vartheta_*a_*\) for any fixed \(0<\vartheta_*<1/(\sqrt3\,\mathrm e)\).
\end{proposition}

\subsection{The choice of radii}

For a homogeneous polynomial \(P\) of degree \(j\), the brackets
denote the angular norm
\[
 [P]_j=\sqrt{j+1}\sum_{\ell=0}^{j}
                \|\pi_\ell(P|_{\ssph})\|_{L^2(\ssph)} .
\]
Here \(\pi_\ell\) projects onto spherical harmonics of degree \(\ell\)
and acts componentwise for vector-valued \(P\). The restriction of
\(P\) has angular degrees at most \(j\), which gives the upper limit
in the sum. All angular norms refer to \(\ssph\).
Put \(E_j=j^{-p_*}\) and \(\lambda_j=j+1/2\) for \(j\ge1\).
Fix \(1<\rho_*<2\) and \(c_*>\sqrt2\,\rho_*\). Choose \(\psi\in C_c^\infty(C_{\rho_*})\) with \(0\le\psi\le1\) and \(\psi=1\) on \(C_1\). Put \(V_n=O_n^{-1}u\). For \(s=t/n\) and
\(x_\pm=\pm t e_3\), write \(\psi_\pm(x)=\psi((x-x_\pm)/s)\) and set
\begin{align}
 d_n(t)&=\sqrt n\,\|u(t\,\cdot)-h_n(t\,\cdot)\|_2,\nonumber\\
 e_n^\pm(t)^2
 &=\frac1s\int\psi_\pm\,\dd\dir_{V_n}+
   \frac1{s^3}\left(\int\psi_\pm |V_n-N|^2\dd x+
                         \int\psi_\pm r^2\,\dd\mm_{V_n}\right).
 \label{eq:tests}
\end{align}
Choose \(\varepsilon_*>0\) so that \(T\mapsto O(T/|T|)\)
is smooth for \(|T-N|\le2\varepsilon_*\), with the section from
Proposition~\ref{prop:jets}. Fix a small interior radius \(a_0\)
and a large \(n_0\). For \(n\ge n_0\), choose \(a_n\le a_0\)
maximal under the bounds on the target chart, the highest
coefficient, and the three errors in \eqref{eq:tests}, namely
\begin{equation}\label{eq:choice}
 \begin{gathered}
 \sup_{B_{a_n\exp(c_*/n)}}|T_n-N|\le\varepsilon_*,\qquad
 a_n^n[H_n]_n\le E_n,\\
 \max(d_n(t),e_n^+(t),e_n^-(t))\le E_n(t/a_n)^{\lambda_n}
                                      \quad (0<t\le a_n).
 \end{gathered}
\end{equation}
For fixed \(n\) the cylindrical terms are \(\mathcal O_n(t^{n+1})\)
by \eqref{eq:finite} on a larger cylinder. For the spherical term
use the one-dimensional trace inequality on a comparable annulus
and
\[
 |\partial_R V_n|\le|\partial_z V_n|+(r/R)|\nabla_w V_n|,
                \qquad R=|x|.
\]
It has the same bound. This proves \(a_n>0\). The spherical traces
are continuous into \(L^2\) at positive radii and the weights in
\eqref{eq:tests} are smooth. The normalized errors tend to zero
at \(t=0\) for fixed \(n\). Consequently, if \(a_n<a_0\) at least
one constraint is an equality.

Suppose \(\inf_{n\ge n_0}a_n=0\). Write
\(c_n=\max_{n_0\le j\le n}\log(1/a_j)\). Along a subsequence of
new maxima, with \(k=\lfloor n/2\rfloor\),
\begin{equation}\label{eq:rec}
         a=a_n\longrightarrow0,\qquad c_n-c_k\ge n^{-1/2}.
\end{equation}
Otherwise the last new maximum in each dyadic block
\([2^l,2^{l+1})\) would increase the running maximum from the
preceding block by at most \(2^{-l/2}\). The sum is finite.

Rescale \(B_a\) to \(B_1\), pushing the connection forward as
a one-current. In these coordinates \(u,J,T_j,h_j\) denote the
rescaled objects, and \(T_j=\sum_{i\le j}B_i\) with \(B_j=a^jH_j\).
Set \(\beta_j=[B_j]_j\), \(E=E_n\) and \(\lambda=\lambda_n\).
The tests \(d_j,e_j^\pm\) are now evaluated at the rescaled radii.
The separation between \(a\) and the earlier radii in \eqref{eq:rec}
gives, for each fixed \(C_0\),
\begin{equation}\label{eq:half}
 \begin{gathered}
 \eta_n=\sum_{j=1}^n(j+1)^{12}\beta_j=o(1),\qquad
 \sup_{n/9\le j\le n}\beta_j\le CE,\\
 \beta_j\le j^{-p_*}e^{-j/\sqrt n}\quad(n_0\le j\le k),\\
 \max(d_k(t),e_k^+(t),e_k^-(t))
     \le CE e^{-\sqrt n/3}t^{k+1/2}\qquad(0<t\le e^{C_0/n}).
 \end{gathered}
\end{equation}
Indeed \(a_j\ge a\) for \(n_0\le j\le n\), and \(a_j/a\ge e^{1/\sqrt n}\) for \(n_0\le j\le k\). For each fixed \(j\ge1\), \(\beta_j\to0\). Since \(\sum j^{12-p_*}<\infty\), dominated convergence gives \(\eta_n=o(1)\) and
\[
 \max_{j\le n}\big(\|T_j-N\|_{C^2}+\|h_j-N\|_{C^2}\big)=o_{C_0}(1)
 \quad\text{on }B_{\exp(C_0/n)}.
\]
This excludes equality in the first constraint of \eqref{eq:choice}.

\subsection{Estimates for the polynomial tails}

In this subsection \(P_i,Q_j\) are homogeneous polynomials of degrees
\(i,j\). With the angular norms \([\,\cdot\,]_j\) just defined, the
addition formula and the product rule for spherical harmonics give
\[
 [P_iQ_j]_{i+j}\le C\sqrt{1+\min(i,j)}[P_i]_i[Q_j]_j,\qquad
 [\partial P_i]_{i-1}\le Ci[P_i]_i.
\]
For the first inequality, on two angular components estimate the lower
frequency in the supremum norm. There are at most \(2\min(i,j)+1\)
output degrees. Cauchy--Schwarz in the output and the homogeneous
weights give the bound. For the derivative the angular degrees
change by one, and both the radial and tangential derivatives have
\(L^2\) norm bounded by \(Ci\) times the input norm.

For \(n/3\le j\le n\), the formal equation reads
\[
 \Delta B_j=-\sum_{p+q+l=j}(\nabla B_p:\nabla B_q)B_l,\qquad
 \max(p,q,l)\ge n/9 .
\]
For each term the two smaller indices determine the largest.
At least one of the smaller indices is positive. The weighted
sum \(\eta_n\) absorbs their product bounds, while the largest
factor costs at most \(CnE\) with its single derivative. Hence
\begin{equation}\label{eq:tail}
 [\Delta B_j]_{j-2}\le CnE\eta_n,\qquad
 \sqrt{j+1}\sum_{l<j}(j-l)\|\pi_l B_j\|_2\le CE\eta_n .
\end{equation}
For the second estimate divide by \(j(j+1)-l(l+1)\ge j(j-l)\).

For \(f=|T_n|^2-1\) the formal equations cancel all products of
total degree at most \(n\), counting degrees before differentiation.
Fix the smaller indices with sum \(b\). The largest index \(j\)
satisfies
\[
 j\in(n-b,n]\cap\mathbb Z,\qquad j\ge n/3,\qquad R^{j+b-n-1}\le e^{2C_0}\quad(R\le e^{C_0/n}).
\]
There are at most \(b\) choices for \(j\). The weights in \(\eta_n\) absorb \(b\), the smaller derivative and
the product losses. Hence
\[
 \|f\|_\infty+\sqrt n\|f\|_2+
 \frac Rn\big(\|\nabla f\|_\infty+\sqrt n\|\nabla f\|_2\big)
               \le C_{C_0} E\eta_n R^{n+1},
\]
where functions are evaluated at \(R\theta\). Applying the same
count to the other two equations and using
\[
 |T_n|\ten(h_n)=\Pi_{h_n^\perp}
    (\Delta T_n+|\nabla T_n|^2T_n)-2\nabla|T_n|\cdot\nabla h_n
\]
gives
\begin{equation}\label{eq:tension}
 R^2\big(\|\ten(h_n)\|_\infty+\sqrt n\|\ten(h_n)\|_2\big)
       +R\max_{z=\pm R}|\Def h_n(0,z)|
                   \le o_{C_0}(nE)R^{n+1}.
\end{equation}
Here \(\Pi_{h_n^\perp}\) is orthogonal projection onto the tangent
plane at \(h_n\). In particular the derivative loss on the largest
index in the tension estimate is a single factor \(n\).

\subsection{The equation near the axis}

For any fixed \(\gamma>0\), on
\(\gamma R/n\le r\le R\le1\), the connection is eventually absent and
\begin{equation}\label{eq:offtube}
             |u-N|+R|\nabla u|=o_\gamma(1).
\end{equation}
For \(r\gtrsim R\) use \eqref{eq:finite} at order zero and
Lemma~\ref{lem:epsilon} on balls of radius comparable to \(R\).
If \(r/R\to0\), put \(j=\min(k,\lfloor|z|/(2r)\rfloor)\to\infty\).
Then \(R/r\le C_\gamma j\), and the \(j\)-th weight at \(|z|\)
equals one on \(D=B_{c_\gamma r}(x)\). The moment estimate yields
\[
 \left(\frac{\mm(D)}r\right)^{1/2}
       \le C_\gamma(E_j+r\|\nabla O_j\|_\infty),\qquad
 \sqrmean{D}{|u-h_j|^2}\le C_\gamma E_j .
\]
Lemma~\ref{lem:epsilon} excludes the connection. Apply the mean-value
estimate to \(-\Delta|\nabla u|^2\le2|\nabla u|^4\) using the scaled
gradient bound. This gives
\[
 R|\nabla u(x)|\le C_\gamma(jE_j+R\|\nabla O_j\|_\infty)=o_\gamma(1)
\]
and the mean-square bound gives \eqref{eq:offtube}.

Use a prime for the first two target components, identified with
\(\CC\). Write \(h=h_n=(v,h^3)\), \(u-h=(U,b)\),
\(Y=V_n-N\), and
\[
 B^*=h^3U-vb,\quad K=U\nabla b-b\nabla U,\quad
 L=2(U\nabla h^3-b\nabla v),\quad
 g_0=-h^3\ten(h)' +v\ten(h)^3 .
\]
The conservation law for \(u\) gives
\(\Delta B^*=\Div(K+L)+g_0\).
Let \(\mathfrak R Z=i(O_n Z)'\), so that
\(\mathfrak R(N\times Y)=-B^*\).
Fix \(0<b_*<1/6\) and choose a cutoff \(\chi\) equal to one when
\(nr/|z|\le e^{-b_*\sqrt n/2}\), zero when
\(nr/|z|\ge e^{-b_*\sqrt n/4}\), and affine in the logarithm in
between. Put
\[
 \widetilde B=(1-\chi)B^*,\quad
 \widetilde K=K+\nabla\big(\chi\mathfrak R(N\times Y)\big)
                          -\perpgrad(\chi\mathfrak R Y),
\]
where \(\perpgrad=(-\partial_2,\partial_1,0)\).
Since \(\mathfrak R(N\times Y)=-B^*\), the first correction to
\(K\) accounts for the removal of \(\chi B^*\).
The term with \(\perpgrad\) has zero divergence. Thus the equation
takes the same form for \((\widetilde B,\widetilde K)\). The
cutoff belongs locally to \(H^1\) in three dimensions.
Using \(K_j=\mathfrak R(Y\times\partial_j V_n)+O(|\nabla O_n||Y|^2)\)
and
\[
 V\times V_1=-V_2+V\times\Def V,\qquad V\times V_2=V_1-\Def V,
\]
where subscripts denote derivatives, we get
\begin{equation}\label{eq:cutK}
 |\widetilde K|\le(1-\chi)|K|+
 C\chi\big(|\Def V_n|+|\partial_z V_n|+|\nabla O_n||Y|\big)
                     +C|\nabla\chi||Y|.
\end{equation}

On a cylinder centered at \(\pm t e_3\) of width \(s=t/n\) use
unit coordinates and set \(\epsilon=Et^\lambda\), \(0<t\le1\).
The last two terms in \eqref{eq:cutK} have \(L^1\) norm at most
\(C\epsilon n^{-1/4}\). In fact \(\|\nabla\chi\|_2=O(n^{-1/4})\)
by the logarithmic width of the transition, and the square root
of the volume of its support is exponentially small.
For \(t\le e^{-b_*/\sqrt n}\), the scaled transverse distance where
\(1-\chi\ne0\) is at least \(c e^{-b_*\sqrt n/2}\). The weighted
gradient and map bounds in \eqref{eq:choice} give
\[
              \|(1-\chi)K\|_1\le C\epsilon^2 e^{b_*\sqrt n/2}
                                  =o(\epsilon n^{-1/4}).
\]
For the remaining \(t\), split \(u-h=(u-h_k)+(h_k-h)\).
The first difference has \(L^2\) norm and weighted gradient norm
bounded by \(\epsilon_k=CEe^{-\sqrt n/3}t^{k+1/2}\)
by \eqref{eq:half}. Its unweighted gradient has bounded \(L^2\)
norm and \(L^1\) norm at most \(C\sqrt{\epsilon_k}\), by splitting
at scaled radius \(\sqrt{\epsilon_k}\). The second difference has
scaled \(C^1\) norm at most \(A_0=CnEt^{k+1}\) by summation.
Thus
\[
 \|K\|_1\le C(\epsilon_k+A_0\sqrt{\epsilon_k}+A_0^2)
                                         =o(\epsilon n^{-1/4}).
\]
For the last term use \(2k+2-\lambda\ge1/2\). For the other
terms the exponential factor in \(\epsilon_k\) dominates
\(e^{b_*\sqrt n}\).

Set \(\tau=\log R\), \(W=R^{-\lambda}\widetilde B\) and
\(\widehat g=R^{2-\lambda}g_0\). Fix \(0<\gamma_*<1/8\) and decompose
\[
 F=R^{1-\lambda}(\widetilde K+L)=F^s+F^b,\qquad
 F^s={\bf1}_{r<\gamma_*R/n}R^{1-\lambda}\widetilde K.
\]
A logarithmic time interval of length \(1/n\) in the two caps
is covered by a bounded number of these cylinders with \(t\le1\).
From the unit cylinder coordinates back to the coordinates on
\(B_1\), the \(L^1\) norm of the first-order source acquires the
factor \(s^2\). The angular and logarithmic variables contribute
\(R^{-2-\lambda}\), with \(R/t=e^{O(1/n)}\).
Using \eqref{eq:offtube} for the remaining product and
\eqref{eq:tension} for the last source yields
\begin{equation}\label{eq:sources}
 \begin{gathered}
 \sup_{|I|=1/n}\int_{I\cap(-\infty,0]}\|F^s\|_1\,\dd\tau
                                        \le CE n^{-9/4},\\
 \sup_{\tau\le0}\big(\sqrt n\|F^b\|_2+n^{-1/2}\|\widehat g\|_2\big)
                          =o(E),\qquad
 \sup_{\tau\le0}\|W\|_2\le CE/\sqrt n .
 \end{gathered}
\end{equation}
Suprema for the sources are essential suprema. We have used the
order \(n\) bounds only on the inside of the unit sphere.

\subsection{The spherical harmonic estimates}

Write \(W_j=\pi_j W\) in this subsection. Let \(f_j,q_j,g_j\)
be the degree \(j\) projections of the radial component of \(F\),
the spherical divergence of its tangential component, and \(\widehat g\),
respectively. The polar divergence formula gives
\[
 (\partial_\tau+\lambda-j)(\partial_\tau+\lambda+j+1)W_j
        =(\partial_\tau+\lambda+1)f_j+q_j+g_j .
\]
Put \(\alpha_j=j-\lambda,\ \beta_j^*=-j-1-\lambda\) and
\(\delta_j=|\alpha_j|\ge1/2\). The bounded whole-line kernel is
\[
 (2j+1)G_j(h)=
 \begin{cases}
 {\bf1}_{h>0}(e^{\alpha_j h}-e^{\beta_j^* h}),& j\le n,\\
 -{\bf1}_{h<0}e^{\alpha_j h}-{\bf1}_{h>0}e^{\beta_j^* h},&j>n .
 \end{cases}
\]
Use the continuous values at zero. The derivative jumps by one.
Extend the sources by zero to \(\tau>0\) and write
\(Z_j=((\partial_\tau+\lambda+1)G_j)*f_j+G_j*(q_j+g_j)\).
For fixed \(j\) the convolution is continuous up to zero. By boundedness
at the negative end,
\begin{equation}\label{eq:modes}
 W_j(\tau)=
 \begin{cases}
 Z_j(\tau), &j\le n,\\
 Z_j(\tau)+e^{(j-\lambda)\tau}(W_j(0)-Z_j(0)),& j>n .
 \end{cases}
\end{equation}
The coefficients in the radial kernel have numerators \(j+1\)
and \(-j\). In the tangential term use the orthonormal gradients
of degree \(j\) harmonics divided by \(\sqrt{j(j+1)}\) for \(j>0\).
Both first-order kernels are bounded by \(Ce^{-\delta_j|h|}\).
The zero-order kernel has the additional factor \(1/(1+j)\).

Decompose \(Z_j=Z_j^b+Z_j^s\), including \(g_j\) in \(Z_j^b\).
Parseval applies for each time difference \(h\). For the first- and zero-order kernels respectively,
\[
 \sum_{j\ge0}e^{-2\delta_j|h|}\le\frac{2e^{-|h|}}{1-e^{-2|h|}},\qquad
 \int_{\RR}\left(\sum_{j\ge0}\frac{e^{-2\delta_j|h|}}{(1+j)^2}\right)^{1/2}\dd h\le\frac Cn .
\]
In the second estimate split at \(n/2\), using \(e^{-n|h|/2}\) below and \((1+j)^{-1}\le2/n\) above. The same exponential bounds the tail \(j>2n\). Hence \eqref{eq:sources} gives
\begin{equation}\label{eq:regular-source}
 \sup_{\tau\le0}\left(\sqrt n\sum_{j\le2n}\|Z_j^b(\tau)\|_2+
 n^{3/2}\Big(\sum_{j>2n}\|Z_j^b(\tau)\|_2^2\Big)^{1/2}\right)=o(E).
\end{equation}
For the other source the addition formula, also for the normalized
gradients, gives a factor \(C\sqrt{1+j}\) from \(L^1\) to the
degree \(j\) coefficient norm. Sum the time intervals of length
\(1/n\) with the exponential weight to get
\begin{equation}\label{eq:thin-source}
 \sup_{\tau\le0}\|Z_j^s(\tau)\|_2
       \le C\sqrt{1+j}\,E n^{-9/4}(1+n/\delta_j).
\end{equation}
For every fixed \(A>2\), the sum over \(j\le An\), multiplied by
\(\sqrt n\), is \(O_A(E n^{-1/4}\log(2n))\).

The high modes in \eqref{eq:modes} still depend on the outer trace
\(W(0)\). The lower-order polynomial controls this trace. On the
outer sphere set
\[
 A_*=T_n-T_k,\qquad P_\partial=T_n^3 T_k'-T_k^3 T_n',\qquad
 \mathcal N_n(f)=\sqrt n\sum_l\|\pi_l f\|_2 .
\]
We claim
\begin{equation}\label{eq:outer}
 \begin{split}
 \|W(0)-P_\partial\|_2&=o(E/n^2),\\
 \mathcal N_n(\pi_{>n}P_\partial)+\mathcal N_n(|T_n|^2-1)
                 +\mathcal N_n(|T_k|^2-1)&=o(E).
 \end{split}
\end{equation}
Replace \(u\) by \(h_k\) via \eqref{eq:half}. The deleted caps
and the two normalizing factors contribute at most
\[
 Cn^{-1}e^{-b_*\sqrt n/4}
     + C\|A_*\|_\infty o(E)=o(E/n^2),
 \qquad \|A_*\|_\infty=O(nE).
\]
For degrees above \(n\), order the indices \(l\le j\).
Then \(j>n-l,\ j>n/2\), with at most \(l\) choices of \(j\).
The product bound before \eqref{eq:tail} gives
\[
 CE\sum_{l=1}^n(1+l)^{12}\beta_l=CE\eta_n=o(E).
\]
The length errors obey the same count by formal cancellation and
\eqref{eq:half}.

For \(j\le n\), \(W_j(0)=Z_j(0)\). Equations
\eqref{eq:regular-source}--\eqref{eq:outer} therefore give
\(\mathcal N_n(P_\partial)=o(E)\). The first error in
\eqref{eq:outer} costs only \(O(n)\) in this step.
Multiplication by \(T_j-N\), \(j\le n\), has operator norm \(o(1)\)
in \(\mathcal N_n\). Indeed the product estimate on each pair of
angular components bounds this norm by
\(C\sum_l(1+l)\|\pi_l(T_j-N)\|_2=o(1)\).
Apply this to the identities
\[
 \begin{split}
 2 A_*^3&=|T_n|^2-|T_k|^2-(T_n+T_k-2N)\cdot A_*,\\
 P_\partial&=A_*^3 T_k'-T_k^3 A_*'.
 \end{split}
\]
Absorption gives \(\mathcal N_n(A_*)=o(E)\).
The degree-\(n\) harmonic component of \(A_*\) comes from
\(B_n\), and \eqref{eq:tail} bounds the lower components of \(B_n\).
It follows that \(\beta_n=o(E)\), excluding equality in the
coefficient bound of \eqref{eq:choice}. Since the degree of \(P_\partial\) is at most
\(n+k\), \eqref{eq:modes} now gives, for fixed \(A>2\),
\begin{equation}\label{eq:mode-result}
 \sup_{\tau\le0}\sqrt n\sum_{j\le An}\|W_j(\tau)\|_2=o_A(E),
              \qquad \|\pi_{>2n} W(0)\|_2=o(E/n^2).
\end{equation}

\subsection{The spherical traces}

On \(|\log R|\le C_0/n\) take the harmonic extension
\(H(R\theta)=\sum_{l=0}^n R^l\pi_l A_*(\theta)\) of \(A_*|_{\ssph}\).
By the addition formula and its differentiated version,
\[
 \|H\|_\infty+n^{-1}\|\nabla H\|_\infty+\sqrt n\|H\|_2
 \le C_{C_0}\mathcal N_n(A_*|_{\ssph}).
\]
For \(l\le j\le n\),
\[
 |R^j-R^l|+n^{-1}|\partial_R(R^j-R^l)|
 \le C_{C_0}(j-l)/n .
\]
Apply this to \(A_*-H\) and sum \eqref{eq:tail} over \(k<j\le n\)
to obtain
\[
 \|A_*\|_\infty+n^{-1}\|\nabla A_*\|_\infty+
                         \sqrt n\|A_*\|_2=o_{C_0}(E).
\]
The width \(t/k\) of the region where the lower-order weight is one
is at least \(2t/n\). It contains the support of the order \(n\)
weight at the same height. Apply \eqref{eq:half} and the preceding
estimate on a shell enlarged by a fixed multiple of \(1/n\).
Changing frames from \(O_k\) to \(O_n\) adds \(o_{C_0}(E)\) in
the scaled \(C^1\) norm. This excludes equality in both types of
tests for \(-C_0/n\le\log t\le0\).

For \(\tau_0\le-3/n\) put \(I=(\tau_0-1/n,\tau_0+1/n)\).
Take an angular cutoff \(\zeta_n\) with
\[
 \zeta_n=0\ \text{on }\{n|\theta'|\le\gamma_*\},\qquad
 \zeta_n=1\ \text{on }\{n|\theta'|\ge2\gamma_*\},\qquad |\nabla\zeta_n|\le Cn.
\]
On its support \(\chi=0\). The equation for \(u-h\) off the axis is
\[
 \Delta(u-h)=-|\nabla u|^2(u-h)
              -h\big[(\nabla u+\nabla h):\nabla(u-h)\big]-\ten(h),
\]
where the scalar contraction multiplies \(h\). By
\eqref{eq:offtube} the scaled lower-order coefficients are bounded.
Testing with \(R^{-1-2\lambda}(u-h)\) times squared angular and
time cutoffs, on a slightly larger window, gives
\begin{equation}\label{eq:energy-arc}
 \int_I\left(\|\partial_\tau(\zeta_n W)\|_2^2+
                  \|\nabla_{\ssph}(\zeta_n W)\|_2^2\right)\dd\tau
                         \le CE^2 .
\end{equation}
Indeed the logarithmic derivatives and cutoff derivatives cost
\(O(n)\). The squared integral of \(R^{-\lambda}(u-h)\) in
\(\dd\tau\,\dd A\) is \(O(E^2/n^2)\) by \eqref{eq:choice}, and
the corresponding integral of \(R^{2-\lambda}\ten(h)\) is \(o(E^2)\)
by \eqref{eq:tension}. Differentiating the coefficients in \(B^*\)
only adds bounded terms.

For \(G=\pi_{>An}(\zeta_n W)\), \eqref{eq:energy-arc} bounds
\(\int_I\|G\|_2^2\le CE^2/(An)^2\).
The one-dimensional trace inequality gives
\[
       \|G(\tau_0)\|_2^2\le CE^2(A^{-2}+A^{-1})/n .
\]
On the two omitted caps take \(s=R/n\) and use vertical segments
of length comparable to \(s\) through the sphere. In the cylinders
at \(\pm Re_3\) the integral of
\(|V_n-N|^2+s^2|\partial_z V_n|^2\) is at most
\(Cs^3E^2 R^{2\lambda}\) where the weight is one. The heights on
the caps differ from the center heights by less than \(s/4\).
Thus the vertical trace inequality gives
\(\|R^{-\lambda}(u-h)\|_{L^2(\text{caps})}\le CE/n\).
Outside the caps, \(|u-h|\le C|B^*|\) since both maps are close to \(N\). The low modes of \(W\) satisfy \eqref{eq:mode-result}, and
\[
 \|\pi_{\le An}(\zeta_n W)\|_2\le
 \|\pi_{\le An} W\|_2+\|(1-\zeta_n)W\|_2
 \le o_A(E/\sqrt n)+CE/n.
\]
Combining with the high-mode estimate and sending first \(n\), then \(A\), to infinity gives
\begin{equation}\label{eq:trace-improved}
   \sup_{0<R\le1}\sqrt n\,R^{-\lambda}
                      \|u(R\,\cdot)-h(R\,\cdot)\|_2=o(E).
\end{equation}
The coefficient and spherical bounds are therefore strict.
Only a cylindrical bound can be saturated. The comparison with
order \(k\) near \(R=1\) then puts its height \(t_n\) at a
distance satisfying \(n\log(1/t_n)\to\infty\).

\subsection{Cylinders centered on the axis}

Pass to a subsequence on which the sign of the center is fixed.
Write \(x_n=\sigma t_n e_3\), \(\sigma\in\{-1,1\}\),
\(s_n=t_n/n\), \(\epsilon_n=Et_n^\lambda\).
We first prove that, on compact subsets in the \(\xi\)-coordinates
away from the axis,
\begin{equation}\label{eq:physical}
       \frac{(u-h)(x_n+s_n\xi)}{\epsilon_n}\longrightarrow0
                                           \quad\text{in }C^1.
\end{equation}
Fix \(1/16<\kappa<1/8\) and set \(M=\lfloor n^{1+\kappa}\rfloor\). By the addition formula, \eqref{eq:thin-source} and \eqref{eq:modes}, the terms from \(F^s\) for \(2n<j\le M\), including the homogeneous corrections, have total supremum norm at most
\[
 CE n^{-9/4}\sum_{2n<j\le M}(1+j)\le CE n^{-1/4+2\kappa}=o(E).
\]
The regular contributions and the outer trace cost at most
\(M o(E n^{-3/2})+M o(E/n^2)\) by
\eqref{eq:regular-source} and \eqref{eq:mode-result}.
For \(j\le2n\) use the first estimate in \eqref{eq:mode-result}
and the addition formula. Thus
\begin{equation}\label{eq:largemode}
                \sup_{\tau\le0}\|\pi_{\le M}W\|_\infty=o(E).
\end{equation}
This use of a growing cutoff relies on the separate bound
\eqref{eq:thin-source}.

Fix a ball \(D\) in the \(\xi\)-coordinates with closure disjoint
from the axis. For \(\varphi\in C_c^\infty(D)\) of \(C^8\) norm at
most one, put
\(\Phi_R(\theta)=n^2\varphi((R\theta-x_n)/s_n)\).
On its support \(\chi=0\), \(R/t_n=1+O_D(1/n)\) and \(\tau<0\)
for large \(n\). The angular area is \(O_D(n^{-2})\), and the
time interval has length \(O_D(1/n)\). Therefore
\[
 \|\Phi_R\|_1\le C_D,\quad
 \|(1-\Delta_{\ssph})^4\Phi_R\|_2\le C_D n^9,\quad
 \|\pi_{>M}\Phi_R\|_2\le C_D n(n/M)^8 .
\]
Put \(b_n(\xi)=B^*(x_n+s_n\xi)/\epsilon_n\).
In polar coordinates the factor is bounded by
\[
     \frac{R^{3+\lambda}}{s_n^3\epsilon_n n^2}\le \frac{C_D n}{E}.
\]
Pair \eqref{eq:largemode} with the \(L^1\) bound, and use the
last bound of \eqref{eq:sources} on the tail. This gives
\[
 \sup_{\varphi}\left|\int_D b_n\varphi\,\dd\xi\right|
        \le o_D(1)+C_D n^{1/2}(n/M)^8=o_D(1)\qquad(8\kappa>1/2).
\]
Let \(Z_n\) denote the left-hand side of \eqref{eq:physical}
before taking the limit. In a slightly larger ball,
\[
 |\Delta Z_n|\le C_D(|Z_n|+|\nabla Z_n|)+o_D(1),\quad
 |b_n-Z_n'|+|Z_n^3|\le o_D(1)|Z_n|.
\]
These inequalities follow from \eqref{eq:tension}, \eqref{eq:offtube}
and \((u+h)\cdot(u-h)=0\). Let \(l(\xi)=\mdist(\xi,\partial D)\), and maximize \(l^{8+3}|Z_n|\) at \(\xi_0\) with \(l_0=l(\xi_0)\), \(A=|Z_n(\xi_0)|\). Then
\[
 \sup_{B_{l_0/2}(\xi_0)} |Z_n|\le 2^{8+3}A,\qquad
 l_0\sup_{B_{l_0/4}(\xi_0)}|\nabla Z_n|\le C_D(A+o_D(1)).
\]
Unless \(A=o_D(1)\), a fixed projection of \(b_n\) is at least \(A/3\) on \(B_{c_D l_0}(\xi_0)\) along a subsequence. Testing with a nonnegative bump of amplitude \(c_D' l_0^8\) gives \(l_0^{8+3}A=o_D(1)\). Thus \(Z_n\to0\) locally uniformly and the interior estimates give \eqref{eq:physical}.

In the coordinates \(x=x_n+s_n\xi\), write
\(\widehat V_n(\xi)=V_n(x_n+s_n\xi)\) and push the connection
forward under \(x\mapsto(x-x_n)/s_n\). In these coordinates \(r\)
is the distance to the axis. For \(z_0\) in a fixed bounded interval,
\(n\log(1/t_n)\to\infty\) ensures that, for all sufficiently large
\(n\), the original height in absolute value satisfies
\[
 t'=t_n(1+\sigma z_0/n)\le1 .
\]
The width ratio is \(t'/t_n\). As \(\lambda/n\to1\), the bound
in \eqref{eq:choice} divided by \(\epsilon_n\) satisfies
\[
 \frac{E\,(t')^\lambda}{\epsilon_n}
   =(1+\sigma z_0/n)^\lambda\longrightarrow e^{\sigma z_0}.
\]
With \(\ell_n=t'/t_n\) and
\(\psi_{z_0,n}(\xi)=\psi((\xi-z_0e_3)/\ell_n)\), the cylindrical
test in \eqref{eq:choice} reads
\[
 \begin{aligned}
 &\ell_n^{-1}\int\psi_{z_0,n}\,\dd\dir_{\widehat V_n}\\
 &\quad+\ell_n^{-3}\left(
     \int\psi_{z_0,n}|\widehat V_n-N|^2\,\dd\xi
     +\int\psi_{z_0,n}r^2\,\dd\mm_{\widehat V_n}\right)
     \le \epsilon_n^2\ell_n^{2\lambda}.
 \end{aligned}
\]
Finitely many regions where these weights equal one cover \(r<1/2\)
on a compact cylinder. On the rest use \eqref{eq:physical}.
Local linear growth gives a uniform bound on the total scaled
cost. The frame derivatives tend to zero and \eqref{eq:tension} yields
\[
    s_n^2\|\ten(h)\|_\infty+
       s_n\|\Def h(0,\cdot)\|_\infty=o(\epsilon_n)
\]
on the corresponding sets. Thus the assumptions of
Lemma~\ref{lem:contract} hold with \(\delta_i=\epsilon_n\) on
every fixed compact cylinder.

Fix a cylinder \(C'\) centered on the axis. Take disjoint unit
height intervals \(I_+\) beyond \(C'\) in direction \(\sigma\) and
\(I_-\) centered at \(-\sigma j\), \(j\) large and fixed. Discard
exceptional trace heights, including heights with horizontal mass.
By coarea and the line term in \(\dir_{\widehat V_n}\), the heights
with positive intersections have measure \(O_j(\epsilon_n^2)\).
Over \(I_-\), the weight centered at \(-\sigma j\) equals one
on the inner disk for large \(n\) at fixed \(j\), and
\((1-j/n)^{2\lambda}\le e^{-2j}\).
The contribution on the outer annulus is \(o_j(\epsilon_n^2)\)
by \eqref{eq:physical}. Write \(B_n(e)\) for the left side of
\eqref{eq:ends}. Averaging over the remaining heights gives
\[
 e_\pm\in I_\pm,\qquad
 \epsilon_n^{-2}B_n(e_+)\le C_+,\qquad
 \epsilon_n^{-2}B_n(e_-)\le C(e^{-2j}+j^{-1})
\]
for large \(n\) depending on \(j\), with \(C_+\) independent of \(j\).
Order the two chosen ends by height. Pass to convergent ends
along a subsequence realizing the upper limit on \(C'\).
Their limiting midpoint makes both distances in
\eqref{eq:contract} comparable to \(j\). Thus
\[
 0\le\limsup_n\epsilon_n^{-2}\dir_{\widehat V_n}(C')
          \le C(C_++e^{-2j}+1/j)/j .
\]
Only now let \(j\to\infty\). The normalized oriented cost vanishes
on every fixed cylinder.

The vertical derivative is part of this cost. Integrating along
vertical segments from the interval about \(-\sigma j\), and
averaging the starting point, shows
\[
       \limsup_n\epsilon_n^{-2}\int_{C'}|\widehat V_n-N|^2
                              \le C_{C'}e^{-2j}.
\]
The term involving the vertical derivative is zero for each fixed
\(j\) after taking the upper limit. For the moment use
\(Q=r^2\zeta(w)^2\) with \(\zeta\) equal to one on the given disk
and compactly supported on a larger disk. Closedness of the flux
shows that the variation of the height projection of
\(-2Q\Pcal_{\widehat V_n,3}\) on the interval joining the two
cylinders is bounded by
\[
 C\left(\int r^2\,\dd\mm_{\widehat V_n}\right)^{1/2}
               \left(\int\dd\dir_{\widehat V_n}\right)^{1/2}.
\]
Indeed \(|\nabla Q|\le Cr\) and the transverse flux satisfies the
bound of Lemma~\ref{lem:fixedaxis}. The projected measure has a
\(BV\) density \(b_n\). For \(\pi_z(w,z)=z\), on each fixed interval,
\[
 |Db_n|+\|(\pi_z)_\#(Q\mm_{\widehat V_n})-b_n\,\dd z\|_{\rm TV}
 \le |Db_n|+\|Q\|_\infty\int\dd\dir_{\widehat V_n}=o_j(\epsilon_n^2),
\]
where \(|Db_n|\) denotes total variation on that interval.
By the anchor estimate on \(I_-\), the normalized average of
\(b_n\) there is \(O(e^{-2j})+o_j(1)\). Its variation on the
joining interval is \(o_j(\epsilon_n^2)\), so the same bound
holds for its normalized average over the heights of \(C'\).
Let \(n\to\infty\) and then \(j\to\infty\) to get
\(\epsilon_n^{-2}\int_{C'}r^2\,\dd\mm_{\widehat V_n}\to0\).
On \(C'\supset\spt\psi\), the normalized oriented cost, map error,
and transverse moment now all tend to zero. Their weighted sum
at the contact is one by \eqref{eq:tests}, a contradiction.

\begin{proof}[Conclusion of the proof of Proposition~\ref{prop:common}]
Every possible equality in \eqref{eq:choice} along \eqref{eq:rec}
has been excluded. In the original coordinates
\(a_*=\inf_{n\ge n_0}a_n>0\). Fix \(r_*=\vartheta_*a_*\) with
\(0<\vartheta_*<1/(\sqrt3\,\mathrm e)\).
For the symmetric \(n\)-linear form \(L_n\) of \(H_n\),
polarization and the addition formula give
\[
 \|L_n\|\le\frac{n^n}{n!}\sup_{\ssph}|H_n|
 \le C\mathrm e^n[H_n]_n\le Cn^{-p_*}(\mathrm e/a_*)^n .
\]
Since \(\sum_{i=1}^3|x_i|\le\sqrt3|x|\), the coordinate series converges absolutely on \(B_{r_*}\). Its sum has norm one by \eqref{eq:formal}. For \(0<t<r_*\), \(h_n\) tends uniformly to the sum on \(\partial B_t\), while \eqref{eq:choice} gives
\[
     \|u(t\,\cdot)-h_n(t\,\cdot)\|_2
               \le n^{-1/2}E_n(t/a_*)^{n+1/2}.
\]
Integration in the radial variable proves the assertion.
\end{proof}

\begin{proof}[Equivalence of (1) and (2) in Theorem~\ref{thm:graph}]
A smooth representative gives \eqref{eq:jets} by Taylor's theorem.
A zero-density point is regular by Lemma~\ref{lem:epsilon}. At a
positive-density point apply Proposition~\ref{prop:jets} and then
Proposition~\ref{prop:common} to the same map and the same center.
A smooth harmonic map into the sphere is analytic in the interior
by analytic elliptic regularity~\cite{Morrey}.
\end{proof}

\section{Attainment in the continuous class}\label{sec:reduction}

The density of the energy measure connects attainment with the
local regularity criterion. A boundary stress estimate controls
the density uniformly in the center. The interior comparison
that follows establishes the polynomial expansions required by
that criterion.

\subsection{Uniform estimates at moving centers}

For any minimizing pair Theorem~\ref{thm:structure} supplies a
smooth boundary layer with zero connection. On \(\partial B\) write
\(\nu=x\) for the outward unit normal, \(b=\partial_\nu u\),
and \(t_g=|D_\tau g|^2\), where \(D_\tau g(x)\) is the tangential
differential from \(T_x\partial B\) to \(T_{g(x)}\ssph\).
The Euclidean adjoint \((D_\tau g)^*\) satisfies
\[
 ((D_\tau g)^* b)\cdot Y=b\cdot(D_\tau g\,Y)
 \qquad(Y\in T_x\partial B).
\]
Interior stationarity and integration by parts in the boundary
layer give, for \(X\in C^1(\overline B;\RR^3)\),
\begin{equation}\label{eq:boundary-stress}
 \int_{\overline B}DX:\dd\mathcal G=\int_{\partial B}X\cdot F\,\dd A,
 \qquad F=(t_g-|b|^2)\nu-2(D_\tau g)^*b .
\end{equation}
In particular \(X=x\) gives
\begin{equation}\label{eq:normal-bound}
          \int_{\partial B}|b|^2\,\dd A=
                    \int_{\partial B}t_g\,\dd A-m(g).
\end{equation}
The right-hand side is independent of the pair.

\begin{lemma}\label{lem:uniform}
For \(a\in\overline B\) and \(0<r<s<1\) one has
\begin{equation}\label{eq:uniform}
 \Theta(a)\le \mm(B_r(a))/r+C_g r,\qquad
 \mm(\overline B_r(a))/r\le \mm(B_s(a))/s+C_g s ,
\end{equation}
where one may take
\(C_g=16\pi\|D_\tau g\|_\infty^2+
8\sqrt\pi\,\|D_\tau g\|_\infty\|D_\tau g\|_2\).
The density is zero on the boundary.
\end{lemma}

\begin{proof}
Set \(\rho=|x-a|\), \(n=(x-a)/\rho\) and
\(2\CT=\Id\,\mm-\mathcal G\ge0\). The radial contraction
\(n\cdot(\dd\CT\,n)=(n\otimes n):\dd\CT\) is a nonnegative
measure with no atom at \(a\) by linear growth. Testing
\eqref{eq:boundary-stress} by \((x-a)\chi(\rho)\) and approximating
radial cutoffs gives
\begin{equation}\label{eq:monoall}
 \dd\left(\frac{\mm(B_r(a))}{r}\right)=
 \frac2r\,\rho_\#(n\cdot(\dd\CT\,n))-
 \frac1{r^2}\left(\int_{\partial B\cap B_r(a)}
              (x-a)\cdot F\,\dd A\right)\dd r .
\end{equation}
Here \(n\cdot(\dd\mathcal G\,n)=\dd\mm-2n\cdot(\dd\CT\,n)\).
On \(A_r=\partial B\cap B_r(a)\), use
\((x-a)\cdot\nu\ge0\) and \(\HH^2(A_r)\le16\pi r^2\) to obtain
\[
 \int_{A_r}(x-a)\cdot F\,\dd A
 \le r\,\HH^2(A_r)\|D_\tau g\|_\infty^2+
    2r\,\HH^2(A_r)^{1/2}\|D_\tau g\|_\infty\|b\|_2
 \le C_g r^2
\]
by \eqref{eq:normal-bound}.
Thus \(\mm(B_r(a))/r+C_g r\) is nondecreasing.
Approach \(r\) from above for the closed ball and \(s\) from below
for the open ball. At a boundary point the boundary layer gives zero density.
\end{proof}

A single-center test follows by completing the square in the
boundary stress. For \(a\in B\), \(v\in\RR^3\), and \(n\) as above,
define the scalar \(w\) and tangential vector \(T_a\) on \(\partial B\) by
\[
 w=(n+v)\cdot\nu,\qquad T_a=n+v-w\nu,\qquad
 H_g(a,v)=\int_{\partial B}
             \left(w t_g+\frac{|D_\tau g\,T_a|^2}{w}\right)\dd A ,
\]
We require \(\min_{\partial B}w>0\).

\begin{proposition}\label{prop:test}
If at some \(a\in B\) one has \(H_g(a,v)\le16\pi\) for one
admissible \(v\), then \(a\) is regular with zero connection on
a neighborhood, for every minimizing pair.
\end{proposition}

\begin{proof}
In \eqref{eq:boundary-stress} take
\(X=v+(x-a)/\max(\rho,\varepsilon)\), first for radii with
\(\mm(\partial B_\varepsilon(a))=0\), by smoothing at the corner.
Inside the small ball the integral is \(\mm(B_\varepsilon(a))/\varepsilon\).
Outside, the derivative is \((\Id-n\otimes n)/\rho\).
Letting \(\varepsilon\downarrow0\) and completing the square gives
\begin{equation}\label{eq:trace-pressure}
 \Theta(a)+2\int_{\overline B\setminus\{a\}}
       \frac{n\cdot(\dd\CT\,n)}{\rho}
 +\int_{\partial B} w\left|b+\frac{D_\tau g\,T_a}w\right|^2\dd A
                                           =H_g(a,v).
\end{equation}
If \(\Theta(a)>0\), Theorem~\ref{thm:structure} forces equality
with \(16\pi\), and \(\partial_\rho u=0\) almost everywhere.
The map is constant along rays from \(a\), and its tangent map
is constant by Theorem~\ref{thm:structure}. Hence \(g\) is constant,
which would give \(m(g)=0\) and contradict \(\Theta(a)>0\).
Thus \(\Theta(a)=0\) and Lemma~\ref{lem:epsilon} applies.
\end{proof}

For \(v=0\) put \(p_a(x)=(x-a)/|x-a|\) and \(h=g\circ p_a^{-1}\).
The stretches of \(p_a\) along \(T_a\) and its orthogonal direction
are \(w/\rho\) and \(1/\rho\). If \(g\) is onto, the area formula gives
\[
 H_g(a,0)=E_{\ssph}(h)\ge 2\int_{\ssph}\#h^{-1}(y)\,\dd A_y
 \ge16\pi ,
\]
since \(\deg h=0\) gives both signs at every regular value.
Equality implies weak conformality. Then \(\ten(h)=0\) on
\(\{\operatorname{rank}dh=2\}\cup\operatorname{int}\{dh=0\}\), hence
everywhere by continuity. This contradicts the nonzero degree of a
nonconstant harmonic two-sphere in \(\ssph\). Thus \(H_g(a,0)>16\pi\).

\subsection{Proof of Theorem~\ref{thm:main}}

The fixed-exterior approximation in Section~\ref{sec:prelim} permits
smooth minimizing sequences. By the joint compactness argument of
Proposition~\ref{prop:pair}, each \(\lambda\in\mc\) is a minimizing
pair's energy measure of mass \(m(g)\). The set \(\mc\) is weak star
compact.

Suppose \(\lambda_i\in\mc\) converge to \(\lambda\), \(a_i\to a\)
and \(r_i\downarrow0\). For \(0<s<1\), \eqref{eq:uniform} and
the closed-set bound give
\begin{equation}\label{eq:moving}
 \limsup_i\frac{\lambda_i(\overline B_{r_i}(a_i))}{r_i}
       \le\frac{\lambda(\overline B_s(a))}{s}+C_g s .
\end{equation}
Indeed \(B_s(a_i)\subset\overline B_{s+\epsilon}(a)\) for large
\(i\), and then \(\epsilon\downarrow0\). Insert
\(\Theta_{\lambda_i}(a_i)\le
\lambda_i(\overline B_{r_i}(a_i))/r_i+C_g r_i\) from \eqref{eq:uniform}
in \eqref{eq:moving}. Comparison at \(s,(1+\epsilon)s\) gives the
same limiting density for closed and open balls. Let \(s\downarrow0\).
The density is upper semicontinuous in \((\lambda,a)\), so the
maxima exist. Theorem~\ref{thm:structure} and \eqref{eq:uniform}
give a bounded range for \(q\) in \(16\pi\mathbb N_0\), so its
minimum is attained as well.

For any subsequence with energy measures converging to \(\lambda\)
and every fixed \(r>0\),
\begin{equation}\label{eq:port}
 \sup_a\frac{\lambda(B_r(a))}{r}\le
 \liminf_l C_r(v_{i_l})\le\limsup_l C_r(v_{i_l})
             \le\sup_a\frac{\lambda(\overline B_r(a))}{r}.
\end{equation}
Use open balls at fixed centers and closed balls of radius
\(r+\epsilon\) along convergent near-maximizing centers, then let
\(\epsilon\downarrow0\). For \(Q_r(\lambda)=\sup_a
\lambda(\overline B_r(a))/r\) and extremizers \(\lambda_-,\lambda_+\)
of \(q\) on \(\mc\), \eqref{eq:port} and \eqref{eq:uniform} give
\[
 \begin{aligned}
 q(\lambda_-)-C_g r&\le\liminf_i C_r(v_i)\le Q_r(\lambda_-),\\
 q(\lambda_+)-C_g r&\le\limsup_i C_r(v_i)\le\sup_{\lambda\in\mc}Q_r(\lambda).
 \end{aligned}
\]
Use cluster measures of the fixed-radius extremizing subsequences
for the first lower and second upper bounds, and subsequences
converging to \(\lambda_\pm\) for the other bounds. Now compactness
and \eqref{eq:moving} give
\[
 \limsup_{r\downarrow0}Q_r(\lambda_-)\le q(\lambda_-),\qquad
 \limsup_{r\downarrow0}\sup_{\lambda\in\mc}Q_r(\lambda)\le q(\lambda_+).
\]
Together these bounds prove \eqref{eq:two-limits}.

\emph{\((1)\Rightarrow(3)\Rightarrow(4)\).}
A minimizer in \(\Ccal_g\) has \(L_g=0\) and minimizes \(R_g\)
by \eqref{eq:relaxation}. Equation \eqref{eq:first} and the
local hemisphere equations give smoothness up to \(\partial B\).
For the constant minimizing sequence,
\(C_r(u)\le(4\pi/3)\|\nabla u\|_\infty^2r^2\).
This gives (3) and, for a sufficiently small fixed \(r\), (4).

\emph{\((4)\Rightarrow(2)\).}
Choose a cluster measure \(\lambda\) along a subsequence realizing the lower limit at this \(r\). For its pair, \eqref{eq:port} and \eqref{eq:uniform} imply
\[
 \Theta(a)\le \lambda(B_r(a))/r+C_gr\le\liminf_i C_r(v_i)+C_gr<16\pi .
\]
Theorem~\ref{thm:structure} gives \(\Sigma=\varnothing\).

\emph{\((2)\Rightarrow(1)\).}
Theorem~\ref{thm:graph} gives smoothness near \(\Sigma\).
Theorem~\ref{thm:structure} gives it on \(B\setminus\Sigma\) and
up to \(\partial B\). The representatives agree everywhere on
overlaps because they agree a.e. Thus \(u\in\Ccal_g\), and
\begin{equation}\label{eq:final-squeeze}
        m(g)\le E(u)\le E(u)+8\pi\Mmass(J)=m(g)
\end{equation}
gives both (1) and \(J=0\). Equality of the gradient norms gives
strong \(H^1\) convergence along the selected recovery subsequence.
Equation \eqref{eq:first} proves the final assertion.
\hfill\(\square\)

\subsection{Restriction and uniqueness}
Let \(\M_g=\operatorname{argmin}_{H^1_g}R_g\). The boundary part
of Theorem~\ref{thm:structure} holds for every \(u\in\M_g\).
For a corresponding pair let \(K\) denote the closed set where
the map is not smooth on any neighborhood with zero connection.
This convention includes regular graph points that carry a
connection. The boundary layer and Lemma~\ref{lem:epsilon} give
\begin{equation}\label{eq:K}
 K\Subset B,\qquad \HH^1(K)<\infty.
\end{equation}
For the measure bound, each point of \(K\) has a total density
bounded below by a positive constant. The interior
monotonicity formula gives \(\mm(B_r(p))\ge c r\) at all
sufficiently small scales there. A disjoint-ball selection
and the total mass bound give \eqref{eq:K}. Off \(K\),
the harmonic map equation is an analytic elliptic system.
Consequently \(u\) is real analytic there.

\begin{proposition}\label{prop:restriction}
Suppose \(D=B_s(p)\Subset B\) and \(\partial D\cap K=\varnothing\).
The trace \(u(p+s\,\cdot)\) on \(\SSph^2\) is real analytic and
of degree zero, and \(u(p+s\,\cdot)\) on \(B\) is its unique
relaxed minimizer, up to equality almost everywhere.
\end{proposition}

\begin{proof}
On a neighborhood of \(\partial D\), \(u\) is smooth and \(J=0\). Hence
\[
 4\pi\deg(u|_{\partial D})=\int_{\partial D}u^*\omega
 =\int_{\partial D}D(u)\cdot\nu\,\dd A=0
\]
by the closed full flux. Since \(J=0\) near \(\partial D\), its normal flux is \(u^*\omega\).
A minimizing pair with this trace can be pasted to the exterior.
Both costs scale by \(s\), giving minimality on the unit ball.

Paste any second minimizing pair into the same exterior.
The full-trace test gives a relaxed minimizer \(u'\) on \(B\).
For its recovery pair let \(K'\) be as in \eqref{eq:K}. Put
\(S=K\cup K'\), \(U=B\setminus S\). For \(x,y\in U\),
\[
 \pi_x(z)=\frac{z-x}{|z-x|},\qquad
 \HH^2(\pi_x(S)\cup\pi_y(S))=0.
\]
The projections are Lipschitz on the compact set \(S\), since the
centers lie off \(S\). Polar integration makes the excluded cones
volume-null, so almost every \(z\in B\) gives
\([x,z]\cup[z,y]\subset U\). Analyticity extends equality from the common outer collar
to \(U\), which has full measure in \(B\).
\end{proof}

\begin{proof}[Proof of Theorem~\ref{thm:reduce}]
If \(m_{H^1}(g)=m(g)\), then for \(u\in\M_g\)
\[
 m(g)=E(u)+8\pi L_g(u)\ge E(u)\ge m_{H^1}(g)=m(g).
\]
Thus \(L_g(u)=0\) and \(u\) minimizes \(E\). At an interior point
\(p\), the dilates have bounded local energy by monotonicity.
Strong interior compactness for ordinary minimizers~\cite{SU}
gives strong \(H^1_{\rm loc}\) convergence to the constant tangent
from Theorem~\ref{thm:structure}. Hence \(\Theta(p)=0\).
Lemma~\ref{lem:epsilon} and boundary regularity yield
\(u\in C^\infty(\overline B;\ssph)\).

By \eqref{eq:relaxation} and Stokes's theorem,
\((2)\Rightarrow(1)\Rightarrow(3)\).
Assume (3) and take a singular relaxed minimizer \(u\).
Choose \(s<1\) with \(K\subset B_s\Subset B\) and put
\(f=u(s\,\cdot)|_{\partial B}\). Proposition~\ref{prop:restriction}
and the preceding argument give
\[
 f\in C^\omega(\partial B;\ssph),\qquad
 \deg f=0,\qquad \M_f=\{u(s\,\cdot)\},\qquad m_{H^1}(f)<m(f).
\]
By (3) a minimizer \(v\in\Ccal_f\) exists. It has \(L_f(v)=0\), so
\(v\in\M_f\). Continuity and the local ratio equations in a target
cap give interior smoothness, a contradiction.
\end{proof}

\begin{remark}
Theorem~\ref{thm:reduce} changes the boundary value when restricting
to a smaller ball. At a single prescribed trace, finding one continuous
minimizer supplies one regular limit. The upper limit in
\eqref{eq:two-limits} vanishes for every minimizing sequence of that
trace if and only if every relaxed minimizer is regular. Indeed one
may start with a recovery sequence for any prescribed relaxed
minimizer, and conversely use \eqref{eq:final-squeeze} on each limit.
\end{remark}

\subsection{A finite-order formulation}

We return to the best polynomial approximation \(P_{j,s}\) and
its error \(D_j(a,s)\) from Section~\ref{sec:main}.
For each fixed \(j\), \eqref{eq:jets} at order \(j\) is equivalent to
\(D_j(a,s)=O_j(s^{j+1})\). Indeed for \(1/2\le t\le1\),
\[
 \|P_{j,ts}-P_{j,s}(t\,\cdot)\|_{L^2(B_1)}
                   \le D_j(a,ts)+t^{-3/2}D_j(a,s).
\]
By equivalence of polynomial norms the degree \(l\) homogeneous
coefficient, divided by \((ts)^l\) on the smaller ball and \(s^l\)
on the larger, changes by at most \(C_j s^{j+1-l}\) for \(l\le j\).
Dyadic summation and comparison of intermediate radii give a unique
limit for each coefficient. Inserting them proves \eqref{eq:jets}.

Fix \(\vartheta_1=\tfrac14\) for the positive-order estimates below.
The approximation condition can be weakened to
\begin{equation}\label{eq:finite-obstruction}
      \sup_{0<s<s_j} s^{-j-\vartheta_1}D_j(a,s)<\infty
                       \quad\text{for each }j\ge0 .
\end{equation}
Apply the coefficient summation at order \(j+1\) and truncate at degree \(j\) to recover \eqref{eq:jets}. Thus failure of universal attainment would give, by Theorem~\ref{thm:reduce}, a real-analytic trace and a point \(a\) with
\[
 \Theta(a)=16\pi m>0,\qquad
 j_*=\min\{j\ge0:\limsup_{s\downarrow0}s^{-j-\vartheta_1}D_j(a,s)=\infty\}.
\]
The estimates starting in Section~\ref{sec:all-orders} exclude this alternative.

\subsection{Concentration along a tangent line}\label{sec:line}

If the polynomial error exceeds the decay rate at some order,
its normalized \(L^2\) mass concentrates along a tangent line.
The line is selected with the subsequence of scales, before any
first-order expansion is available.

\begin{proposition}\label{prop:remainder}
Let \(a\in\Sigma\) and fix \(j\ge0\) and \(0<\alpha<1\).
Suppose that
\[
      \limsup_{s\downarrow0}s^{-j-\alpha}D_j(a,s)=\infty.
\]
There are \(s_i\downarrow0\) and a tangent line \(\ell\) at \(a\),
in coordinates centered at \(a\), such that, for
\[
 W_i(x)=\frac{u(a+s_i x)-P_{j,s_i}(x)}{D_j(a,s_i)},
\]
one has
\begin{equation}\label{eq:normalized-line}
 \begin{gathered}
 W_i\rightharpoonup0\quad\text{in }L^2_{\rm loc}(\RR^3),\qquad
 W_i\longrightarrow0\quad\text{in }L^2_{\rm loc}(\RR^3\setminus\ell),\\
 \|W_i\|_{L^2(B_1)}=1,\qquad
 \|W_i\|_{L^q(B_1)}\longrightarrow0\quad(1\le q<2).
 \end{gathered}
\end{equation}
In particular every local weak limit of \(|W_i|^2\dd x\) is
supported on \(\ell\) and has mass at least one on \(\overline B_1\).
\end{proposition}

\begin{proof}
Fix \(s_0<\mdist(a,\partial B)\). The function \(D_j(a,s)\)
is continuous for \(0<s\le s_0\), by continuity of dilations in
\(L^2\) and of the orthogonal projection. Take successive maxima of
\(s^{-j-\alpha}D_j(a,s)\) on intervals \([t,s_0]\), \(t\downarrow0\).
We can thus choose \(s_i\downarrow0\) with \(\epsilon_i=D_j(a,s_i)>0\)
such that
\begin{equation}\label{eq:best-scale}
 D_j(a,R s_i)\le R^{j+\alpha}\epsilon_i
                         \qquad (1\le R\le s_0/s_i).
\end{equation}
Set \(U_i=u(a+s_i\,\cdot)\), \(P_i=P_{j,s_i}\). By
Theorem~\ref{thm:structure} and Proposition~\ref{prop:tangent-compactness}
we can pass to a subsequence on which \(U_i\to N\) strongly in
\(L^2_{\rm loc}\) for some \(N\in\ssph\). Thus \(\epsilon_i\to0\)
and \(P_i\to N\) smoothly on compact sets by finite dimensionality.
The energy and flux of the rescaled pairs converge to
\(8\pi m\HH^1\restr{\ell}\) and \(4\pi m e\HH^1\restr{\ell}\),
where \(e\) is a unit vector along \(\ell\). In particular
\begin{equation}\label{eq:derivative-line}
 \partial_e U_i\longrightarrow0\ \text{in }L^2_{\rm loc}(\RR^3),
 \qquad U_i\longrightarrow N\ \text{in }C^1_{\rm loc}(\RR^3\setminus\ell).
\end{equation}
Indeed, \(|\partial_e U_i|^2\dd x\) is bounded by the rescaled
energy measure minus twice the component of the rescaled flux along
\(e\). This nonnegative difference tends to zero. Away from the
line use Lemma~\ref{lem:epsilon} on finitely many balls.

We first establish the growth bound
\begin{equation}\label{eq:W-growth}
       \|W_i\|_{L^2(B_R)}\le C_{j,\alpha}R^{j+\alpha+3/2}
                         \qquad (1\le R\le s_0/(2s_i)).
\end{equation}
Put \(Q_k(x)=P_{j,2^ks_i}(2^{-k}x)\). By \eqref{eq:best-scale},
\(\|U_i-Q_k\|_{L^2(B_{2^k})}
 \le \epsilon_i2^{k(j+\alpha+3/2)}\).
Apply the triangle inequality to \(Q_{k+1}-Q_k\) on \(B_{2^k}\) and scale this polynomial to \(B_{2^l}\). For \(2^{l-1}<R\le2^l\),
\[
 \|W_i\|_{2;B_R}\le C_j2^{l(j+3/2)}
 \left(2^{l\alpha}+\sum_{k<l}2^{k\alpha}\right)
 \le C_{j,\alpha}R^{j+\alpha+3/2},
\]
which is \eqref{eq:W-growth}.

After another subsequence \(W_i\rightharpoonup W\) in \(L^2_{\rm loc}\).
For the polynomial field \(P_i\), the cross product convention gives
\[
 P_i\times\Delta P_i=\sum_{j=1}^3\partial_j(P_i\times\partial_jP_i).
\]
The sphere constraint and the rotation conservation law give
\begin{equation}\label{eq:poly-source}
 \begin{split}
 A_i:=\frac{|P_i|^2-1}{\epsilon_i}
      &=-(U_i+P_i)\cdot W_i,\\
 B_i:=\frac{P_i\times\Delta P_i}{\epsilon_i}
      &=-\Div(P_i\times\nabla W_i+W_i\times\nabla U_i).
 \end{split}
\end{equation}
On each fixed ball, integration by parts and Cauchy--Schwarz give
\[
 \|P_i\times\nabla W_i\|_{H^{-1}}\le C\|P_i\|_{C^1}\|W_i\|_2,\qquad
 \|W_i\times\nabla U_i\|_1\le\|W_i\|_2\|\nabla U_i\|_2\le C .
\]
Thus \(A_i,B_i\) are distributionally bounded polynomials of bounded
degree. Testing against a finite family separating their coefficients
on \(B_1\) gives, along a subsequence,
\[
 (A_i,B_i)\longrightarrow(A,B)\quad\text{in }C^\infty_{\rm loc},
 \qquad A=-2N\cdot W .
\]

The product \(W_i\times\nabla U_i\) may have a measure limit
\(T\) even though the map gradients converge smoothly off the
line. Its columns are indexed by the domain directions. By \eqref{eq:derivative-line}, \(T\) is supported
on \(\ell\) and \(Te=0\). The second equation yields
\begin{equation}\label{eq:line-source}
                 B=-N\times\Delta W-\Div T .
\end{equation}
For \(x=(x',z)\), \(e=e_3\), let
\(\psi_d=x_k\chi(x'/d)\varphi(z)\), \(k=1,2\), with
\(\chi,\varphi\) smooth and compactly supported, \(\chi=1\) near zero.
Put \(U_d=\spt\psi_d\). Then
\[
 \nabla\psi_d|_\ell=e_k\varphi,\qquad
 |U_d|\le Cd^2,\qquad\|\Delta\psi_d\|_\infty\le C/d .
\]
Testing \eqref{eq:line-source} yields
\[
 |\langle Te_k,\varphi\rangle|
 \le\|B\|_{2;U_d}\|\psi_d\|_2+C\|W\|_{2;U_d}\longrightarrow0 .
\]
Thus \(T=0\).

With \(T=0\), the polynomial identities for \(A\) and \(B\) show
that the normal and tangential components of \(\Delta W\) are
polynomials. The growth bound \eqref{eq:W-growth} makes \(W\) tempered,
so
\[
 \Delta W\text{ polynomial}\ \Longrightarrow\
 \spt\widehat W\subset\{0\}\ \Longrightarrow\ W\text{ polynomial}.
\]
By \eqref{eq:W-growth} and \(\alpha<1\), \(\deg W\le j\). Orthogonality to polynomials of degree at most \(j\) on \(B_1\) gives \(W=0\).

It remains to prove strong convergence away from \(\ell\).
On such a compact subset, \eqref{eq:derivative-line} and the
derivative of the first equation in \eqref{eq:poly-source} imply
\[
 |\nabla W_i|\le C\big(|P_i\times\nabla W_i|+1+|W_i|\big)
\]
for large \(i\). Here \(P_i\) and \(U_i+P_i\) are uniformly close
to \(N\) and \(2N\). For a smooth cutoff \(\eta\) supported in this
region test the second equation with \(\eta^2 P_i\times W_i\).
The leading integral is \(\int\eta^2|P_i\times\nabla W_i|^2\).
The absolute value of the remaining terms is bounded by
\[
 C_\eta\int_{\spt\eta}(1+|W_i|^2)
       +C_\eta\int_{\spt\eta}|\eta|\,|W_i|\,|\nabla W_i|.
\]
Absorption gives a local \(H^1\) bound, hence strong \(L^2\) convergence
off \(\ell\) by Rellich compactness. For
\(T_d=B_1\cap\{\mdist(x,\ell)<d\}\) and \(1\le q<2\),
\[
 \limsup_i\|W_i\|_{L^q(B_1)}\le |T_d|^{1/q-1/2}
       \sup_i\|W_i\|_{L^2(B_1)}\longrightarrow0
       \quad(d\downarrow0).
\]
The closed-set bound on \(\overline B_1\) gives the measure assertion.
\end{proof}

\begin{proof}[Proof of the remaining assertion of Theorem~\ref{thm:graph}]
At a regular point let \(\Pi_j\) be the polynomial projection on \(B_1\).
If the Taylor series terminates at order \(\le j\), then \(D_j=0\)
for small \(s\). Otherwise let \(H_k\) be its first nonzero term of
order \(k>j\). Then
\[
 s^{-k}(u_{a,s}-P_{j,s})\to (1-\Pi_j)H_k\ne0
       \quad\text{in } L^2(B_1),
\]
The nonzero polynomial limit has positive \(L^1\) and \(L^2\)
norms, giving \eqref{eq:ratio}.

Conversely let \(\Theta(a)>0\). For each \(k\) select \(j>k\)
satisfying \eqref{eq:ratio}. Proposition~\ref{prop:remainder} with
\(\alpha=\vartheta_1\) gives \(D_j(a,s)=O(s^{j+\vartheta_1})\).
Dyadic summation as in \eqref{eq:finite-obstruction} gives a fixed
\(P_j\). Its truncation \(P_k\) satisfies
\[
 \|u_{a,s}-P_k(s\,\cdot)\|_{2;B_1}
 \le C_j s^{j+\vartheta_1}+C_{P_j}s^{k+1}=O(s^{k+1}).
\]
Apply Section~\ref{sec:radius} to \eqref{eq:jets}. For \(\Theta(a)=0\)
use Theorem~\ref{thm:structure}.
\end{proof}

\subsection{Estimates at every order}\label{sec:all-orders}

The concentration in Section~\ref{sec:line} is compatible with a
first angular mode \(1/\bar w\) cut off at small \(r=|w|\).
Indeed, on a transverse annulus,
\[
 \int_{\delta<|w|<1}|1/\bar w|^2\,\dd A=2\pi\log(1/\delta).
\]
We track its coefficient together with the transverse position
of the connection. This permits comparison of the errors that
are invisible away from the axis.

\begin{proposition}\label{prop:all-orders}
Let \(g\in C^\infty(\partial B;\ssph)\) have degree zero and let
\((u,J)\) be a pair as in Proposition~\ref{prop:pair}. At each
\(a\in\Sigma\), either \(u\) is regular in a neighborhood of \(a\)
or, in fixed coordinates centered at \(a\), there are compatible
homogeneous terms \(H_j\) satisfying \eqref{eq:formal} and
\eqref{eq:finite}. In particular, for each integer \(j\ge0\),
\begin{equation}\label{eq:all-orders}
 D_j(a,s)\le C_{a,j}s^{j+1}\qquad(0<s<s_{a,j}).
\end{equation}
\end{proposition}

Constants and radii may depend on the point and the order.
By Theorem~\ref{thm:structure}, tangents have constant maps and
lines of common multiplicity \(m\ge1\), possibly of different directions.
Interior monotonicity bounds the cost on fixed rescaled cylinders.
We translate \(a\) to zero and write \((W,I)\) for the map and
connection in the current coordinates. Write \(I=\tau\|I\|\), where
\(\tau\) is the unit tangent oriented by \(I\) and \(\|I\|\) is its
mass measure. If \(I\) has multiplicity \(m_I\) on a rectifiable set \(\Gamma_I\),
then for every Borel set \(A\),
\[
 \|I\|(A)=\int_{A\cap\Gamma_I}m_I\,\dd\HH^1 .
\]

The \(j\)-th component of the Jacobian vector \(D(W)\) is
\(W\cdot(\partial_{j+1}W\times\partial_{j+2}W)\), using cyclic
indices as in Section~\ref{sec:prelim}. The energy measure and
the normalized flux are
\[
 \dd\mm_W=|\nabla W|^2\,\dd x+8\pi\,\dd\|I\|,\qquad
 \mathcal F_W=2\Pcal(W,I)=2D(W)\,\dd x+8\pi\,\tau\,\dd\|I\| .
\]
To define the oriented cost, set
\(\dir_W=\mm_W+\mathcal F_{W,3}\), where
\(\mathcal F_{W,3}=e_3\cdot\mathcal F_W\) is the vertical flux component.
By \eqref{eq:oriented}, this is a nonnegative scalar measure with
\[
 \dd\dir_W=(|\Def W|^2+|\partial_z W|^2)\,\dd x
                    +8\pi(1+\tau_3)\,\dd\|I\| .
\]
Here \(\tau_3=\tau\cdot e_3\). A downward unit has \(\tau_3=-1\),
so its flux cancels its mass contribution to \(\dir_W\). Equation \eqref{eq:exact-rotation}
preserves \(\Div\mathcal F_W=0\) under smooth target rotations.
We apply minimality in the original target frame.

For \(w=x_1+ix_2\), \(z=x_3\), \(r=|w|\) and \(C_t=D_t\times(-t,t)\),
we set \(N=e_3\) and identify the horizontal part \(Y^\perp\) of a
target vector \(Y\) with \(Y^1+iY^2\).
Fix a smooth radial cutoff \(\chi\)
which is zero up to radius one and one from radius two on. For an
integer \(p\ge0\), set \(k=p+1\). For \(0<\delta<e^{-2}\),
\(L=\log(1/\delta)\) and \(|a_s|\le\delta\), put
\[
 E=\chi(r/\delta)\frac{2a_s z^k}{\bar w},\qquad
 P(z)=\frac{a_s}{\delta}z^k .
\]
Extend the horizontal field \(E\) by zero on the axis. In the next
formula \(\nabla_w=(\partial_1,\partial_2)\) and a subscript \(z\)
denotes differentiation in the axial variable.
\begin{equation}\label{eq:zz}
 \begin{gathered}
 Z(W,E;t)^2=\frac1t\left\{
 \int_{C_t}(|\Def W|^2+|W_z-E_z|^2)\,\dd x
       +8\pi\int_{C_t}(1+\tau_3)\,\dd\|I\|\right\}\\
 \qquad\qquad{}+\frac1{t^3}\left\{\int_{C_t}
 (|W-N-E|^2+r^2|\nabla_w(W-E)|^2)\,\dd x
              +8\pi\int_{C_t}r^2\,\dd\|I\|\right\}.
 \end{gathered}
\end{equation}
The field \(E\) is subtracted in the map error, the vertical
derivative and the weighted transverse derivative. The defect
\(\Def W\) and the two connection terms are those of the pair
\((W,I)\). Because \(r\le t\), \(Z(W,0;t)\) is equivalent to
the excess \(\Ecal(W;t)\) in \eqref{eq:excess}.

At order zero, \(W\) is \(u(s\,\cdot)\) in arbitrary constant
rotations of domain and target. Define \(d_0(s)\) to be the infimum
of \(\delta\) for which some such rotations and some
\(|a_s|\le\delta\) give \(Z(W,E;1)\le\delta\).
Then \(d_0(s)\to0\). Indeed, on each tangent subsequence rotate
the oriented line to the downward axis and the constant to \(N\).
Take \(a_s=0\) and use convergence of the mass and flux, and
strong \(L^2\) convergence of the map. Cylinder boundaries have
zero limiting mass.

At a positive order \(p\) the domain coordinates are fixed.
Let \(H\) be the smooth sphere-valued background map near zero
with \(H(0)=N\). A smooth local section of \(R\mapsto RN\) from \(SO(3)\) to
\(\ssph\), as in Proposition~\ref{prop:jets}, gives a smooth
rotation field \(O_H\) with \(O_H(x)N=H(x)\) and \(O_H(0)=\Id\).
Then \(v(x)=O_H(x)^{-1}u(x)\) is the map in this target frame.
With \(\ten(H)\) the tension and \(\Def H\) the
transverse defect from \eqref{eq:oriented}, assume
\begin{equation}\label{eq:background}
 \ten(H)=O(|x|^{p-1}),\quad
 \Def H(0,z)=O(|z|^p),\quad
 \Ecal(v;s)=O(s^{p-\vartheta_1}) .
\end{equation}
Here \(\Ecal(v;s)\) is the excess in \eqref{eq:excess} in the
frame \(O_H\). The induction below justifies its asserted decay.
Let \(Q_s\) be the \(L^2(B_1)\) projection of \(v^\perp(s\,\cdot)\)
onto all complex homogeneous harmonic polynomials of degree \(p\).
Define \(d(Q)\) by
\[
 (\partial_1-i\partial_2)Q(0,z)=d(Q)z^{p-1}.
\]
Use a smooth rotation \(\mathcal R(Q)\) taking \(N\) to
\((N+Q)/|N+Q|\), with \(\mathcal R(0)=\Id\). Set
\begin{equation}\label{eq:coefficient-choice}
 \begin{gathered}
 O_s(x)=O_H(sx)\mathcal R(Q_s(x)),\quad
 W_s(x)=O_s(x)^{-1}u(sx),\qquad
 a_s=-\frac{d(Q_s)}{2k(k-1)L},\\
 d_p(s)=\inf\{\delta\in(0,e^{-2}):\
       |a_s|\le\delta,\ Z(W_s,E;1)\le\delta\}.
 \end{gathered}
\end{equation}
Here \(a_s\) depends on the trial value \(\delta\). On fixed balls \(\|Q_s\|_{C^3}\le C_ps^{p-\vartheta_1}\), and on \(C_1\)
\[
 \|E\|_2+\|E_z\|_2+\|r\nabla_w E\|_2
 \le C_p|a_s|\sqrt L\le C_ps^{p-\vartheta_1}/\sqrt L .
\]
Taking \(\delta=C_ps^{p-\vartheta_1}\) with \(C_p\) large gives \(d_p(s)\le C_ps^{p-\vartheta_1}\). If an infimum vanishes at a small scale, let admissible \(\delta\downarrow0\). The fields tend to zero in \(L^2\) and the constant rotations have a convergent subsequence, giving a smooth map locally.

For the decay estimates set \(\vartheta_0=\vartheta_1/4\), and let
\(\vartheta_+=\tfrac13\) be the exponent for the wider comparison
window. In particular
\(0<\vartheta_0<\vartheta_1<\vartheta_+<\tfrac12\).
We prove
\begin{equation}\label{eq:orders-target}
 d_0(s)=O(s^{\vartheta_0}),\qquad
 d_p(s)=O_p(s^{p+\vartheta_1})\quad (p\ge1).
\end{equation}
Write \(b_0=\vartheta_0\) at order zero and \(b_0=\vartheta_1\)
at positive order.
If the corresponding bound fails, choose admissible
\(d_p(s)\le\delta_s<2d_p(s)\) and a sequence \(s_i\downarrow0\)
such that, with \(\delta_i=\delta_{s_i}\),
\begin{equation}\label{eq:orders-record}
 \frac{\delta_i}{s_i^{p+b_0}}\to\infty,\qquad
 d_p(ts_i)\le C\delta_i M_b(t),\quad
 M_b(t)=t^p\max(t^b,t^{-b}),\quad 0<ts_i\le s_0 .
\end{equation}
Select \(s_i\) within a factor two of the supremum of
\(d_p(s)/(s^{p-b_0}\max(s,h)^{2b_0})\) over \(0<s\le s_0\),
and let \(h\downarrow0\). The truncated supremum is finite for
each \(h>0\) and tends to infinity. The ratio of its denominators
at \(ts_i\) and \(s_i\) is bounded by \(M_{b_0}(t)\).
This proves \eqref{eq:orders-record} with \(b=b_0\).
The zero-coefficient comparison at positive order also uses
the wider exponent \(b=\vartheta_+\).

On a subsequence put
\[
 L_i=\log(1/\delta_i),\quad c_i=a_{s_i}/\delta_i\to c,\quad
 P_i(z)=c_i z^k,\quad W_i=W_{s_i},\quad E_i=E_{s_i}.
\]
For \(p=0\) the rotations are included in these coordinates. Write
\(O=O_{s_i}\), \(h_i=ON\). On fixed cylinders there is a number
\(\epsilon_i\) tending to zero faster than every negative power of
\(L_i\) such that
\begin{equation}\label{eq:frame-axis}
 \begin{split}
 &\sum_{j=1}^3\|\nabla^j O\|_\infty\le\epsilon_i,\qquad
                  \|\ten(h_i)\|_{C^1}\le\delta_i\epsilon_i,\\
 & (O^{-1}\Def h_i)(0,z)=\delta_i L_i D_i^0(z)+O(\delta_i\epsilon_i),
                 \qquad D_i^0=-2P_i'' .
 \end{split}
\end{equation}
For \(p=0\) all terms are zero. Otherwise the linear terms are
\(\Delta Q_{s_i}=0\) and \(d(Q_{s_i})z^{p-1}\). The remaining
terms in the tension and axial defect are bounded by
\(C_p(s_i^{p+1}+s_i^{p+1-\vartheta_1}+s_i^{2(p-\vartheta_1)})\), by the product rule
and \eqref{eq:background}. These bounds give
\eqref{eq:frame-axis} by \eqref{eq:orders-record}, even for \(p=1\).

\subsection{Comparison of neighboring scales}\label{sec:neighbor}

For every fixed \(A>0\) the same frame and the same field satisfy
\begin{equation}\label{eq:orders-window}
 Z(W_i,E_i;t)\le C\delta_i M_b(t),\qquad
                         L_i^{-A}\le t\le L_i^A ,
\end{equation}
for all sufficiently large \(i\), with a constant independent
of \(t\). The uniformity is needed at multiplicity one, where
\(t\) will tend to zero with \(i\).

For \(p\ge1\), take \(1/2\le u_0\le2\) and
\(D\ge\max(\delta_s,\delta_{u_0s})\) small. In a common ball
away from the axis the two fields have \(L^2\) norm \(O_p(D)\).
In the coordinates at \(s\), the map \(v(s\,\cdot)\) is within
\(C_pD\) in \(L^2\) of both \(\mathcal R(Q_s)N\) and
\(\mathcal R(u_0^{-p}Q_{u_0s})N\). The factor \(u_0^{-p}\)
comes from evaluating the homogeneous polynomial at \(x/u_0\).
Invert the target chart and use equivalence of polynomial norms
on this ball to obtain
\begin{equation}\label{eq:orders-neighbor}
 \|Q_{u_0s}-u_0^pQ_s\|\le C_pD,\qquad
 |a_{u_0s}-u_0^p a_s|\le C_pD/\log(1/D).
\end{equation}
For the second bound multiply both coefficients by \(\log(1/D)\)
in \eqref{eq:coefficient-choice}. The change of logarithm costs
at most \(C_p\sup_{x\le D}x\log(D/x)\le C_pD\).

Join \(1\) to \(t\) by a dyadic chain, allowing one final factor
in \([1/2,2]\). At a link \(t_j\) take \(D=C\delta_iM_b(t_j)\).
All logarithms are at least \(L_i/2\) on the window. Divide the
errors by \(t_j^p\), sum the geometric series, and multiply by
\(t^p\). This gives
\[
 \|Q_{ts_i}-t^pQ_{s_i}\|\le C\delta_i M_b(t),\qquad
 |a_{ts_i}-t^pa_{s_i}|\le C\delta_iM_b(t)/L_i.
\]
The frame change on the unit cylinder at \(ts_i\) is bounded
in \(C^1\) by \(C\delta_iM_b(t)\). The covariance of \(\Def\)
under constant rotations and the mass bound control the resulting
error in \(Z\). To compare cutoffs, change both to radius
\(D_*=C\delta_iM_b(t)\) in these coordinates. For the local
field the cost in norm is at most
\(C_px\sqrt{1+\log(D_*/x)}\le C_pD_*\), \(x=\delta_{ts_i}\).
The field from \(s_i\) has coefficient \(t^pa_{s_i}\) and cutoff
\(\delta_i/t\). Its cutoff cost is at most
\[
 C_p t^p\delta_i\sqrt{1+|\log(tD_*/\delta_i)|}
                                \le C_{p,b}D_* .
\]
These estimates follow by integrating \(\dd r/r\) between the
cutoffs, including the two transition annuli for the weighted
derivative. At equal cutoff the coefficient error costs at most
\(C_p\sqrt{L_i}\) times its modulus. This proves
\eqref{eq:orders-window} at positive order.

For \(p=0\) test the oriented flux with a fixed radial weight.
Nonzero tangent mass makes the two directions asymptotically equal.
For each axis \(\ell_j\), \eqref{eq:zz}, the explicit field and the
bound on \(W_z\) give on a fixed inner shell \(A\)
\[
 \mm(A)\ge c>0,\qquad
 \mm(A\setminus T_j)\le C/K^2+O(D^2\log(1/D)),\quad
 T_j=\{x:\mdist(x,\ell_j)<KD\}.
\]
For large fixed \(K\), \(A\cap T_1\cap T_2\ne\varnothing\).
Hence \(\angle(\ell_1,\ell_2)=O(D)\). Comparing on a ball off both
axes gives the same bound for the target constants.

Choose horizontal bases by smooth local sections near the two
limiting directions, changing the phases of the coefficients
accordingly. At heights bounded away from zero compare the fields
on \(c_1D<r<c_2\), with \(c_1\) large and \(c_2\) fixed small.
The displacement error is bounded by
\(C(D^2/r^2+D^2/r)\), of \(L^2\) norm \(O(D)\). Integration of
the first angular mode gives
\[
             |a_{u_0s}-a_s|\le CD/\sqrt{\log(1/D)}.
\]
The dyadic sums of the angle and coefficient differences are
therefore \(O(D_*)\) and \(O(D_*/\sqrt{L_i})\), respectively.
The bases can be chosen throughout the chain in the same charts
since \(D_*=o(1)\) there. To rotate cylinders use the estimates
first on a cylinder enlarged by a fixed factor. At the common
cutoff the field \(E_{a,D_*}=\chi(r/D_*)2az/\bar w\) satisfies
\[
 \|\nabla E_{a,D_*}\|_2+\|r\nabla^2 E_{a,D_*}\|_2+
 \|\nabla(\chi(r/D_*)2a/\bar w)\|_2\le C|a|/D_* .
\]
In integrating along the rotation one uses the distance to the
instantaneous axis. The difference of the weights is \(O(D_*)\)
and the derivatives are supported at distances at least \(D_*\)
from that axis. The last bound compares the derivatives along
the respective axes. For the map itself, changing derivative
directions costs the angle times the square root of the mass.
For the line use \(2(1+\tau_3)=|\tau+e_3|^2\). This proves
\eqref{eq:orders-window} at order zero.

On compact sets off the axis, small energy and the difference
equation give an \(O(\delta_i)\) bound for \(W_i-N\) in \(C^1\).
This allows a cap to \(N\) on an exterior annulus beyond any
fixed cylinder of comparison. In the current physical coordinates
the difference equation is
\[
 \Delta(u-h)=-|\nabla u|^2(u-h)
 -h((\nabla u+\nabla h):\nabla(u-h))-\ten(h)
\]
in the current physical coordinates. The \(L^2\) error on a
fixed annulus is \(O(\delta_i)\) by \eqref{eq:zz}. On a ball
of radius \(r/16\), \(r\ge\delta_i^{1/10}\), the normalized
physical cost is at most
\(C(\delta_i^2L_i/r^3+r^2\epsilon_i^2)=o(1)\). The same interior
estimates, now using the full \(L^2\) bound, give
\begin{equation}\label{eq:orders-away}
 |W_i-N|+r|\nabla W_i|+r^2|\nabla^2 W_i|
                  \le C\delta_i\sqrt{L_i}\,r^{-3/2}.
\end{equation}
In these sets the connection vanishes by Lemma~\ref{lem:epsilon}.
The cap preserves closedness since the area form is exact there.
The complete signed degree of the capped slices is a constant
integer by coarea and the flux equation. Its limit is \(-m\)
by the line tangent, so it equals \(-m\) eventually.

\begin{lemma}\label{lem:orders-away}
If \(c=0\), then
\[
          (W_i-N)/\delta_i\longrightarrow0
                   \quad\text{in }C^1_{\rm loc}(\{r>0\}).
\]
For \(p=0\) this holds after a constant target adjustment of
size \(O(\delta_i)\).
\end{lemma}

\begin{proof}
Put \(Y_i=W_i-N\) and \(U_i=Y_i-E_i\).
The sequence \(U_i/\delta_i\) is bounded locally in \(L^2\).
We have \(E_i/\delta_i\to0\) locally in \(L^1\), and
\(Y_i^3=-|Y_i|^2/2\) gives \(Y_i^3/\delta_i\to0\) there.
Subtracting the background from the rotation conservation law gives
\[
 N\times\Delta(Y_i/\delta_i)=
 -\Div\big((Y_i/\delta_i)\times\nabla W_i\big)+o(1)
                    \quad\text{in distributions}.
\]
In fact, for \(O^{-1}O_j=a_j\times\cdot\) the rotated current has
columns \(W_i\times\partial_jW_i+a_j-(a_j\cdot W_i)W_i\).
Its divergence is the sum of the cross products of \(-a_j\)
with these columns. Use \eqref{eq:frame-axis} and
\(\|\nabla W_i\|_1\le C\delta_i(1+L_i)\), obtained by splitting
at \(r=2\delta_i\) and using the weighted gradient outside.

On \(2^j\delta_i<r<2^{j+1}\delta_i\), \(j\ge0\), the norms of
\(E_i/\delta_i\) and \(\nabla_w W_i\) in \(L^2\) are at most
\(C|c_i|\) and \(C2^{-j}\). For the vertical product use the
two norms on the entire cylinder. Thus
\[
 \|(E_i/\delta_i)\times\nabla W_i\|_1
 \le C|c_i|+C|c_i|\delta_i(1+L_i)=o(1).
\]
In the limit, \(U_i/\delta_i\rightharpoonup U\) locally in \(L^2\) and
\[
 N\times\Delta U=-\Div T,\qquad
 \spt T\subset\{w=0\},\qquad T_3=0 ,
\]
where \(T\) is a subsequential measure limit of the remaining product.
For \(j=1,2\) set \(\psi_d=x_j\chi_0(w/d)\varphi(z)\), with
\(\chi_0\in C_c^\infty\) equal to one near zero. Then
\[
 |\langle T_j,\varphi\rangle|
 \le\|U\|_{2;\,\spt\psi_d}\|\Delta\psi_d\|_2
 \le C_\varphi\|U\|_{2;\,\spt\psi_d}\longrightarrow0 .
\]
Thus the horizontal field \(U\) is harmonic. The two growth bounds
in \eqref{eq:orders-window} leave only degree \(p\).
At positive order the projection kills this polynomial, since
\[
 \|Y_i^\perp-(v^\perp(s_i\,\cdot)-Q_{s_i})\|_{2;B_1}
                      \le C s_i^{2(p-\vartheta_1)}=o(\delta_i).
\]
At order zero fix a ball \(D\Subset\{r>0\}\). Rotate the normalized mean of \(W_i\) over \(D\) to \(N\) by the shortest rotation. Its size is \(O(\delta_i)\), and it changes the field by \(O(\delta_i^2\sqrt{L_i})\) in \(L^2\) on fixed cylinders. Every subsequential constant limit now has zero horizontal mean on \(D\). The off-axis equation upgrades convergence to \(C^1_{\rm loc}\).
\end{proof}

\subsection{End traces and the first angular mode}
\label{sec:orders-ends}

The end comparison retains the coefficient of \(1/\bar w\)
while the heat flow prepares a rational slice with its connection
atoms. Fix \(A_{\rm end}>4\) for the preparation with nonconstant
exterior data. Suppressing \(i\), use the two choices
\[
 (\epsilon,d_h)=(\delta,L^{-4})
 \quad\text{or}\quad
 (E,P,d_h)=(0,0,A_{\rm end}\epsilon^\sigma).
\]
In the second case take \(0<2\sigma<1/10\) and assume
\(\Ecal\le\epsilon\) on a fixed larger cylinder and
\eqref{eq:orders-away} with \(C\epsilon\) in place of \(\delta\sqrt L\).

A good end \(z=e\) has the full normal trace given by the slice,
no horizontal mass at that height and only negative intersections
of \(I\). On a fixed disk we require
\begin{equation}\label{eq:orders-good}
 \int\big(|\Def W|^2+|W-N-E|^2+
           r^2|\nabla_w(W-E)|^2\big)\dd A+8\pi\sum |b_j|^2
                                      \le C\epsilon^2 ,
\end{equation}
where \(b_j\) count intersections with multiplicity. Small transverse
defect excludes positive capped degree. Since all intersections are
negative and the full degree is \(-m\), the capped degree is \(-j\),
\(0\le j\le m\).

Write \(G_i(e)\) for the left side of \eqref{eq:orders-good} and
\(Z_i^+\) for the heights with a positive intersection.
By coarea, the tilt bound and passage to a subsequence,
\[
 |Z_i^+|\le C\epsilon_i^2,\qquad
 \sum_i|Z_i^+|<\infty,\qquad \int G_i(e)\,\dd e\le C\epsilon_i^2 .
\]
On the given symmetric height interval Fatou's lemma gives
\[
 \int_{e>0}\liminf_i
 \frac{G_i(e)+G_i(-e)}{\epsilon_i^2}\,\dd e\le C .
\]
Thus for a.e. \(e>0\) both end estimates hold along a further
subsequence depending on \(e\). The signed slices give the
normal traces by \eqref{eq:trace-slice}. Averaging also supplies
individual good ends.

Put \(\mathcal D=\partial_1-i\partial_2\) and
\(f=W^\perp/(1+W^3)\). On \(\epsilon^{1/10}<r<1\) the map is
in a small cap and \(|\Def W|=2|\mathcal Df|/(1+|f|^2)\).
With \(r_*=\epsilon^{1/10}\), we have
\[
 \|\mathcal Df\|_2+\|f-\epsilon P/\bar w\|_2\le C\epsilon .
\]
For the coordinate change the error is bounded by
\(C\sup|W-N|^2\|W-N\|_2=o(\epsilon)\).
Solve \(\mathcal Dv={\bf1}_{r_*<r<1}\mathcal D f\) in the plane
with mean zero on \(D_1\). The Fourier multiplier for the gradient
and Poincar\'e give \(\|v\|_{H^1(D_1)}\le C\epsilon\).
In the antiholomorphic Laurent expansion of
\(f-v-\epsilon P/\bar w\), the coefficient of \(\bar w^{-l}\),
\(l\ge2\), is bounded by \(C\epsilon\sqrt l\,r_*^{l-1}\).
The first negative power has squared norm \(2\pi\log(1/r_*)\)
for coefficient one. It follows that
\begin{equation}\label{eq:orders-laurent}
 \begin{gathered}
 f=q/\bar w+e_0,\qquad
 |q-\epsilon P|\le C\epsilon/\sqrt{\log(1/\epsilon)},\\
 \|\nabla_w e_0\|_{2;d_h/(4A_{\rm end})<r<1/2}\le C\epsilon,\\
 \|e_0\|_{2;d_h/(4A_{\rm end})<r<t}\le C\epsilon t\sqrt{1+|\log t|}
                  \quad(d_h\le t\le1/4).
 \end{gathered}
\end{equation}
Indeed the higher negative powers cost \(C\epsilon r_*/d_h^2\)
in gradient norm. The nonnegative powers are controlled on a
smaller disk by their norm on a fixed annulus. For \(v\), sum the
differences of the means on adjacent dyadic annuli by
Cauchy--Schwarz. These arguments also give
\eqref{eq:orders-laurent} on cylinders with the respective
\(L^2\) norms taken in height as well, since the construction is
linear in the coordinate data.

Use the original map on \(r<2d_h\). In \(2d_h<r<3d_h\),
interpolate \(e_0\) to its annular mean and retain the
antiholomorphic term \(q/\bar w\). This prepares \(F^0\) in the sphere coordinate \(\xi=w/d_h\).
On its exterior the original trace and the interpolation are smooth,
and the rational tail extends smoothly through \(\xi=\infty\).
Annular Poincar\'e gives \(y(0)\le C\epsilon^2\) in the notation
of Lemma~\ref{lem:flow}. Outside \(|\xi|=1/2\) the map difference
from \(N\) and its spherical gradient are bounded by
\[
 M_0=C\epsilon\sqrt{1+|\log\epsilon|}\,d_h^{-3/2}=o(1)
\]
by \eqref{eq:orders-away} and the explicit tail. All initial
units are in \(|w|\le C\epsilon\).

The proof of \eqref{eq:flows} and \eqref{eq:flow-m} uses only
the degree, the energy bound and the smallness of \(y(0)\).
It applies with \(\delta\) replaced by \(C\epsilon\), including
the proof of the complete terminal trace. In particular, for
the doubled signed area \(\mathcal P^{\rm sl}(t)\) including the units,
\begin{equation}\label{eq:orders-flowtest}
 |\langle\mathcal P^{\rm sl}(t)-\mathcal P^{\rm sl}(0),\phi\rangle|
       \le C\epsilon\|\nabla_{\ssph}\phi\|_\infty,\qquad 0\le t\le\infty .
\end{equation}
For \(1/2<a<3/4\), \eqref{eq:flow-m} gives
\(\sup_t\int_{|\xi|>a}|dF(t)|^2\,\dd A\le C_a M_0^2\), so
there is no exterior concentration. The initial bound and
\eqref{eq:flows} give \(M_{\rm ext}\le C_a M_0\) in the exterior
estimate used for \eqref{eq:outsideflow}, with \(U=\{|\xi|>a\}\)
and \(U'=\{|\xi|\ge3/4\}\). Thus
\[
 \sup_{t,\,|\xi|\ge3/4}(|F-N|+|dF|_{\ssph})\le CM_0,\qquad
 \int_0^\infty\|F_t\|_2\,\dd t\le C\epsilon,\qquad
 \int_0^\infty e^{\alpha t}\|F_t\|_2^2\,\dd t\le C\epsilon^2 .
\]

Let \(G\) be the terminal map. The weight \(\min(r,d_h)\)
has spherical Lipschitz constant \(O(d_h)\). The initial first
moment on \(r<2d_h\) is \(O(\epsilon)\). In the case with a field
this follows by integrating the bound
\[
 \int_{K\epsilon<r<2d_h}|\nabla_w W|^2\dd A\le C/K^2,\quad K>4,
\]
obtained from \eqref{eq:orders-good} and the explicit derivative
of \(E\). In the case without a field use the second moment
and bounded energy. The outer tail contributes
\(O(\epsilon^2/d_h+d_h\epsilon^2)\). By \eqref{eq:orders-flowtest}
and the common sign at the terminal slice,
\begin{equation}\label{eq:orders-firstmoment}
 \int\min(r,d_h)|\nabla_wG|^2\dd A+
             8\pi\sum\min(|b_j^*|,d_h)\le C\epsilon .
\end{equation}
The map \(G\) is antiholomorphic or constant. For a large fixed
\(A\), its energy on \(r>A\epsilon\) is at most \(C/A\).
Inversion and the small-energy estimate for smooth harmonic maps
put \(r>2A\epsilon\) in a small cap about \(G(\infty)\).
There are no units there by \eqref{eq:orders-firstmoment}.
Consequently, in complex coordinates,
\begin{equation}\label{eq:orders-rational}
 f_G=b_\infty+\frac{B(\bar w/\epsilon)}{Q(\bar w/\epsilon)}
          =b_\infty+\frac{q^*}{\bar w}+O(\epsilon^2/r^2)
                                  \quad (r>4A\epsilon).
\end{equation}
Here \(Q\) is monic of degree \(m\), \(\deg B<m\), and the units
are included as common factors. The denominator roots are bounded
in the scaled coordinate. Cauchy's estimate on \(|w|=3A\epsilon\)
bounds the coefficients of \(B\), and differentiation gives a
remainder \(O(\epsilon^2/r^3)\) in the gradient. By the mean-value
formula in the inverse coordinate at infinity and projection onto
the first angular mode on \(d_h<r<3d_h/2\),
\begin{equation}\label{eq:orders-read}
 |b_\infty|\le C\epsilon\sqrt{1+|\log d_h|},\qquad
 |q^*-q|\le C d_h\epsilon .
\end{equation}
For the first estimate both exterior coordinates on \(|\xi|>3\)
are antiholomorphic and their spherical \(L^2\) difference is
\(O(\epsilon)\). For the second, the planar \(L^2\) difference
on the annulus is \(O(d_h\epsilon)\), and the nonconstant part
of \(e_0\) there has this bound by Poincar\'e.

Run the flow on \(r<d_h\) at inward height \(s=d_h(1-e^{-\alpha t})\).
On \(A=\{d_h<r<3d_h/2\}\) interpolate the coordinate \(f_t^{\rm sl}\)
of the flowing slice to the static coordinate \(f\), kept outside.
For the resulting map \(V\),
\[
 \begin{aligned}
 \int_0^{d_h}\|V_s\|_2^2\,\dd s
 &\le C d_h\int_0^\infty e^{\alpha t}\|F_t\|_2^2\,\dd t
 \le C d_h\epsilon^2,\\
 \|\Def V\|_{2;A}^2
 &\le C\big(\epsilon^2+d_h^{-2}\|f_t^{\rm sl}-f\|_{2;A}^2\big)
 \le C\epsilon^2 .
 \end{aligned}
\]
Continue the connection units downward for either time orientation.
By \eqref{eq:orders-flowtest} and integrability of the mixed
derivatives, Stokes's formula passes through each singular time
and to \(t=\infty\). The resulting normal trace includes the
units present at the terminal time.

We shall use the conformal translation
\(\Lambda_l\Sph(y)=\Sph(y+l)\), fixing the south pole.
For a small bounded \(H^1\) function \(l\) and a sphere map \(V\),
\begin{equation}\label{eq:orders-mobius}
 \begin{split}
 |\Def(\Lambda_l V)|&\le (1+C|l|)|\Def V|+C|\nabla_w l|,\\
 |(\Lambda_l V)_z-C_0|&\le(1+C|l|)|V_z-C_0|
                                +C(|l||C_0|+|l_z|).
 \end{split}
\end{equation}
Here \(C_0\) is any ambient vector. These estimates follow from
conformality and the \(C^1\) dependence on the translation.
On the product of the translation disk and the sphere, put
\(F_t(l,V)=\Lambda_{tl}V\). Then
\[
 F_1^*\omega-F_0^*\omega=\dd\beta,\qquad
       \beta(X)=\int_0^1\omega(\partial_t F_t,\dd F_t X)\,\dd t .
\]
Pullback by \((l,V)\) is justified by ambient \(H^1\) approximation
of the map into the product, extending the one-form smoothly first.
For end traces in transverse \(H^1\), extend both traces constantly
in the normal direction and apply the identity across the face.
The change of normal flux is precisely the ordinary area difference
on the extension. In particular every atomic unit is preserved.

For \(\epsilon=\delta,\ d_h=L^{-4}\) let \(V_e\) be the rational
map in \eqref{eq:orders-rational} with \(b_\infty\) subtracted.
On \(D_d\), \(3d_h<d<1/4\), the terminal map of the cut flow is
\(\Lambda_{l_e}V_e\), with \(l_e=b_\infty\) on \(D_{d_h}\).
We have
\begin{equation}\label{eq:orders-lift}
 \begin{split}
 \|\nabla l_e\|_2&\le C\delta,\qquad \|l_e\|_\infty\le C\delta L^C,\\
 \|l_e\|_2&\le C\delta
       \big(d\sqrt{1+|\log d|}+d_h\sqrt{1+|\log d_h|}\big).
 \end{split}
\end{equation}
On the overlap use
\(\|\nabla v\|_2=\|\mathcal Dv\|_2\) on a compactly supported
cutoff of \(f_G-f\), with the preceding \(L^2\) difference.
Outside it use \eqref{eq:orders-laurent}, \eqref{eq:orders-read}
and the differentiated remainder in \eqref{eq:orders-rational}.

\subsection{The lower bound on the original pair}\label{sec:orders-lower}

The energy on the scale \(\delta_i\) and the first mode on the
larger annulus give distinct lower bounds. For the former, push
the measures forward by \((w,z)\mapsto(x,z)=(w/\delta_i,z)\).
Write \(\nu_i,j_i,\Lambda_i\) for the images of
\(-\mathcal F_{W_i,3},-\mathcal F_{W_i,\perp}/\delta_i\)
and \(\dir_{W_i}/\delta_i^2\), respectively. We use the exterior
cap above when integrating over the whole plane. On every fixed
disk in \(x\), adding back \(E_{i,z}\) costs \(O_K(\delta_i^2)\)
in squared norm. The inequality \(|\mathcal F|\le\mm\) gives,
for each bounded horizontal vector field \(v_0\),
\[
 v_0\cdot\dd j_i-\tfrac12|v_0|^2\dd\nu_i
      \le(1+\delta_i^2|v_0|^2/2)\dd\Lambda_i,\qquad
                       \nu_i^-\le\delta_i^2\Lambda_i .
\]
The transverse component of \(\mathcal F\) is bounded by
\((2\mm\dir)^{1/2}\) in densities relative to a dominating measure.
We obtain local weak limits, on a common subsequence, satisfying
\begin{equation}\label{eq:orders-transport}
 \nu\ge0,\qquad \partial_z\nu+\Div_x j=0,\qquad
           j=v\nu,\qquad \Lambda\ge\tfrac12 |v|^2\nu .
\end{equation}
Indeed multiply the first inequality by a nonnegative test, pass
to the limit and optimize over multiples of continuous \(v_0\).
The \(L^2(\nu)\) representation and density give the last two assertions.

On a bounded height interval \(H\) the complete degree bounds the
capped mass by \(8\pi m|H|+C\delta_i^2L_i\). For
\(\varphi\in C_c^1(\CC)\), the transverse bound gives at good heights
\(s,t\) bounding \(H\)
\[
 |\nu_{i,t}(\varphi)-\nu_{i,s}(\varphi)|
     \le C_\varphi\big(\sqrt{|H|}+\delta_i\sqrt{L_i}\big).
\]
Take a countable dense family of tests. We obtain
\(\nu=\nu_z\,\dd z\) with weakly continuous slices. On each fixed
cylinder, \eqref{eq:zz} and the field tail give transverse energy
and line mass \(O(K^{-2})\) outside \(K\delta_i\). Vertical energy is
\(o_i(1)\). For \(A_K=\{K<|x|<2K\}\), the limiting action on
\(A_K\times H\) is uniformly bounded. Thus for a radial cutoff
equal to one on \(D_K\), zero outside \(D_{2K}\), and satisfying
\(|\nabla\chi_K|\le C/K\),
\[
 \osc_H\nu_z(\chi_K)\le\frac CK
   \big(2\nu(A_K\times H)\Lambda(A_K\times H)\big)^{1/2}
    \le C/K^2.
\]
Combining this with the mean estimate gives
\begin{equation}\label{eq:orders-tight}
 \nu_z(\CC)=8\pi m,\qquad \nu_z(|x|>2K)\le C/K^2\quad(K\ge4)
\end{equation}
on smaller height intervals. In the convergence at selected
heights one may first use a finite net of test heights in the
common full-measure set and then use the variation bound.

Define
\[
 \begin{split}
 A_i&=(\delta_i L_i^6,L_i^{-6}),\quad
 a_U(r,z)=\tfrac r2\fint_0^{2\pi}e^{-i\vartheta}
                    U^\perp(re^{i\vartheta},z)\dd\vartheta,\\
 b_i(z)&=\frac1{\delta_i\sqrt{L_i}}\int_{A_i}
                 (a_{W_i}(r,z)-\delta_iP_i(z))\,\frac{\dd r}r .
 \end{split}
\]
First-mode projection and Cauchy--Schwarz in \(\dd r/r\) give
\begin{equation}\label{eq:orders-mode}
 8\pi\delta_i^2\int_H(|b_i|^2+|b_i'|^2)\dd z
 \le \int_{\{r\in A_i,\ z\in H\}}
 (|W_i-N-E_i|^2+|W_{i,z}-E_{i,z}|^2)\dd w\dd z .
\end{equation}
We use \(\dd w\) for planar area. Take a locally uniform and
weak \(H^1_{\rm loc}\) limit \(B_o\) of the readings.
For \(0<t\le1\), put \(M_K(z)=\int\min(|x|^2,K^2)\dd\nu_z\).
Then
\begin{equation}\label{eq:orders-smallheight}
 \begin{gathered}
 \int_{-t}^t(|B_o|^2+t^2|B_o'|^2)\dd z\le Ct^{2k+1-2b},
       \qquad |B_o(z)|\le C|z|^{k-b},\\
 \int_{-t}^t M_K(z)\dd z\le C_K t^{2k+1-2b},\qquad
                         \nu_0=8\pi m\delta_0 .
 \end{gathered}
\end{equation}
For the first bound use \eqref{eq:orders-window} at fixed \(t\)
and the one-dimensional trace inequality. For the moment use
\(-\mathcal F_3\le|\nabla_wW|^2\dd w\dd z+8\pi\dd\|I\|\).
Weight by \(\min(r^2,K^2\delta_i^2)\) on \(r<t\).
The remainder is controlled by \eqref{eq:zz}. The explicit field
contributes at most \(C_K\delta_i^2\int_{-t}^t|z|^{2k}\dd z\),
by splitting at \(2K\delta_i\). Pass to the limit on fixed
scaled disks and then exhaust the plane. Continuity at zero gives
the assertion about \(\nu_0\).

At almost every pair of ends \(\pm e\) apply the preparation in
Section~\ref{sec:orders-ends} on the further subsequence there.
With \(\dd\gamma(y)=\dd A(y)/(\pi(1+|y|^2)^2)\), at either end
and hence for a.e. \(z\), there exist polynomials \(Q,B\) with
\(Q\) monic, \(\deg Q=m,\ \deg B\le m-1\), satisfying
\begin{equation}\label{eq:orders-endmeasure}
 \begin{split}
 \nu_z&=8\pi\int\sum_{j=1}^m\delta_{\overline{\lambda_j(y)}}\,\dd\gamma(y),
 \quad \{\lambda_j(y)\}=\operatorname{roots}(Q-B/y),\\
 [\zeta^{m-1}]B&=cz^k .
 \end{split}
\end{equation}
Indeed take limits of the bounded coefficients in
\eqref{eq:orders-rational}. Testing \eqref{eq:orders-flowtest}
by \(\phi(w/\delta_i)\) costs \(C_\phi d_h\), and the constant
target translation changes the ordinary area by a relative
\(O(|b_\infty|)\). Use \eqref{eq:complete-area} with reversed sign.

Fix such an end \(z_*=\pm e\) on the chosen subsequence. Write \(\delta=\delta_i\), \(L=L_i\), \(p_{\pm,i}=q_{\pm,i}^*/\delta\), \(l=e-d_h\), and \(\Omega_i=\{w:|w|\in A_i\}\). Its logarithmic width is \(\lambda_A=L-12\log L\). Use the linear functional
\[
 \mathcal L_i(Y)=\frac{1}{4\pi\delta\sqrt L}\int_{\Omega_i}
                \frac{Y^\perp}{w}\,\dd A,\qquad
 |\mathcal L_i(Y)|\le\frac1{\sqrt{8\pi}\delta}
       \sqrt{\frac{\lambda_A}{L}}\,\|Y\|_{2;\Omega_i}.
\]
Since \(\Omega_i\subset D_{d_h}\), the change \(w=d_h\xi\) and \eqref{eq:flows} give, for the uncut terminal map \(G\) written in the \(w\)-variable,
\[
 \|W_i(\cdot,z_*)-G\|_{2;\Omega_i}\le C_e d_h\delta,\qquad
 |\mathcal L_i(W_i-G)|\le C_e d_h .
\]
This comparison uses the ambient components of \(W_i\) throughout the annulus. Only \(G=\Sph(y)\) needs a Laurent expansion there. By \eqref{eq:orders-rational} and \eqref{eq:orders-read},
\[
 y=b_\infty+\frac{q_{\pm,i}^*}{\bar w}+\sum_{j\ge2}\frac{q_j}{\bar w^j},
 \quad |y|\le C_e\delta(\sqrt{1+\log L}+r^{-1}),\quad
 \int_{\Omega_i}\frac{y}{w}\,\dd A=2\pi\lambda_A q_{\pm,i}^*.
\]
As \(|G^\perp-2y|\le2|y|^3\), polar integration yields
\[
 \|G^\perp-2y\|_{2;\Omega_i}
 \le C_e\big(\delta^3L^{-6}(1+\log L)^{3/2}+\delta L^{-12}\big).
\]
Consequently
\[
 b_i(z_*)=\mathcal L_i(W_i)-\lambda_A P_i(z_*)/\sqrt L
 =\frac{\lambda_A}{\sqrt L}(p_{\pm,i}-P_i(z_*))+O_e(L^{-4}).
\]
By \eqref{eq:orders-mode}, \(b_i\) is locally bounded in \(H^1\), hence in \(L^\infty\). It follows that \(p_{\pm,i}-P_i(z_*)=O_e(L^{-1/2})\). Since \(\|P_i'\|_{\infty;J_e}\le C_e\) on \(J_e=[-e,e]\), we obtain
\begin{equation}\label{eq:orders-endreading}
 \beta_{\pm,i}=\sqrt{L_i}(p_{\pm,i}-P_i(\pm l))
 =b_i(\pm e)+O_e\left(\frac{\log L_i}{L_i}\right)\longrightarrow B_o(\pm e).
\end{equation}
The end height changes from \(\pm e\) to \(\pm l\), producing
an error \(O_e(\sqrt L\,d_h)=O_e(L^{-7/2})\).
The limit in \eqref{eq:orders-endreading} uses the convergence
of the scalar readings \(b_i\), with each terminal rational
map chosen at a fixed end.

Use \(t=|z|\) on each half-interval and reverse the sign of \(v\)
on the negative half. On the positive half, the truncated second
moment is obtained by testing \eqref{eq:orders-transport} with
\(\Phi=q\min(|x|^2,K^2)/(2t)\), \(q\ge1\). Subtract the constant
at infinity when testing and add it back using conservation of
mass. Choose \(K\) for which the lateral surface has zero
\(\nu\) measure. By \eqref{eq:orders-smallheight},
\(M_K/t^2\) is integrable at zero and \(M_K(t)/t\to0\) along a
sequence. Completing the square on \(D_K\) gives
\begin{equation}\label{eq:orders-moment}
 \begin{split}
 \Lambda(D_K\times(0,e))\ge{}&
 \frac q{2e}M_K(e)-\frac{q(q-1)}2\int_0^e\frac{M_K(t)}{t^2}\dd t\\
 &+\frac{q^2}2\int_0^e\frac{K^2\nu_t(|x|>K)}{t^2}\dd t
  +\frac12\int_{D_K\times(0,e)}|v-qx/t|^2\dd\nu .
 \end{split}
\end{equation}
In fact \(\partial_t\Phi=-qK^2/(2t^2)\) outside the disk,
where the spatial gradient vanishes. This accounts for the
exterior term after expressing the interior moment through \(M_K\).
For the dilation \(\nu_t^C=(x\mapsto(t/e)^qx)_\#\nu_e\) with
velocity \(qx/t\) and cost \(|v|^2\nu^C/2\), equality holds.
Its disk cost is
\begin{equation}\label{eq:orders-model}
 H_K^C(e)=\frac{4\pi q^2}{(2q-1)e}
 \int\sum_j\min\{|\lambda_j|^2,K^{2-1/q}|\lambda_j|^{1/q}\}\dd\gamma .
\end{equation}
This follows by integrating \(s^{2q-2}\) over
\(0<s<1,\ s^q|\lambda_j|<K\). On the negative side write
\(H_K^C(-e)\) with the same positive denominator. Finally,
integration by parts gives
\begin{equation}\label{eq:orders-bmode}
 \int_0^e |B_o'|^2=
 \int_0^e|B_o'-qB_o/t|^2+\frac q e|B_o(e)|^2
                -q(q-1)\int_0^e |B_o|^2/t^2 .
\end{equation}

\subsection{Comparison with paths joining the prepared ends}
\label{sec:orders-upper}

Fix ends as in \eqref{eq:orders-endreading} and put
\(J_e=[-e,e]\), \(J_i^M=[-l,l]\). Join the two prepared
polynomial pairs at finite \(i\) by piecewise algebraic paths,
retaining common factors. Denominators are monic of degree
\(m\), and numerators have degree at most \(m-1\).
For each phase the paths from the two ends reach the same pair
at \(z=0\). Assume the uniform \(H^1\) coefficient bounds and
uniform bounds on the denominator roots. For the leading
numerator coefficient \(p_i\) and the pencil roots \(\lambda_j\)
write
\[
 \begin{gathered}
 p_i=P_i+\beta_i/\sqrt{L_i},\qquad \|\beta_i\|_{H^1}\le C,\\
 H_{i,K}=4\pi\int_{J_i^M}\int
        \sum_{|\lambda_j|<K}|\partial_z\lambda_j|^2\,\dd\gamma\,\dd z .
 \end{gathered}
\]
All coefficient bounds are uniform in the phase \(\phi\). For paths
independent of \(\phi\), take the integrands constant in \(\phi\).
Assume
\[
 \fint_0^{2\pi} H_{i,K}\,\dd\phi<\infty\quad(K>0),\qquad
 \sup_i\fint_0^{2\pi} H_{i,K_0}\,\dd\phi\le C ,
\]
where \(K_0\) exceeds twice the bound on the denominator roots.

Choose \(T\to\infty\), \(T^4\le\log L_i\), and let
\(d=\exp(-T),\ d_0=\exp(-T^2)\). Take \(\theta=1\) for \(r\le d_0\),
\(\theta=0\) for \(r\ge d\), and
\(\theta=\log(\log(1/r)/T)/\log T\) between. Suppress the subscript
on \(\delta_i,L_i\). For \(K>K_0\) put
\[
 \begin{split}
 C_K&={\bf1}_{r>K\delta}\frac{2\delta P_i'}{\bar w},\\
 \dd B_K(U)&=(|\Def U|^2+|U_z-C_K|^2)\dd w\dd z+
                         8\pi(1+\tau_3)\dd\|I_U\|,\\
 B_K^\theta(U)&=\int_{D_d\times J_e}\theta\,\dd B_K(U).
 \end{split}
\]
Here \(I_U\) denotes the associated connection.

\begin{lemma}\label{lem:orders-comparison}
For the paths above one has
\begin{equation}\label{eq:orders-comparison}
 \begin{split}
 \delta^{-2}B_K^\theta(W_i)
 &\le \fint_0^{2\pi}\!\left(H_{i,K}
       +8\pi\int_{J_i^M}|\beta_i'|^2\,\dd z\right)\dd\phi
       +C/K+o_{i;K}(1),\\
 \liminf_i\delta^{-2}B_K^\theta(W_i)
 &\ge \Lambda(D_K\times(-e,e))
                  +8\pi\liminf_i\int_{J_e}|b_i'|^2 .
 \end{split}
\end{equation}
The constant in \(C/K\) is independent of \(K\), and
\(o_{i;K}(1)\to0\) for each fixed \(K\).
\end{lemma}

\begin{proof}
\emph{Lower bound.} For fixed \(K>K_0\) and large \(i\),
\[
 K\delta<\delta L^6<L^{-6}<d_0<d .
\]
The weight equals one on \(D_{K\delta}\) and \(\Omega_i\). On the disk \(C_K=0\) and the scaled cost is \(\Lambda_i(D_K\times J_e)\). On the disjoint annulus \(C_K=E_{i,z}\). Applying \(\mathcal L_i\) to \(W_{i,z}-E_{i,z}\) gives
\[
 \delta^{-2}\int_{\Omega_i\times J_e}|W_{i,z}-E_{i,z}|^2\,\dd A\,\dd z
 \ge 8\pi\frac L{\lambda_A}\int_{J_e}|b_i'|^2\,\dd z.
\]
Use \(L/\lambda_A\ge1\) and lower semicontinuity on \(D_K\times(-e,e)\).

\emph{Upper bound and normal traces.} Set
\(V=\Sph(B(\bar w/\delta,z)/Q(\bar w/\delta,z))\).
Write \(x_j=\overline{\lambda_j}\), and let \(d_w V\) denote the real
differential of \(V\) in \((x_1,x_2)\) at fixed \(z\). On ordinary
inverse branches \(V_z=-\delta\,d_wV\,\dot x_j\), and the graph part of the
transverse flux is \(-2\delta |V_1|^2\dot x_j\) at that inverse
image. Include a common root as a negative connection unit
with oriented element \(-(\delta\dot x_j,1)\dd z\).
For a smooth test compactly supported in the transverse plane
the normal flux identity is
\begin{equation}\label{eq:orders-fulltrace}
 -\frac1{8\pi}\int_{\CC\times(a,b)}\nabla\phi\cdot\dd\mathcal F_V
    =\int\left[\sum_j\phi(\delta x_j(z,y),z)\right]_{a}^{b}\dd\gamma .
\end{equation}

For almost every target value, Puiseux expansions on the algebraic pieces give absolutely continuous enumerations, counted with multiplicity. For two distinct generic values \(y_1,y_2\), the monic greatest common divisors in \(\CC[\zeta]\) satisfy
\[
 \gcd(Q-B/y_1,Q-B/y_2)=\gcd(Q,B).
\]
The common-root curves are rectifiable and their transverse
projections have planar measure zero. Coincident branches have
equal velocities a.e. on their coincidence set. On the remaining
vertical lines use the reciprocal chart at poles. The degree
bounds the horizontal energy and the area formula gives the vertical
\(L^2\) bound. A common root has oriented cost per unit height bounded by
\[
 8\pi\left(\sqrt{1+\delta^2|\dot x_j|^2}-1\right)
 \le4\pi\delta^2|\dot x_j|^2 .
\]
Hence \(V\in H^1\) on bounded cylinders. The chain rule along each root and Fubini give \eqref{eq:orders-fulltrace}. The unordered sums are continuous even at \(B=0\), and bounded convergence off the finitely many limiting roots gives the map trace. Both traces therefore match at the middle section.

Since
\[
 \int_0^{2\pi}H_{i,n}\,\dd\phi<\infty\quad(n\in\mathbb N),
 \qquad
 \left|\bigcup_{n\ge1}\{\phi:H_{i,n}=\infty\}\right|=0 ,
\]
one common full-measure set of phases suffices for all bounded disks.

On \(r>K\delta\) polynomial division gives
\[
 V_z-C_K=\frac{2\delta\beta_i'}{\sqrt L\,\bar w}+R_i,\qquad
 |R_i|\le Cg_i(z)\delta^2/r^2,\qquad \|g_i\|_2\le C ,
\]
Here \(g_i\) can be taken to be one plus the sum of the absolute
coefficient derivatives. All common roots lie in \(r<K\delta\).
We have \(\|R_i\|_2\le C\delta/K\), and the squared first term
with weight \(\theta\) is at most
\(8\pi\delta^2\int|\beta_i'|^2\).
On the inner disk use \eqref{eq:orders-fulltrace} and the velocity
formula to bound the cost by \(\delta^2 H_{i,K}\).
Taking \(K=K_0\) bounds the unweighted cost on the main portion
by \(C\delta^2\) after integration in \(\dd\phi/(2\pi)\).

Attach the two flow layers of thickness \(d_h\). Their cost with
\(C_K\) is \(O(d_h\delta^2(1+L))\). At each end of the main
portion multiply \(l_e\) from \eqref{eq:orders-lift} by a cutoff
decreasing from one to zero over length \(d\). Denote the sum by
\(l_*\). Then
\[
 \delta^{-2}\|\nabla l_*\|_2^2
 \le C\big(d(1+T)+d_h^2(1+\log L)/d\big)=o(1),
                    \qquad \sqrt L\|l_*\|_\infty=o(1).
\]
Use \(\Lambda_{l_*}V\) on the main portion.
By \eqref{eq:orders-mobius} the increase in the square root of
the cost is \(o_{i;K}(\delta)\). The full end traces agree by the
normal extension argument and \eqref{eq:orders-fulltrace}.

Call the resulting map \(V^+\) and put \(\widehat W\) equal
to its interpolation with \(W_i\) in the cap coordinate
\(\theta f_{V^+}+(1-\theta)f_{W_i}\) on \(d_0<r<d\).
This band has zero connection. At \(r=d\), \(\theta=0\) restores
the original trace. Equality of the cap coordinates along the
wall gives equality of the tangential pullbacks of the area
primitive, hence matching normal flux. The original end traces
were fixed in the flow layers. The cutoff derivative obeys
\begin{equation}\label{eq:orders-cut}
 \begin{split}
 \delta^{-2}\|(\nabla\theta)(f_{V^+}-f_{W_i})\|_2^2
 \le C\bigg(&\sum_{T-1\le j\le T^2+1}
          \frac{1+j}{j^2\log^2 T}\\
       &+\frac1{L d_0^2}+\frac{\delta^2}{d_0^4}
                              +\frac{d_h^2}{d_0^2}\bigg)=o(1).
 \end{split}
\end{equation}
On \(j<\log(1/r)<j+1\), \eqref{eq:orders-laurent} bounds the
squared remainder by \(C\delta^2 e^{-2j}(1+j)\).
The first-mode mismatch is \(O(\delta/\sqrt L)\) in \(L^2_z\) and
the rational tail is \(O(\delta^2/r^2)\).
The static end layer contributes \(O(d_h\delta)\) to the coefficient
by \eqref{eq:orders-read} and the \(O(d_h)\) variation of \(P_i\).
To conclude \eqref{eq:orders-cut}, use
\[
 |\nabla\theta|=\frac1{r\log(1/r)\log T},\qquad
 \sum_{T-1\le j\le T^2+1}\frac{1+j}{j^2\log^2T}\le\frac C{\log T},
 \qquad d_0^{-1}\le e^{\sqrt{\log L}}=L^{o(1)} .
\]

The coordinate suprema on this band are \(O(\delta L^C)\).
In the two squares we can use \(2\mathcal Df,2f_z-C_K\) with
norm errors \(o_{i;K}(\delta)\), since the unsubtracted vertical
norm is \(O_K(\delta\sqrt L)\). Write \(B_K\) for the full integral
on \(D_d\times J_e\). Convexity with weights \(\theta,1-\theta\) gives
\[
 \begin{aligned}
 &\fint_0^{2\pi}\big(B_K(\widehat W)-B_K(W_i)\big)\,\dd\phi
       +B_K^\theta(W_i)\\
 &\qquad\le\delta^2\fint_0^{2\pi}\!
    \left(H_{i,K}+8\pi\int_{J_i^M}|\beta_i'|^2\,\dd z\right)\dd\phi
       +C\delta^2/K+o_{i;K}(\delta^2).
 \end{aligned}
\]
The terms with weight \(1-\theta\) cancel. For \(U=W_i,\widehat W\)
use \(L^2\) norms with the additional factor \(\dd\phi/(2\pi)\)
in the volume measure. Then
\begin{equation}\label{eq:orders-uniform}
 \begin{split}
 &\|\Def U\|_2+\|U_z-E_{i,z}\|_2+\|U-N-E_i\|_2
       +\|r\nabla_w(U-E_i)\|_2\\
 &\hspace{16mm}
 +\left(\fint_0^{2\pi}\!\int(1+\tau_3+r^2)\,\dd\|I_U\|\,\dd\phi\right)^{1/2}
                                                       \le C\delta .
 \end{split}
\end{equation}
For \(\widehat W\) use the fixed \(K_0\) bound and
\(\|C_{K_0}-E_{i,z}\|_2\le C_{K_0}\delta\). On \(r<K_0\delta\)
use the area and the bounded transverse energy. On the complement,
the coefficient error \(O(L^{-1/2})\) and the tail give, for the
map and its weighted gradient,
\[
 \int_{K_0\delta}^d
 \left(\frac{\delta^2}{Lr^2}+\frac{\delta^4}{r^4}\right)r\,\dd r
 \le C\delta^2 .
\]
Apply the bounds for \(l_*\) and \eqref{eq:orders-cut}.
In the flow layers cut off \(r\) before \(2d_h\) and use the original
trace outside. By \eqref{eq:flows} and \eqref{eq:flow-m} the squared
norms contribute at most \(C d_h\delta^2 L=o(\delta^2)\).
The total mass bound is independent of \(K\).

\emph{Return to the original frame.} Write \([\,\cdot\,]\) for new minus old and set
\[
 Y=U-N,\quad D=\Def U,\quad X_j=Y\times U_j,\quad
 T_U(z)=\frac1{4\pi}\int_{D_d}X_2^\perp\,\dd A,\quad O^{-1}O_j=a_j\times\cdot .
\]
Here \(E(\cdot)\) denotes the Dirichlet integral on the comparison cylinder. Expanding \(OU=h_i+OY\) in the Dirichlet energy and using the common trace gives
\[
 [E(OU)-E(U)]
 =-2\int O^{-1}\Delta h_i\cdot[Y]+2\sum_j\int a_j\cdot[X_j]
      +\sum_j\int[|a_j\times Y|^2].
\]
Since \(Y^3=-|Y|^2/2\), the first and last terms are \(o(\delta^2)\) by \eqref{eq:frame-axis} and \eqref{eq:orders-uniform}. The vector triple product gives
\[
 X_1=-N\times X_2-N\partial_2Y^3+Y\times D,\qquad
 X_2^3=\partial_1Y^3+\big(Y\times(U\times D)\big)^3 .
\]
Integrate \(\partial_j[Y^3]\) by parts. Products with \(D\) or \(U_z\) cost \(O(\epsilon_i\delta^2L)\) after phase integration. The coefficient of \([X_2^\perp]\) is
\[
 -2(a_1\times N-a_2^\top)=-2O^{-1}\Def h_i
 =-2\delta L D_i^0+O((r+\delta)\epsilon_i),
\]
where \(a_2^\top\) denotes horizontal projection. The error pairs with \(Y\times U_2\) at cost at most
\[
 C\epsilon_i\|Y\|_2(\|r\nabla_wU\|_2+\delta\|\nabla_wU\|_2)
 \le C\epsilon_i\delta^2 L=o(\delta^2).
\]
Consequently, with the remainder estimated in \(L^1(\dd\phi/(2\pi))\),
\[
 [E(OU)-E(U)]=-8\pi\delta L\Re\int_{J_e}\overline{D_i^0}[T_U]\,\dd z+o(\delta^2).
\]
The common end traces and \(D_i^0=-2P_i''\) give
\[
 2\int C_K\cdot[U_z]=8\pi\delta\Re\int_{J_e}\overline{D_i^0}
            \int_{K\delta}^d [a_U(r,z)]\,\frac{\dd r}r\,\dd z .
\]
In \(D_r\) integrate \(X_2=U_1-N\times U_2-D\). In horizontal
components the first two terms give the boundary integral
\(\int_{\partial D_r}e^{-i\vartheta}U^\perp\,\dd s=4\pi a_U\).
On each dyadic annulus of radius \(s\ge r\ge K\delta\),
\eqref{eq:orders-uniform} gives
\(\|Y\|_2+\||w|\nabla_wU\|_2\le C\delta\).
With \(L^1\) norms in height and in the normalized phase measure,
\[
 \|a_U(r,\cdot)-T_U\|_1\le Cr\delta+\sum_{j\ge0}\frac{C\delta^2}{2^jr},
 \qquad \|T_U-\delta P_i\|_1\le C\delta/\sqrt L .
\]
For the second estimate average the first in \(\dd r/r\) over \((\delta^{3/4},\delta^{1/2})\) and project \(U-N-E_i\) onto its first angular mode. The two leading terms combine through
\[
 \int_{K\delta}^d[a_U]\frac{\dd r}r-L[T_U]
 =\int_{K\delta}^d[a_U-T_U]\frac{\dd r}r-(T+\log K)[T_U].
\]
After division by \(\delta^2\) the absolute mean error is at most
\[
 C\big(d+K^{-1}+(T+\log K)/\sqrt L\big)+o_{i;K}(1).
\]
The pairs have matching full flux, which is preserved by
\eqref{eq:exact-rotation}. Testing the matching flux in the \(U\)
coordinates with \(z\) gives \([\int\dd\mathcal F_{U,3}]=0\).
Expanding the square in \(B_K\) therefore gives the physical
cost difference
\[
 [E(OU)+8\pi\Mmass(I_U)]
    =[B_K(U)]+[E(OU)-E(U)]+2\int C_K\cdot[U_z].
\]
The last two terms cancel to within the preceding error in phase
average. Minimality bounds the phase average of \([B_K(U)]\)
below by \(-C\delta^2/K-o_{i;K}(\delta^2)\).
Use this in the convexity comparison to finish the proof, taking
\(i\to\infty\) at fixed \(K\).
\end{proof}

\subsection{A weighted variation of the roots}\label{sec:orders-rank}

At higher multiplicity a rank-one perturbation can lower the
root velocity cost. Choose it with the same middle pair at both
ends. Fix a target value \(y\ne0,\infty\) and take \(D\) to be
the diagonal matrix of the scaled roots of \(Q-B/y\) at one end. Put \(P_m=\mathbf1\mathbf1^*/m\), and use
\(s=|z|/l,\ \xi=s^k\). For \(h\ge0\) and phase \(\phi\) take
\begin{equation}\label{eq:orders-path}
 \begin{split}
 Z_j(s)&\in\spec\{\xi D+(1-\xi)h e^{i\phi}P_m\},\\
 \widehat H_\xi(\zeta)&=H_\xi(\zeta)
       -(1-\xi)h e^{i\phi}H_\xi'(\zeta)/m,\qquad
 H_\xi(\zeta)=\xi^mH(\zeta/\xi).
 \end{split}
\end{equation}
Apply the last line to \(Q\) and \(B\). The determinant identity
of Section~\ref{sec:cones} gives the first line. At zero both
pairs equal \((\zeta^{m-1}(\zeta-he^{i\phi}),0)\).
The leading numerator coefficient is
\(\xi p_{\pm,i}=P_i(z)+\xi\beta_{\pm,i}/\sqrt{L_i}\).
Use the same \(h,\phi\) at both ends.

\begin{lemma}\label{lem:orders-rank}
Set \(\alpha=1-1/k\), \(L_D=\|D-(\operatorname{tr}D)\Id/m\|_{\HS}\)
and
\[
 f(r)=\fint_0^{2\pi}\sum_j|\lambda_j(D+rhe^{i\phi}P_m)|^2\,\dd\phi
                                  -\|D\|_{\HS}^2-r^2h^2 .
\]
Then
\begin{equation}\label{eq:orders-schur}
 \begin{split}
 \fint_0^{2\pi}\!\int_0^1\sum_j|\partial_s Z_j|^2\,\dd s\,\dd\phi
  ={}&\frac{k^2}{2k-1}(\|D\|_{\HS}^2+h^2)\\
   &+\frac k4\int_0^\infty
   \frac{1+(2+\alpha)r+(1-\alpha)^2r^2}{r^2(1+r)^{2+\alpha}}
                                                    f(r)\,\dd r ,\\
 \frac{r^2h^2 L_D^2}{4m(L_D+rh)^2}
    \le{}&-f(r)\le C_m\min(L_D^2,r^2h^2).
 \end{split}
\end{equation}
The lower bound is read as zero when the denominator vanishes.
\end{lemma}

\begin{proof}
Apply the two Schur bounds in the proof of Lemma~\ref{lem:rank-one}
with radius \(rh\) and dimension \(m\). The averaged nonnormality
there is \(-f(r)\), giving the bounds in \eqref{eq:orders-schur}.

The change from \(s\) to \(\xi=s^k\) inserts the weight
\(\dd\xi/\dd s=k\xi^\alpha\) in the squared velocity integral.
With \(r=(1-\xi)/\xi\) and \(F=f+\|D\|_{\HS}^2+r^2h^2\),
the holomorphic root identity from Lemma~\ref{lem:rank-one} gives
\[
 k\int_0^\infty(1+r)^{-\alpha}
 \left(\frac F{(1+r)^2}-\frac {F'}{1+r}
                         +\frac{F''+F'/r}{4}\right)\dd r .
\]
The branch points are treated by the same root-cover argument.
With \(a=(1+r)^{-\alpha}\), integration by parts puts on \(f\)
the coefficient
\[
 \frac a{(1+r)^2}+\left(\frac a{1+r}\right)'
       +\frac{a''-(a/r)'}4
 =\frac a4\left(\frac1{r^2}+\frac{\alpha}{r(1+r)}
                         +\frac{\alpha(\alpha-3)}{(1+r)^2}\right).
\]
Use smooth cutoffs at zero and infinity. The errors vanish since
\(f=O(r^2)\) near zero and \(f=O(1)\) near infinity. The
polynomial terms integrate directly, proving the formula.
\end{proof}

For \(L_D\ge h>0\), integrate the last term of the numerator in
\eqref{eq:orders-schur} on \([L_D/h,2L_D/h]\). The change from
the dilation \(s^kD\) is at most
\begin{equation}\label{eq:orders-gain}
 \frac{k^2}{2k-1}h^2-
      c_{m,k}h^{2-1/k}L_D^{1/k}{\bf1}_{L_D\ge h}.
\end{equation}
For \(L_D<h\), use \(f\le0\). To compare disk costs before
integrating over the target, label the roots
by their end values \(\lambda_j\) at \(\xi=1\) and put
\(\mathcal I(\phi)=\int_0^1\sum|\partial_\xi Z_j-\lambda_j|^2\dd\xi\).
The case \(k=1\) of \eqref{eq:orders-schur} in the variable \(\xi\),
followed by integration of the cross term, gives
\[
 \fint_0^{2\pi}\mathcal I(\phi)\,\dd\phi\le h^2+2h\|D\|_{\HS},\qquad
 |Z_j-\xi\lambda_j|\le\sqrt{\mathcal I(\phi)}.
\]
If the two disk indicators differ then
\(\bigl|\,\xi|\lambda_j|-K\,\bigr|\le\sqrt{\mathcal I(\phi)}\).
Integrating the difference of squared speeds and then the old
squared speed on this set, with \(k\xi^\alpha\le k\), bounds
the error in replacing the full difference by the disk difference by
\[
 C_{m,k}(\mathcal I(\phi)+\|D\|_{\HS}\sqrt{\mathcal I(\phi)})\,
                         {\bf1}_{\|D\|_{\HS}+h\ge K}.
\]
Indeed both paths stay in the disk if \(\|D\|_{\HS}+h<K\),
by the matrix norm bound. The uniform coefficient bounds imply
\(\|D\|_{\HS}\le C(1+|y|^{-1})\). The averaged integrated error is
at most \(C\int_{|y|<C/K}(1+|y|^{-3/2})\dd\gamma=O(K^{-1/2})\).
The dilation disk cost tends to \eqref{eq:orders-model} with \(q=k\)
by domination by \(C_K(1+|y|^{-1/k})\). This gives the disk estimates
in Lemma~\ref{lem:orders-comparison}, with the physical factor \(4\pi/l\).

Suppose \(m\ge2\). If the limiting roots at one end are nonscalar
on a set of positive target measure, \eqref{eq:orders-gain}
gives a strict decrease for a sufficiently small common \(h>0\).
We need a uniform version. Suppose the monic pairs after scaling
all root lengths by \(e^{-k}\) have bounded coefficients and the
scaled leading numerator coefficient has fixed modulus \(|c|>0\).
If \(L_D=0\) almost everywhere on \(1\le|y|\le2\), writing
\(v=1/y\) would give
\[
 Q-vB=(\zeta-\lambda(v))^m,\qquad
 \lambda(v)=(-q_1+v n_1)/m ,
\]
where \(q_1,n_1\) are the coefficients of \(\zeta^{m-1}\).
Comparison at degree \(m-2\) is impossible since only the right
side has a nonzero quadratic term in \(v\).
By continuity of the root multiset and compactness, the integral
of \(\min(1,L_D/e^k)\) on this target annulus has a positive
uniform lower bound. Here \(e^k\) is the \(k\)-th power of the
end height. Taking \(h=e^kh_0\) for fixed small \(h_0\) gives
\begin{equation}\label{eq:orders-strict}
 \limsup_{K\to\infty}\limsup_i
 \left(\fint_0^{2\pi} H_{i,K}\,\dd\phi-\sum_\pm H_K^C(\pm e)\right)
                                      \le-\eta_0 e^{2k-1}
\end{equation}
Here \(\eta_0>0\) is independent of \(e\), by retaining the gain on
the target annulus and using the \(h^2\) bound on its complement.

\subsection{The case of a zero limiting coefficient}\label{sec:orders-zero}

Assume \(c=0\) in \eqref{eq:orders-record}. After the adjustment
of Lemma~\ref{lem:orders-away}, fix a good \(e\in(3,4)\).
On each prescribed larger cylinder let \(T=j\to\infty\) so slowly that
\[
 j^4\le\log L_i,\qquad
 \delta_i^{-1}\|W_i-N\|_{C^1(r\ge e^{-j^2}/2)}
          +|c_i|e^{2j^2}\le j^{-10} .
\]
For fixed \(j\) this annulus is eventually free of connection.
Thus the squares in \eqref{eq:zz} outside \(d_0=e^{-T^2}\) contribute
\(o(\delta_i^2)\) in Lemma~\ref{lem:orders-comparison}.

At the limiting ends \(n_1=0\), and
\(|\lambda_j|\le C(1+|y|^{-1/2})\) by the polynomial equation.
In particular \(M_\infty(\pm e)=\int |x|^2\dd\nu_{\pm e}<\infty\).
At finite \(i\) we still work on disks. Let \(s=|z|/l\),
\(\zeta=\bar w/(\delta_i s)\), \(A=P_i(\pm l)\) and
\(F_{\pm,i}=B_{\pm,i}/Q_{\pm,i}\). For each end choose any
denominator root \(b_0^*\), including a common root if necessary.
Take the coordinate
\begin{equation}\label{eq:orders-linear}
 F_{\pm,i}(\zeta)+ A\,\frac{s^{k-1}-1}{\zeta-b_0^*}.
\end{equation}
Write \(\zeta_0=\bar w/\delta_i=s\zeta\). Multiplication of
the numerator and denominator by \(s^m\) gives the monic pair
in \(\zeta_0\), with the common factors retained. Its middle
value is \((\zeta_0^m,0)\). The leading numerator coefficient
is \(P_i(z)+s\beta_{\pm,i}/\sqrt{L_i}\), so
\(\beta_i=s\beta_{\pm,i}\). The coefficients and their derivatives
are bounded.

On \(|w|<sK\delta_i\) split the velocity into dilation and change
of numerator. At fixed \(K\) the upper limit of the dilation cost
per end is bounded by \(M_\infty(\pm e)/(2e)\).
Indeed bound \(|\zeta|^2{\bf1}_{D_K}\) by a continuous compactly
supported weight at most \(|\zeta|^2\) and apply bounded convergence
to the root sums. For the change of numerator put
\(d'=|\zeta-b_0^*|\). For \(k\ge2\), changing variables to
\(s^{k-1}\) and projecting the coordinate onto the line of
variation gives
\[
 \int_0^1\frac{|A|^2 s^{2k-2}\dd s}
 {d'^2(1+|F_{\pm,i}+A(s^{k-1}-1)/(\zeta-b_0^*)|^2)^2}
          \le C_k\frac{|A|^2}{d'^2}\min(1,d'/|A|).
\]
Its integral over \(D_K\) is
\(O_K(|A|^2(1+|\log |A||))=o_{i;K}(1)\), with value zero when
\(A=0\). For \(k=1\) this part is absent. Persistent markers
move only by dilation. On \(sK<|w|/\delta_i<K\) Laurent division
bounds the first-term cost by
\(C_e(|c_i|^2+L_i^{-1})\int_0^1|\log s|\dd s\).
The differentiated remaining powers are bounded by
\(Cs/(|w|/\delta_i)^2\), with squared integral \(O_e(K^{-2})\).
By \eqref{eq:orders-comparison} we obtain
\begin{equation}\label{eq:orders-equality}
 \limsup_i\delta_i^{-2}B_K^\theta(W_i)
 \le\sum_\pm\left(\frac{M_\infty(\pm e)}{2e}
               +\frac{8\pi}e|B_o(\pm e)|^2\right)+C_e/K .
\end{equation}

Use \eqref{eq:orders-moment} and \eqref{eq:orders-bmode} with
\(q=1\) in the lower bound. Let \(K\to\infty\) after taking the
sequence limit. All squared remainders on fixed disks must vanish.
The transport equation tested by \(\varphi(x/t)\) away from zero
therefore gives
\begin{equation}\label{eq:orders-dilation}
 \nu_{\pm t}=(x\mapsto(t/e)x)_\#\nu_{\pm e},\qquad
 v(x,z)=x/z,\qquad B_o(\pm t)=(t/e)B_o(\pm e).
\end{equation}
The velocity is expressed in the original height \(z\).
Repeating the comparison on a subsequence realizing the upper
limit of \(\|b_i'\|_2\) gives convergence of the norms and hence
\(b_i'\to B_o'\) strongly in \(L^2(J_e)\).

If \(k\ge2\), \eqref{eq:orders-smallheight} forces the two end
measures to be \(8\pi m\delta_0\) and \(B_o=0\). Indeed, any bounded annulus of positive end mass away from zero
would give \(\int_{-t}^{t}M_K\ge c_1 t^3\) by
\eqref{eq:orders-dilation}. A nonzero scalar end reading would
give the same lower order \(t^3\) for \(\int_{-t}^t|B_o|^2\).
Both contradict \(2k+1-2b>3\) in \eqref{eq:orders-smallheight}. Since
\(\|C_K-E_{i,z}\|_2\le C_{K,e}\delta_i|c_i|\), the first
bracket in \eqref{eq:zz} is \(o(\delta_i^2)\) on a cylinder
slightly larger than \(C_1\), by \eqref{eq:orders-equality}
and the slow choice of \(T\).

\medskip
\noindent\emph{The two free middle values at order zero.}
Let \(k=1\). By \eqref{eq:orders-equality} and the matching lower
bound, the strict gain in \eqref{eq:orders-gain} is impossible.
Thus at each end the limiting roots coincide a.e. in the target,
automatically so for \(m=1\). Since \(n_1=0\),
\[
 m\lambda_\pm=\sum_{j=1}^m Z_j(1)=-q_{1,\pm}
\]
by Vi\`ete's formula, where \(q_{1,\pm}\) is the coefficient of
\(\zeta^{m-1}\) in the limiting denominator at that end.
Translate both dilations by \((1-s)\mathfrak b\), \(\mathfrak b\in\CC\).
The leading numerator coefficient is unchanged and the limiting
cost changes by
\[
 \frac{4\pi m}e\sum_\pm
       (|\mathfrak b|^2-2\Re(\overline{\mathfrak b}\lambda_\pm)).
\]
The disk error estimate following \eqref{eq:orders-gain} applies
with \(\mathcal I(\phi)=m|\mathfrak b|^2\). Nonnegativity for every
\(\mathfrak b\) gives \(\lambda_++\lambda_-=0\). Thus, with
\(v_0=\overline{\lambda_+}/e\),
\(\nu_z=8\pi m\delta_{v_0z}\) and \(j=v_0\nu\).

For the second middle value take \(\xi_0\in\CC\) arbitrary,
\(\lambda=\xi_0/\sqrt{L_i}\), \(x=w/\delta_i\), and vary the coordinate to
\[
 F_{\pm,i}(\bar x/s)+\frac{(1-s)\lambda}{\bar x-sb_0^*}.
\]
The two middle pairs are \((\zeta^m,\lambda\zeta^{m-1})\), and
\(\beta_i=s\beta_{\pm,i}+(1-s)\xi_0\). On \(|x|<sK\) use the
same dilation bound. Substitution \(u_0=1/s-1\) bounds the
change of numerator by the integral on \(D_K\) of
\[
 \int_0^\infty\frac{|\lambda|^2\dd u_0}
 {d'^2(1+|F_{\pm,i}(\zeta)+u_0\lambda/(\zeta-b_0^*)|^2)^2}
                                      \le C|\lambda|/d'.
\]
On \(sK<r_x=|x|<K\) the \(s\)-derivative is bounded by
\(C((|p_{\pm,i}|+|\lambda|)/r_x+s/r_x^2+|\lambda|/r_x^2)\).
The first two terms cost \(o_{i;K}(1)+O(K^{-2})\) in squared
integral. For \(r_x<c_0|\lambda|\) the modulus of the coordinate
is at least \(c_1|\lambda|/r_x\), by large \(K\) and small \(c_0\).
Using \(s<r_x/K\), the last term costs at most
\[
 \frac C K\int_0^K\frac{|\lambda|^2}{r_x^2}
       \min(1,(r_x/|\lambda|)^4)\dd r_x\le C|\lambda|/K .
\]
For \(\lambda=0\) the last term is absent.
The only change on the right of \eqref{eq:orders-equality} is
therefore \(B_o(\pm e)\mapsto B_o(\pm e)-\xi_0\). Varying
\(\xi_0\) gives \(B_o(e)+B_o(-e)=0\), say \(B_o(z)=d_1z\).

\medskip
\noindent\emph{Tilting the axis.}
Replace \(a_{s_i}\) by \(a'_i=a_{s_i}+\delta_i d_1/\sqrt{L_i}\)
and call the new field \(E'\). The added vertical field on
\(A_i\) has square norm divided by \(\delta_i^2\) tending to
\(8\pi|d_1|^2|J_e|\). Its corresponding pairing with the old
vertical remainder is \(8\pi\Re\int_{J_e}\overline{d_1} b_i'\)
and has the same limit. The added square norm elsewhere is
\(o(\delta_i^2)\). On a fixed transverse disk containing \(D_1\)
in its interior, over \(J_e\), \eqref{eq:orders-equality} gives
\[
 \limsup_i\delta_i^{-2}
 \left(\int\dd\dir_W-2\int W_z\cdot E'_z+\int|E'_z|^2\right)
                                  \le4\pi m|v_0|^2|J_e|.
\]
The flux on this cylinder satisfies
\[
 \int\dd\mathcal F_3=-8\pi m|J_e|+o(1),\qquad
 \int\dd\mathcal F_\perp=-8\pi m\delta_i v_0|J_e|+o(\delta_i).
\]
For the second equality use \eqref{eq:orders-transport} on fixed
scaled disks. On annuli of radii \(r>K\delta_i\) the mass is at
most \(C\delta_i^2/r^2\) and the oriented cost at most
\(C\delta_i^2\) per annulus. Summation bounds the flux tail by
\(C\delta_i/K\). The end strips of width \(d'\) on a fixed scaled
disk cost \(C_K\delta_i(\sqrt{d'}+\delta_i\sqrt{L_i})\) in flux.

Take \(n_i=(\delta_i v_0,1)/\sqrt{1+\delta_i^2|v_0|^2}\).
By the two flux identities,
\[
 \int(n_i-e_3)\cdot\dd\mathcal F
 =-4\pi m\delta_i^2|v_0|^2|J_e|+o(\delta_i^2).
\]
On \(r<K\delta_i\), \(\|E'_z\|_2=o_K(\delta_i)\).
With \(r_j=2^jK\delta_i\) on the remaining annuli,
\[
 \left|\int(\partial_{n_i}W-W_z)\cdot E'_z\right|
 \le o_K(\delta_i^2)+C|a_i'|\delta_i^2\sum_{j\ge0}r_j^{-1}
 =o(\delta_i^2).
\]
The nonnegative sum of squares therefore has integral \(o(\delta_i^2)\).
Rotating the vertical field costs at most
\(C\delta_i|a_i'|/\delta_i=o(\delta_i)\) in \(L^2\) by
Section~\ref{sec:neighbor}, proving the first-bracket estimate.

\medskip
\noindent\emph{Recovery of the map and moment terms.}
Work in the final coordinates and write \(U=W-N-E\) for the
adjusted quantities. On a fixed larger cylinder,
\[
 \begin{split}
 \|U_z\|_2+\|\Def W\|_2+
       \left(\int(1+\tau_3)\dd\|I\|\right)^{1/2}&=o(\delta_i),\\
 \|U\|_2+\|r\nabla_w U\|_2+
       \left(\int r^2\dd\|I\|\right)^{1/2}&=O(\delta_i).
 \end{split}
\]
By \eqref{eq:orders-window}, for fixed small \(t>0\),
\[
 \limsup_i\frac1{\delta_i^2}
 \left[\int_{C_t}(|U|^2+r^2|\nabla_w U|^2)\,\dd x
       +\int_{C_t}r^2\,\dd\|I\|\right]\le Ct^{3+2p-2b}.
\]
At order zero the new \(C_t\) lies in the old \(C_{2t}\).
The squared distance error and the squared norm of the coefficient
correction are bounded, respectively, by
\[
 C(\delta_i t)^2t,\qquad
 C\delta_i^2 t^3\frac{1+\log(t/\delta_i)}{L_i}
   =(C+o_i(1))\delta_i^2t^3 .
\]
The rotation estimates of Section~\ref{sec:neighbor} on the rescaled
cylinder and the target adjustment give the same order.
Off the new axis \(U/\delta_i\to0\) locally on compact sets.

Average in \(z\) from \((-t,t)\) to a fixed interior interval
\(H\ni0\). Since \(\|U_z\|_2=o(\delta_i)\),
\[
 \limsup_i\delta_i^{-2}\int_{D_t\times H}|U|^2
 \le\frac{C_H}t\limsup_i\delta_i^{-2}\int_{C_t}|U|^2
 \le C_Ht^{2+2p-2b}.
\]
Use off-axis convergence outside \(D_t\), then let \(t\downarrow0\).
Thus \(\|U\|_2=o(\delta_i)\) on the smaller cylinder.

For \(q=r^2\zeta(w)^2\) with a smooth compactly supported cutoff
equal to one on the desired disk, put \(\pi(w,z)=z\) and
\[
 J^c=-\pi_\#(q\,\mathcal F_3)+
 \left(\int q(-2\nabla_w W:\nabla_w E+|\nabla_w E|^2)\dd w\right)\dd z .
\]
It differs from the projection of
\(q(|\nabla_w U|^2\dd w\dd z+8\pi\dd\|I\|)\) by a measure of
total variation \(o(\delta_i^2)\), by \eqref{eq:oriented}.
In the following formula all gradients and Laplacians are
transverse. The two graph flux components divided by two are
\((W_1-\Def W)\cdot W_z\) and \((W_2-W\times\Def W)\cdot W_z\).
Using closedness and integrating by parts gives
\begin{equation}\label{eq:orders-corr}
 \begin{split}
 (J^c)'={}&-2\left(\int(\nabla q\cdot\nabla U)\cdot U_z\,\dd w\right)\dd z
          -8\pi\pi_\#(\nabla q\cdot\tau_\perp\,\dd\|I\|)\\
 &+2\left(\int q\Delta E\cdot W_z+U\cdot\Delta(qE_z)\,\dd w\right)\dd z
                       +\mathcal R_i,\\
 \|\mathcal R_i\|_{\rm TV}&\le C\int r|\Def W|\,|W_z|\,\dd w\dd z .
 \end{split}
\end{equation}
The two integrations by parts use
\[
 \begin{aligned}
 -\int q\nabla W_z:\nabla E\,\dd w
   &=\int W_z\cdot(\nabla q\cdot\nabla E+q\Delta E)\,\dd w,\\
 -\int\nabla U:\nabla(qE_z)\,\dd w
   &=\int U\cdot\Delta(qE_z)\,\dd w .
 \end{aligned}
\]
These identities hold distributionally in \(z\). Between the
transition annuli \(r^2/\bar w=w\). Writing
\(A_i^{\rm in}=\{\delta_i<r<2\delta_i\}\), we have
\[
 \begin{gathered}
 \|q\Delta E\|_{2;A_i^{\rm in}}+\|\Delta(qE_z)\|_2=o(\delta_i),\qquad
 \|W_z\|_{2;A_i^{\rm in}}+\|rW_z\|_2=o(\delta_i),\\
 |\tau_\perp|^2\le2(1+\tau_3) .
 \end{gathered}
\]
By Cauchy--Schwarz in \eqref{eq:orders-corr},
\(\|(J^c)'\|_{\rm TV}=o(\delta_i^2)\). Thus \(J^c/\delta_i^2\)
has a \(BV\) density of oscillation \(o(1)\).
Its mean on \((-t,t)\) has limiting modulus at most
\(Ct^{2+2p-2b}\) by the small-cylinder bound and convergence off
\(D_t\). Let \(t\downarrow0\) to obtain the moment estimate.

We have \(Z(W,E;1)=o(\delta_i)\). Change the cutoff to
\(\delta_i/4\). Retain \(a_i'\) for \(p=0\) and recompute
\eqref{eq:coefficient-choice} for \(p>0\). The respective errors in
\(Z\) are bounded by
\[
 C|a_i'|=o(\delta_i),\qquad
 C|a_{s_i}|+C\sqrt{L_i}\,\frac{|a_{s_i}|}{L_i}=o(\delta_i).
\]
The coefficients are \(o(\delta_i)\) as well. Thus
\(d_p(s_i)\le\delta_i/4\), contradicting \(\delta_i<2d_p(s_i)\).
This excludes \(c=0\), including \(b=\vartheta_+\) at positive order.

We also need the case \(E_i=P_i=0\), \(d_h=L_i^{-4}\). Assume \eqref{eq:frame-axis}, \(\delta_i=Z(W_i,0;1)\), vanishing normalized limit off the axis and, for some \(\beta>0\),
\[
 Z(W_i,0;t)\le C\delta_i t^\beta\quad(0<t\le1),\qquad
 Z(W_i,0;t)\le C_t\delta_i\quad(t>1)
\]
at each fixed \(t\). The power in \eqref{eq:orders-smallheight} is now \(3+2\beta>3\). Linear dilation without numerator correction gives \eqref{eq:orders-dilation}, hence zero end moments and \(B_o=0\). The preceding recovery yields \(Z(W_i,0;1)=o(\delta_i)\), a contradiction.

\subsection{A nonzero coefficient at higher multiplicity}
\label{sec:orders-high}

Assume \(c\ne0,\ m\ge2\). First let \(p\ge1\), with \(b=\vartheta_1\)
in \eqref{eq:orders-record}. We claim
\begin{equation}\label{eq:orders-unifmult}
             \sup_{t>0}\limsup_i\frac{d_p(ts_i)}{\delta_i t^p}<\infty .
\end{equation}
Otherwise choose fixed \(t_j>0\) for which infinitely many \(i\)
satisfy \(d_p(t_js_i)>j\delta_i t_j^p\).
On \(0<us_i\le s_0\) take a point \(u_j\) giving at least half
the supremum of
\[
      d_p(us_i)u^{-p}\max(u/t_j,t_j/u)^{-\vartheta_+}.
\]
By \eqref{eq:orders-record} the expression is bounded above by
\[
 C_j\delta_i\min(u^{\vartheta_+-\vartheta_1},
                          u^{-(\vartheta_+-\vartheta_1)}) .
\]
Since \(\vartheta_+>\vartheta_1\) and the selected value is bounded
below by \(j\delta_i/2\), \(u_j\) stays in a compact interval
depending only on \(j\). Moreover
\[
 d_p(u_js_i)\ge j\delta_i u_j^p/2,\qquad
 d_p(tu_js_i)\le2d_p(u_js_i)t^p\max(t,t^{-1})^{\vartheta_+}.
\]
For fixed \(j\), take the multiplier \(u=u_j\). By \eqref{eq:orders-neighbor}
along the finite chain,
\[
 C_j^{-1}\delta_i\le\delta_{us_i}\le C_j\delta_i,\qquad
 d(Q_{us_i})-u^pd(Q_{s_i})=O_j(\delta_i).
\]
Choose \(i=i(j)\) so large that
\[
 \begin{gathered}
 \frac12\le\frac{\log(1/\delta_{us_i})}{L_i}\le2,\qquad
 \frac{|d(Q_{us_i})-u^pd(Q_{s_i})|}{u^p\delta_iL_i}\le\frac1j,\\
 us_i<1/j,\qquad \delta_{us_i}>j(us_i)^{p+\vartheta_1} .
 \end{gathered}
\]
Then \eqref{eq:coefficient-choice} gives
\(|a_{us_i}|/\delta_{us_i}=O(1/j)\), the excluded case \(b=\vartheta_+,\ c=0\).

At each fixed dyadic multiplier \(R\) use the frame at \(Rs_i\)
and set \(\widehat\delta_i=R^p\delta_i\). By
\eqref{eq:orders-unifmult} and \eqref{eq:orders-neighbor},
\[
 \limsup_i\delta_{Rs_i}/\widehat\delta_i\le C,\qquad
 a_{Rs_i}/\widehat\delta_i=c_i+O_R(1/L_i).
\]
The second estimate follows from the neighboring coefficient
bound divided by \(L_i\) on a fixed chain. Since \(c\ne0\),
the cutoff ratio is also bounded below. Changing the local field
to cutoff \(\widehat\delta_i\) and coefficient \(R^pa_{s_i}\)
costs \(O(\widehat\delta_i)\) in the limit with uniform constant.
The coefficient error divided by \(\widehat\delta_i\) costs
\(O_R(1/\sqrt{L_i})\) and vanishes first.

Fix \(R\) while taking \(i\to\infty\). In the coordinates at
\(Rs_i\) the transverse position scale, expressed in the old
coordinates, is \(\delta_iR^k\). The relative frame differs from
the identity by \(O_R(\delta_i)\) in \(C^1\). By
\eqref{eq:exact-rotation}, the induced area error is bounded
in \(L^1\) by \(C_R\delta_i(1+\|\nabla W_i\|_1)\).
The radial annuli differ by logarithmic intervals of bounded
length for fixed \(R\). The projection errors on those intervals
are \(O_R(L_i^{-1/2})\), and the factor \(r\) in \(a_U\) controls
the frame change. Thus at the new height \(\zeta=z/R\) the
limiting slice and mode are
\[
 (x\mapsto x/R^k)_\#\nu_{R\zeta},\qquad R^{-k}B_o(R\zeta).
\]
In these limiting coordinates apply \eqref{eq:orders-tight} and
the trace bound on \(1/4\le|\zeta|\le1/2\). The constants are
uniform over the fixed dyadic \(R\). Covering the original
heights \(0<|z|\le1\) gives
\begin{equation}\label{eq:orders-uniftail}
 \widehat\nu_z=(x\mapsto x/|z|^k)_\#\nu_z,\qquad
 \widehat\nu_z(|x|>K)\le C/K^2,\qquad |B_o(z)|\le C|z|^k .
\end{equation}
Only countably many fixed multipliers were used.

At a.e. height choose \(y_1,y_2\) in two fixed target disks away
from \(0,\infty\) with separated reciprocal images. By
\eqref{eq:orders-endmeasure} and \eqref{eq:orders-uniftail} they may
be chosen so that all scaled roots lie in \(D_K\) for a fixed \(K\).
Vi\`ete's formulas give uniform coefficient bounds via
\[
 Q_j=Q-B/y_j,\qquad B=\frac{Q_1-Q_2}{y_2^{-1}-y_1^{-1}},\qquad
 Q=Q_1+B/y_1 .
\]
Since \(n_1=c(\operatorname{sgn}z)^k\ne0\), Rouch\'e's theorem
for \(B-yQ\) on a fixed large circle gives \(m-1\) bounded roots
for small \(|y|\). Their sum leaves one root \(n_1/y+O(1)\). Hence
\begin{equation}\label{eq:orders-finitepart}
 \begin{split}
 \widehat\nu_z(|x|>u)&=8\pi|c|^2u^{-2}+O(u^{-3}),\\
 M_K(z)/|z|^{2k}
 &=16\pi|c|^2\log(K/|z|^k)+A(z)+O(|z|^k/K).
 \end{split}
\end{equation}
The second formula follows from
\(\int\min(|x|^2,K^2)\,\dd\nu_z
=\int_0^K 2r\,\nu_z(|x|>r)\,\dd r\).
The bounded measurable \(A(z)\) is the remaining finite part
after subtraction of the logarithm.

For \(0<t<1\) define
\[
 F(t)=\sum_\pm\left(A(\pm t)+16\pi |B_o(\pm t)|^2/t^{2k}\right).
\]
Take \(q=k\) in \eqref{eq:orders-moment} and subtract the equality
for the dilated end. Its moment is
\((t/e)^{2k}M_{K(e/t)^k}(\pm e)\). The logarithmic terms in
\eqref{eq:orders-finitepart} cancel pointwise. The exterior terms
differ after height integration by \(O_e(1/K)\), since both
\(K^2\) times the tails equal \(8\pi|c|^2t^{2k}+O(t^{3k}/K)\).
Do the same subtraction in \eqref{eq:orders-bmode} with
\((t/e)^kB_o(\pm e)\). Dropping the squares and using
\eqref{eq:orders-comparison}, \eqref{eq:orders-endreading}
and \eqref{eq:orders-strict}, we obtain
\begin{equation}\label{eq:orders-sup}
 \frac{k(k-1)}2\int_0^e t^{2k-2}(F(e)-F(t))\,\dd t
                                \le-\eta_0 e^{2k-1}
\end{equation}
for almost every \(0<e<1\). The upper bound uses
\(\beta_i=s^k\beta_{\pm,i}\). All limits for the actual comparison
are first taken on the subsequence for this \(e\), then as
\(K\to\infty\). Choose a good \(e\) within \(\epsilon\) of the
essential supremum in value. The left side is at least
\(-k(k-1)\epsilon e^{2k-1}/(2(2k-1))\), a contradiction.

For \(p=0,\ k=1\) fix one good pair of ends. In
\eqref{eq:orders-moment} the negative moment term vanishes and
the single-slice calculation gives
\[
 \lim_{K\to\infty}K^2\nu_{\pm t}(|x|>K)=8\pi|c|^2t^2
 \quad\text{for a.e. }t .
\]
Fatou's lemma for the exterior term and dominated convergence for
the fixed-end dilation give a nonnegative lower limit for the cost
difference. For \(m\ge2\), \(n_1\ne0\) gives nonscalar roots on a
set of positive measure, contradicting \eqref{eq:orders-gain}.

\subsection{The coefficient at multiplicity one}\label{sec:orders-one}

It remains to exclude a record with \(m=1,\ c\ne0\).
The Schur remainder vanishes for a single root. We shall vary
the residue of that root. We first return to a frame in which
the axial defect is small.

For \(p=0\) take \(V_i=W_i,\ \eta_i=C\delta_i\sqrt{L_i}\).
For \(p\ge1\) let \(Q_{s_i}^0\) be the orthogonal projection
of \(Q_{s_i}\) onto \(\ker d\), and set
\[
 \widetilde O_i=O_H(s_i\,\cdot)\mathcal R(Q_{s_i}^0),\qquad
 V_i=\widetilde O_i^{-1}u(s_i\,\cdot),\qquad
 \eta_i=C_p\delta_i L_i .
\]
On a fixed larger cylinder
\(\|Q_{s_i}-Q_{s_i}^0\|_{C^3}\le C_p|d(Q_{s_i})|\le C_p\delta_i L_i\).
By \eqref{eq:orders-window}, adding back the explicit field and
changing frame, we have
\begin{equation}\label{eq:orders-one-bound}
 \begin{gathered}
 \int_{C_4}\dd\dir_{V_i}+
 \int_{C_4}|V_i-N|^2\dd x+\int_{C_4}r^2\dd\mm_{V_i}\le C\eta_i^2,\\
 \sum_{j=1}^3\|\nabla^j\widetilde O_i\|_\infty\le C\eta_i^\omega,\qquad
 \|\ten(\widetilde O_iN)\|_{C^1}
  +\|\Def(\widetilde O_i N)(0,\cdot)\|_\infty\le C\eta_i^{1+\omega}
 \end{gathered}
\end{equation}
for some fixed \(\omega>0\) depending on \(p\).
Indeed the linear defect is zero for \(Q_{s_i}^0\) and the error
powers in \eqref{eq:frame-axis} have a strictly positive margin
over \(p+\vartheta_1\). Covariance of the transverse defect controls
the frame change using only the derivatives of the relative rotation.
The complete degree remains \(-1\). For the constant frame the
last line is automatic.

Suppress \(i\). Choose \(\sigma,\alpha_*>0\) and set
\[
 \ell=1+\log(1/\eta),\qquad R=\eta^\sigma,\qquad
 2\sigma<1/10,\quad \sigma<\omega,\quad 0<\alpha_*<\vartheta_0 .
\]
Then \(\eta^{1/10}=o(R^2)\) and \(\eta^\omega=o(R)\).
The grid error estimate below uses
\(\alpha_*+\vartheta_0<\vartheta_1/2\).
Use \(f=V^\perp/(1+V^3)\) wherever \(V\) is in the northern cap.
Define
\begin{equation}\label{eq:orders-reading1}
 A_f(r,z)=r\fint_0^{2\pi}e^{-i\vartheta}
            f(re^{i\vartheta},z)\dd\vartheta,\qquad
 P_0(z)=\frac1{\log 2}\int_R^{2R} A_f(r,z)\frac{\dd r}r .
\end{equation}

\begin{lemma}\label{lem:orders-phase}
For all sufficiently large \(i\) there is a function \(P\),
independent of the amplitude \(t\) below, such that
\begin{equation}\label{eq:orders-phase}
 \begin{split}
 \|P-P_0\|_{\infty;[-1,1]}&\le C\eta R^{\vartheta_1/2},\\
 \int_{[-1,1]\cap\{|P|\le t/3\}} |P'|^2\dd z
               &\le C_M t^2\ell
       \quad\text{for a.e. }t\in[\eta\ell^{-M},\eta].
 \end{split}
\end{equation}
The second bound holds for each fixed \(M>0\) on a tail of the
sequence.
\end{lemma}

\begin{proof}
We smooth the annular reading before choosing \(t\). The lower bound
and the comparison use this same reading and the same finite part of
the radial logarithmic integral.

\medskip
\noindent\emph{End data and the annular reading.}
Cap \(V\) to \(N\) in \(1<r<2\) for the plane identities.
Only \(r<1\) is used in the physical comparison.
By the proof of \eqref{eq:orders-away}, on
\(\eta^{1/10}\le r\le2,\ |z|\le9/4\),
\[
 |V-N|+r|\nabla V|+r^2|\nabla^2V|\le C\eta r^{-3/2}
\]
and there is no connection. The cap adds \(O(\eta^2)\) to the
bounds in \eqref{eq:orders-one-bound}. With
\(d(z)=\int_{\CC}|\Def V|^2\dd w\),
\[
 \int d\le C\eta^2,\qquad \sup_z\|V-N\|_{2;\CC}\le C\eta,\qquad
                   \|P_0\|_\infty+\|P_0'\|_2\le C\eta .
\]
Use the one-dimensional trace inequality and the scale-independent
\(L^2\) operator norm in \eqref{eq:orders-reading1}.
For almost every height the Laurent argument of
\eqref{eq:orders-laurent}, with the outer disk enlarged past
the cap, gives \(f=q_0(z)/\bar w+e_0\) and, for
\(D(z)=\eta+\sqrt{d(z)}\),
\begin{equation}\label{eq:orders-one-laurent}
 \begin{gathered}
 \|\nabla_w e_0\|_{2;R/4<r<2}\le CD(z),\qquad
 \sup_{r\ge R/2}|e_0|\le CD(z)\sqrt\ell,\\
                         |P_0-q_0|\le CRD(z)\sqrt\ell .
 \end{gathered}
\end{equation}
For the supremum estimate compare dyadic averages from the
exterior to the annulus of the point, then averages on annuli
centered at that point down to radius \(R^6\). Poincar\'e and
bounded overlap give the loss \(C\sqrt\ell\). Inside the last
disk use the gradient bound \(C\eta r^{-5/2}\) and
\(|q_0|\le CD(z)\). For \(r\ge2\) the coordinate of the capped
map is zero.

Select \(e_-\in(-2,-3/2),\ e_+\in(3/2,2)\) with
\eqref{eq:orders-good} for \(\epsilon=\eta,\ E=0\), and
\[
       \int_H\|V_z\|_{2;\CC}^2\dd z\le C\eta^2|H|
\]
for each interval \(H\subset J=[e_-,e_+]\) meeting an end.
Indeed for \(g(z)=\|V_z\|_2^2\) the one-dimensional maximal inequality gives
\[
 |\{Mg>A\eta^2\}|\le C\|g\|_1/(A\eta^2)\le C/A .
\]
Combine with coarea and averaging, excluding exceptional heights.
Apply Section~\ref{sec:orders-ends} with \(d_h=A_{\rm end}R\).
Before cutoff, the terminal coordinate and the signed moment are
\[
 b_\infty+\frac{p_e}{\bar w-\bar b_e},\qquad
 B(z)=-\frac1{8\pi}\int w\,\dd\mathcal F_{V,3,z}.
\]
For \(p_e=0\) retain a negative unit at \(b_e\). Then
\begin{equation}\label{eq:orders-trueends}
 \begin{split}
 |p_e|+|b_e|&\le C\eta,\qquad
 |b_\infty|\le C\eta\sqrt\ell,\qquad |p_e-q_0(e)|\le CR\eta,\\
 |b_e-B(e)|&\le C(R\eta+\eta^2/R+\eta^2\sqrt\ell).
 \end{split}
\end{equation}
The first line follows from \eqref{eq:orders-firstmoment}--%
\eqref{eq:orders-read}. Cut off \(w\) at \(d_h\).
The flow error is \(O(R\eta)\) by \eqref{eq:orders-flowtest}, the
initial tail is \(O(\eta^2/d_h)\), and removing \(b_\infty\) costs
\(O(\eta\sqrt\ell)\,O(\eta)\). For the centered kernel
\[
 \dd\kappa_e=\frac{|p_e|^2\,\dd A}{\pi(|w-b_e|^2+|p_e|^2)^2},
 \qquad \int w\,\dd\kappa_e=b_e,\qquad
 \int_{|w|>d_h}|w|\,\dd\kappa_e\le C\eta^2/R .
\]
Use \(\kappa_e=\delta_{b_e}\) for \(p_e=0\).

Let \(p_l,b_l\) interpolate the two pairs of parameters affinely
on \(J\) and put \(c_0=b_l'\). On \(D_1\times J\) take the complex
harmonic function \(B_0\) with lateral value \(f-p_l/\bar w\)
and end values \(\chi_0(r)(f-p_e/\bar w)\), where
\(\chi_0=0\) on \(D_{R/2}\), \(\chi_0=1\) outside \(D_R\)
and \(|\chi_0'|\le C/R\).
By \eqref{eq:orders-one-laurent} and \eqref{eq:orders-trueends}
the end values have \(H^1\) and supremum norms at most
\(C\eta\ell^C\). Interpolating them and correcting on a fixed
outer band, the Dirichlet principle and the maximum principle give
\begin{equation}\label{eq:orders-harmonic}
 \|B_0\|_\infty+\|\nabla B_0\|_2\le C\eta\ell^C,\qquad
 \int_{D_{2R}\times J}|\nabla B_0|^2\le CR\eta^2\ell^C.
\end{equation}
Within distance \(R\) of an end subtract the half-space Poisson
extension \(P_s a\) of the localized end value \(a\).
Fourier transformation gives
\(\|\nabla_{w,s}P_s a\|_2\le C\|\nabla_w a\|_2\) at each height.
Use odd reflection for the difference and the interior bound
\(C\eta\ell^C/d_0(z)\) elsewhere, where \(d_0\) is distance to the ends.
Thus
\[
 \int_{D_{2R}\times J}|\nabla B_0|^2
 \le C\eta^2\ell^C\left(R+R^2\int_R^{|J|}\frac{\dd s}{s^2}\right)
 \le CR\eta^2\ell^C .
\]
Choose \(\rho\in[R,2R]\) by averaging so that
\[
 \|\nabla B_0(\rho e^{i\vartheta},z)\|_{L^2_{\vartheta,z}}
       \le C\eta R^{-1/2}\ell^C,\qquad
 \|\nabla B_0(\rho e^{i\vartheta},z)\|_{L^1_z L^2_\vartheta}
       \le C\eta\ell^C .
\]
For the second use the first near the ends and the pointwise
bound elsewhere. Choose a Lebesgue radius for the boundary
integrals as well. Green's identity on the annulus follows by
a radial cutoff and passage to this radius, first on a countable
dense family of smooth tests and then by the trace inequality.

Set
\[
 F=B_0+p_l/\bar w,\quad H=A_{f-F},\quad
 \mathcal Q(H)=\int_J\int_\rho^1(|H_r|^2+|H_z|^2)\frac{\dd r}r\,\dd z.
\]
Extend \(H\) by successive odd reflections at the ends and let
\(S_h\) denote the symmetric interval average of length \(h=R^{\vartheta_1}\).
Write \(H_1=S_hH\) and \(P=p_l+H_1(\rho,\cdot)\).
The sine multipliers have modulus at most one, hence
\(\mathcal Q(H_1)\le\mathcal Q(H)\).
On the inner wall \(H(\rho,\cdot)=P_0-p_l+\epsilon_0\),
where \(\|\epsilon_0\|_2\le CR\eta\ell^C\) by
\eqref{eq:orders-one-laurent} and \eqref{eq:orders-harmonic}.
The end values of \(P_0-p_l\) are \(O(R\eta\ell^C)\).
With \(\Delta_h P_0(u)=(P_0(u+h/2)-P_0(u-h/2))/h\), we get
\begin{equation}\label{eq:orders-smooth}
 \begin{gathered}
 \|P-P_0\|_\infty\le C\eta\sqrt h,\quad
 \|P'\|_2\le C\eta,\qquad \|P'\|_\infty\le C\eta R^{-3},\\
 \int_{d_0<d'}|P'|^2\dd z\le C\eta^2(d'+h),\qquad
 \|P'-\Delta_hP_0\|_{2;d_0>h/2}\le CR\eta\ell^C/h .
 \end{gathered}
\end{equation}
For the symmetric average \(S_h\),
\[
 \|S_h\epsilon_0\|_\infty\le Ch^{-1/2}\|\epsilon_0\|_2,\qquad
 \|\partial_z S_h\epsilon_0\|_2\le 2h^{-1}\|\epsilon_0\|_2 .
\]
Subtract the affine interpolant of the endpoint values of \(P_0-p_l\) before odd reflection. Its separate contribution to the derivative norm is \(O(R\eta\ell^C/\sqrt h)\). For the zero-trace part, Jensen's inequality enlarges each end interval of length \(d'\) to one of length \(d'+h\). The end maximal bound and the \(1/2\)-H\"older bound for \(P_0\) give \eqref{eq:orders-smooth}. For the derivative supremum use \(2\|H(\rho,\cdot)\|_\infty/h\le C\eta R^{-1/2}\ell^C/h\). In particular \(P\) is fixed before the amplitude is chosen.

\medskip
\noindent\emph{The interior lower bound.}
Put \(\nu=\eta R^{\alpha_*}\) and
\[
 K_\nu(P)=\int_J|P'|^2
        \left(\log\frac{\rho}{\max(|P|,\nu)}-\frac12\right)\dd z .
\]
We claim
\begin{equation}\label{eq:orders-one-lower}
 \dir_V(D_\rho\times J)\ge
       4\pi |J|\,|c_0|^2+8\pi K_\nu(P)-C\eta^2 R^{\alpha_*}.
\end{equation}
Lift the graph by its target value and the connection by \(\dd\gamma\). Write
\[
 \sigma_0=-\widetilde{\mathcal F}_3/(8\pi),\quad
 j=-\widetilde{\mathcal F}_\perp/(8\pi),\qquad
 \partial_z\sigma_0+\Div_wj=0,\qquad
 (z,y)_\#\sigma_0=\dd z\,\dd\gamma .
\]
For mean-zero target factors the continuity equation follows by the pullback identity for mean-zero forms in Section~\ref{sec:prelim}. The constant factor uses closedness of the full flux. The marginal follows from the complete degree \(-1\). On the graph and the line separately, \(|\widetilde{\mathcal F}|\le\widetilde{\mm}\). Thus for any bounded horizontal field \(v\),
\begin{equation}\label{eq:orders-dual}
 4\pi(2\Re(\bar v\,\dd j)-|v|^2\dd\sigma_0)
             \le(1+|v|^2/2)\dd\widetilde{\dir},
 \qquad 8\pi\sigma_0^-\le\widetilde{\dir}.
\end{equation}
The first inequality follows by testing against \(-(v,1)\)
and using \(\sqrt{1+|v|^2}\le1+|v|^2/2\).

For \(0<a<1\) set
\[
 g_a(y)=\frac{{\bf1}_{|y|>a}}{\bar y},\qquad
 L_a(b)=\int_{\max(b,a^2)}^\infty\frac{\dd s}{s(1+s)^2},\qquad
 H_a=L_a(0).
\]
Then \(\int g_a\dd\gamma=0\), \(\int |g_a|^2\dd\gamma=H_a\), and
\[
 \dd\left(\frac{i}{2\pi}L_a(|y|^2)\dd y\right)=g_a\,\dd\gamma .
\]
Let \(\mathcal M_a(z)=\int\bar w g_a\,\dd\sigma_{0,z}\). The continuity equation gives \(\dd\mathcal M_a=\int g_a\overline{\dd j}\) after projection to height. The line term has zero mean, so \(\mathcal M_a\) is absolutely continuous. Radial smoothing is legitimate because all area minors vanish a.e. on \(\{|f|=a\}\), where the derivative has rank at most one. At infinity the primitive is smooth in the inverse chart.

For \(|f|<a\) on \(r\ge\rho\), the signed graph contribution has boundary term
\[
 -\frac{iH_a}{2\pi}\int_{\partial D_\rho}\bar w\,\dd f
 =\frac{iH_a}{2\pi}\int_{\partial D_\rho} f\,\dd\bar w
 =H_a A_f(\rho,z).
\]
Using \(\dd\bar w\wedge\dd f=i\mathcal D f\,\dd A\) in Stokes's formula gives
\begin{equation}\label{eq:orders-ma}
 \begin{split}
 \mathcal M_a(z)&=H_a A_f(\rho,z)
   -\frac1{2\pi}\int_{D_\rho}L_a(|f|^2)\mathcal Df\,\dd w,\\
 |\mathcal M_a(z)-H_a P_0(z)|&\le C H_a R\sqrt{d(z)} .
 \end{split}
\end{equation}
Here the integrand is interpreted via the sphere one-form at
the south pole. Use \((1+b)L_a(b)\le CH_a\) and
\(\partial_r A_f=r\fint\mathcal D f\,\dd\vartheta\) for the bound.

Let \(G=\{z:d(z)\le\eta^2 R^{-3/2}\}\). Its complement in \(J\)
has length \(O(R^{3/2})\). Let \(U\) consist of the centers
\(u\) with \(d_0(u)>h/2\) and \(u\pm h/2\in G\), discarding
the null set of undefined readings. Take the smallest value
\(a=a(u)\) on the geometric grid of ratio \(1+R^{\vartheta_0}\)
at least
\[
               (1+R^{\vartheta_0})\max(|P(u)|,\nu)/\rho .
\]
The grid may be taken with elements \((1+R^{\vartheta_0})^j\),
\(j\in\mathbb Z\). This fixes a common set of good traces
for the countably many readings. Throughout the window
\(|z-u|\le h/2\), at heights in \(G\), we have
\[
 |P_0(z)-P(u)|+CR(\eta+\sqrt{d(z)})\ell^C
      \le C\eta(\sqrt h+R^{\vartheta_1}\ell^C)=o(\nu R^{\vartheta_0}).
\]
Thus \eqref{eq:orders-one-laurent} guarantees \(|f|<a\) on
the entire exterior of \(D_\rho\) at these heights.

For \(u\in U\) use \(v_u=c_0+\overline{D_u}g_{a(u)}\),
\(D_u=\Delta_hP_0(u)\), on the window centered at \(u\).
Give the windows containing each height weight \(\dd u/h\) and assign the remaining weight to \(c_0\) in \eqref{eq:orders-dual}. This prescription includes the horizontal part of the connection even if its height projection is singular. Since \(h=R^{\vartheta_1}\),
\[
 |D_u|\le C\eta h^{-1/2},\qquad
 |v_u|\le C\eta+C\eta h^{-1/2}\rho/\nu\le CR^{7/8-\alpha_*}.
\]
By the target marginal and \(\int g_a\dd\gamma=0\), the full-plane penalty equals
\[
              L_*=|J||c_0|^2+\int_U H_{a(u)}|D_u|^2\dd u .
\]
The real linear pairing before multiplication by two is
\[
 \Re\big(\bar c_0(B(e_+)-B(e_-))\big)
       +\Re\int_U\overline{D_u}\Delta_h\mathcal M_{a(u)}(u)\dd u .
\]
In the difference quotient \(a(u)\) is held fixed. The first
term uses the full \(BV\) moment and therefore includes the
horizontal contribution. By \eqref{eq:orders-trueends} and
\eqref{eq:orders-ma} the displayed expression differs from \(L_*\)
by at most \(C\eta^2(R+\eta/R+\eta\sqrt\ell+R\ell/h)\).
For the last term use Cauchy--Schwarz in \(u\) and
\(\int d\le C\eta^2\).

We estimate the cost of restricting the pairing to the disk.
Removing the exterior penalty loses at most
\(C\eta^2R^{7/4-2\alpha_*}\) by the negative-part bound in
\eqref{eq:orders-dual}. The constant linear term loses
\(C\eta^3/R\), since the exterior mass is \(O(\eta^2/R^2)\).
For the variable part the exterior graph contributes only at
bad heights and the connection average vanishes. To estimate
those heights, take \(0\le\zeta\le1\), zero on \(D_{\rho/2}\),
one outside \(D_\rho\), with \(|\nabla\zeta|\le Cr/R^2\).
The continuity equation and transverse flux bound give
\[
 \left\|\int\zeta\,\dd\sigma_{0,z}\right\|_{BV(J)}
 \le\frac C{R^2}\left(\int r^2\dd\mm_V+
        \sqrt{\int r^2\dd\mm_V\int\dd\dir_V}\right)
 \le C\eta^2/R^2 .
\]
Write \(m_\zeta(z)=\int\zeta\,\dd\sigma_{0,z}\) and \(Z_{\rm bad}=\{r\ge\rho,\ z\in J\setminus G\}\). Since \(\mm_V=-\mathcal F_3+\dir_V\),
\[
 \begin{aligned}
 \mm_V(Z_{\rm bad})&\le8\pi\|m_\zeta\|_\infty |J\setminus G|+\int\dd\dir_V
   \le C\eta^2(1+R^{-1/2}),\\
 \sup|v_u-c_0|\,|\mathcal F_\perp|(Z_{\rm bad})
 &\le CR^{7/8-\alpha_*}\left(2\mm_V(Z_{\rm bad})\int\dd\dir_V\right)^{1/2}
 \le C\eta^2R^{5/8-\alpha_*}.
 \end{aligned}
\]
Keeping the entire \(\dir_V\) avoids any absolute continuity assumption on its height projection.

Finally, partial fractions give
\[
 H_a=\log(1+a^{-2})-(1+a^2)^{-1}
    =2\log\frac{\rho}{\max(|P|,\nu)}-1
                          +O(R^{\vartheta_0}+\eta^2/R^2).
\]
Replace \(D_u\) by \(P'\) using \eqref{eq:orders-smooth}.
The missing inner windows have length \(O(R^{3/2})\), where
we use \(\|D_u\|_\infty^2\le C\eta^2/h\). At the ends use
the end integral in \eqref{eq:orders-smooth}.
All errors after division by \(\eta^2\) are bounded by
\[
 C\big(R^{\vartheta_0}+\eta/R+\eta^2/R^2+
                    \ell^C(R/h+R^{3/2}/h+h)\big)=O(R^{\alpha_*}).
\]
Using twice the linear pairing minus the penalty proves
\eqref{eq:orders-one-lower}.

\medskip
\noindent\emph{The common annular term.}
On \(\rho<r<1,\ z\in J\) define
\begin{equation}\label{eq:orders-commonterm}
 \begin{split}
 \mathcal B={}&4\int (|\mathcal D F|^2+|F_z|^2)\dd w\dd z+
                                  8\pi\mathcal Q(H_1)\\
 &-8\Re\int_J\int_0^{2\pi}
     \overline{\mathcal D B_0(\rho e^{i\vartheta},z)}
                    (P-p_l)\,\dd\vartheta\,\dd z .
 \end{split}
\end{equation}
The original annular cost is at least
\(\mathcal B-C\eta^2 R^{\alpha_*}\). Indeed replacing the spherical
factor \((1+|f|^2)^{-2}\) by one costs \(O(\eta^4/R^3)\) by
the off-axis bound. Expand at \(F\). Since \(F\) is harmonic
on the annulus and \(f-F\) vanishes on the ends and lateral
boundary, the mixed term reduces to
\[
 -8\rho\Re\int_J\int_0^{2\pi}
      \overline{\mathcal D B_0}\, e^{-i\vartheta}(f-F)
                                         \,\dd\vartheta\,\dd z
\]
on the inner wall. By \eqref{eq:orders-one-laurent} and
\eqref{eq:orders-harmonic},
\[
 \big\|f-F-e^{i\vartheta}H(\rho,\cdot)/\rho\big\|_{L^2_{\vartheta,z}}
 \le C\eta\ell^C .
\]
Pair \(\epsilon_0-S_h\epsilon_0\) with the \(L^2_{\vartheta,z}\)
bound on \(\nabla B_0\), and \((1-S_h)(P_0-p_l)\) with its
\(L^1_zL^2_\vartheta\) bound. Replacing \(H\) by \(H_1\) on the wall
thus costs \(C\eta^2(\sqrt R+\sqrt h)\ell^C\).
By orthogonality and \(\mathcal D(e^{i\vartheta}H/r)=H_r/r\),
\[
 8\pi\mathcal Q(H_1)\le 8\pi\mathcal Q(H)
 \le 4\int\big(|\mathcal D(f-F)|^2+|\partial_z(f-F)|^2\big)
 \le C\eta^2\ell^C .
\]

\medskip
\noindent\emph{Comparison on the same cylinder.}
Let \(\psi=1\) on \([-1,1]\) and extend it linearly to zero at
the ends of \(J\). Put
\[
 q(z)=P(z)+t\psi(z)e^{i\beta},\qquad
 \eta\ell^{-M}\le t\le\eta,\quad 0\le\beta<2\pi .
\]
For smooth radial cutoffs \(\chi_b,\lambda\), take
\[
 {\bf1}_{D_{R/4}}\le\chi_b\le{\bf1}_{D_{R/2}},\quad
 |\chi_b'|\le C/R,\qquad
 {\bf1}_{D_{1/4}}\le\lambda\le{\bf1}_{D_{1/2}} .
\]
Before compression the trial coordinate is
\begin{equation}\label{eq:orders-trial}
 f_*=
 \begin{cases}
 B_0+q/(\bar w-\chi_b\bar b_l), & r<\rho,\\
 F+(H_1+t e^{i\beta}\psi\lambda)/\bar w, & \rho\le r\le1 .
 \end{cases}
\end{equation}
At \(r=\rho\) the two coordinates agree, so their tangential
pullbacks of \(\omega\) coincide. The trial coordinate has trace \(f\)
on the lateral wall before compression. The image of \(-P/\psi\) on
\(J^\circ\) is a countable union of rectifiable curves. Polar integration gives
\[
 \LL^2\big((-P/\psi)(J^\circ)\big)=0
 \quad\Longrightarrow\quad
 q(z)\ne0\ \text{on }J^\circ\ \text{for a.e. }t\text{ and a.e. }\beta.
\]
On the annulus the spherical factor is at most one.
Since \(\fint_0^{2\pi}e^{i\beta}\,\dd\beta=0\), integration in
\(\beta\) cancels the linear term. The resulting bound and the
one-dimensional Poincar\'e estimate are
\[
 \mathcal B+8\pi t^2\mathcal Q(\psi\lambda)
       \le\mathcal B+Ct^2\ell,\qquad
 \int |H_1|^2\,\frac{\dd r\,\dd z}r\le C\mathcal Q(H_1).
\]
Here \(H_1\) has zero end values. The off-axis bound on \(H\)
keeps the outer coordinate in a small cap.

In \(D_\rho\) first take \(B_0=0,\ \chi_b=1\) and enlarge to the disk centered at \(b_l\) of radius \(a_*=\rho+C\eta\). The transverse defect vanishes. In \(w-b_l=r e^{i\vartheta}\), differentiation at fixed \(w\) gives
\[
 \partial_z\frac{q}{\bar w-\bar b_l}
 =q\,\overline{b_l'}\,\frac{e^{2i\vartheta}}{r^2}
   +q'\frac{e^{i\vartheta}}r .
\]
The spherical weight is radial, so the mixed integral vanishes. The coefficient of \(|b_l'|^2\) is at most \(4\pi\), while that of \(|q'|^2\) is
\begin{equation}\label{eq:orders-constant}
 8\pi\int_0^{a_*}\frac{r^3\,\dd r}{(r^2+|q|^2)^2}
 =4\pi H_{|q|/a_*}.
\end{equation}
Here \(H_a=\log(1+a^{-2})-(1+a^2)^{-1}\) is the penalty
kernel in the lower bound. For \(a_*=\rho+C\eta\),
\[
  4\pi H_{|q|/a_*}
   =8\pi\left(\log\frac{\rho}{|q|}-\frac12\right)+O(\eta/R).
\]
Thus the finite terms in the lower and upper radial integrals
have the same coefficient. The circular mean formula gives
\[
 \frac{1}{2\pi}\int_0^{2\pi}
     \log|P(z)+t\psi(z)e^{i\beta}|\,\dd\beta
   =\log\max\{|P(z)|,t\psi(z)\}\qquad (z\in J^\circ).
\]
Using \(|q'|^2\le 2|P'|^2+2t^2|\psi'|^2\), we obtain
\[
 \begin{aligned}
 \fint_0^{2\pi} K_0(q)\,\dd\beta
 &\le 2\int_J (|P'|^2+t^2|\psi'|^2)\log\frac{\rho}{t\psi}\,\dd z\\
 &\le C_M\eta^2\ell+
       C\eta^2 R^{-6}\int_0^{R^8}|\log\tau|\,\dd\tau
 \le C_M\eta^2\ell .
 \end{aligned}
\]
Indeed \(\log(\rho/(t\psi))\le C_M\ell\) for \(d_0\ge R^8\), and
\(\|P'\|_\infty\le C\eta R^{-3}\) on the end intervals.
In particular \(K_0(q)<\infty\) for a.e. \(\beta\).

On \(r\ge R/4\), put
\[
 R_\chi=\frac q{\bar w-\chi_b\bar b_l}-\frac q{\bar w-\bar b_l}.
\]
Since \(|b_l|+|q|\le C\eta\) and \(\|q'\|_2\le C\eta\),
\[
 \|R_\chi\|_\infty+\|\nabla_wR_\chi\|_2
       \le C\eta^2/R^2,\qquad
 \|\partial_zR_\chi\|_2\le C\eta^2/R .
\]
Restore \(B_0\) by \eqref{eq:orders-mobius} and
\eqref{eq:orders-harmonic}. Cauchy--Schwarz in \((w,z,\beta)\)
bounds the angular average of the interior cost by
\[
 4\pi|J||c_0|^2+8\pi\fint_0^{2\pi}K_0(q)\,\dd\beta
       +C_M\eta^2R^{\alpha_*}.
\]
\medskip
\noindent\emph{The full end traces.}
The reciprocal chart at the pole and exhaustion in height give an \(H^1\) map. When \(p_e=0\), the untranslated graph tends to a constant a.e., whereas
\[
 \frac{|q|^2\,\dd A(w)}{\pi(|w-b_l|^2+|q|^2)^2}
 \rightharpoonup\delta_{b_e}\qquad(z\to e).
\]
The change \(w=b_l+|q|\xi\) gives \(\dd\gamma(\xi)\).
The doubled upward flux on the end disk therefore contains
\(-8\pi\delta_{b_e}\).
Extend the end traces of \(B_0\) and the map constantly along
normals. The exact area correction for \(\Lambda_{B_0}\) affects
only the ordinary area on the face. The atom agrees with the
downward unit in the end data, including when it first forms at the
terminal time. For \(p_e\ne0\) the rational traces agree directly.

At an end the desired static coordinate on the disk is
\(B_0(w,e)+p_e/(\bar w-\chi_b\bar b_e)\), with the stated
marker convention. It equals the original coordinate on
\(r\ge R\). Join the original end by the flow of thickness
\(A_{\rm end}R\) and then a layer of thickness \(R\) removing the
remaining translation. More precisely the cut terminal map
is \(\Lambda_{l_e}\) of the static map. Take \(l_e=b_\infty\)
on \(D_{R/4}\) and the difference of small coordinates outside.
It vanishes for \(r\ge 2A_{\rm end}R\) and
\[
        \|\nabla l_e\|_2+R^{-1}\|l_e\|_2+\|l_e\|_\infty
                                                \le C\eta\ell^C.
\]
Indeed on the outer band subtract \(p_e/\bar w\) on both sides
and use \eqref{eq:orders-one-laurent}, the \(O(R\eta)\)
coefficient error in \eqref{eq:orders-trueends} and the
\(O(\eta^2/R^2)\) error from centering. The flow overlap
is estimated as for \eqref{eq:orders-lift}. Remove \(l_e\)
linearly across the second layer and keep the unit vertical
if present. The total cost in the layers is \(O(R\eta^2\ell^C)\).

Let \(J_0\) be the compressed open height interval. Extend the inverse
height \(\zeta\) constantly across the end layers. In the cap \(3/4<r<1\) restore
the wall trace by adding
\[
 a(w,z)=\chi_{\rm wall}(r)\big(f(w,z)-f(w,\zeta(z))\big),
 \qquad\chi_{\rm wall}=1\ \text{near }r=1 ,
\]
with a smooth cutoff supported away from \(r=3/4\). The corrected
coordinate equals \(f(w,z)\) at the wall. In this cap the pullback
area form is the exterior derivative of the pullback of a smooth
primitive. The equality of the tangential traces thus gives equality
of the normal fluxes there. The off-axis second derivative bound gives
\[
 \|a\|_{C^1(D_1\times J_0)}\le CR\eta,\quad
 \|a\|_{C^1(D_1\times(J^\circ\setminus\overline{J_0}))}\le C\eta,\quad
 \|\nabla a\|_2\le C\sqrt R\,\eta .
\]
Including the affine length change, the energy error is
\(O_M(\eta^2\sqrt R\,\ell^C)\).

To rotate back use the expansion in the proof of
Lemma~\ref{lem:orders-comparison}. The averaged oriented cost,
squared map difference from \(N\) and transverse moment are
\(O_M(\eta^2\ell^C)\). For the annulus use the bound on
\(\mathcal Q(H_1)\), for the layers use \eqref{eq:flow-m} and
\eqref{eq:flows}, and for the kernel integrate its density to
bound the slice map difference squared and weighted transverse
energy by
\[
 C\big(|b_l|^2+|q|^2(1+\log^+(\rho/|q|))\big)
\]
before the cutoff corrections. Testing the full flux with \(z\)
bounds the angular average of the total mass by a constant.
By \eqref{eq:orders-one-bound} the axial defect and tension
terms now cost \(O_M(\eta^{2+\omega}\ell^C)\), as do the
remaining frame terms. Minimality and cancellation of the
common quantity \(\mathcal B+4\pi|J||c_0|^2\) give
\begin{equation}\label{eq:orders-one-upper}
 K_\nu(P)\le \fint_0^{2\pi} K_0(P+t e^{i\beta}\psi)\,\dd\beta
                        +C_Mt^2\ell+C_M\eta^2R^{\alpha_*}.
\end{equation}

\medskip
\noindent\emph{Phase integration.}
Set \(x=|P|,\ s=t\psi,\ a=\min(x,s)/\max(x,s)\) on \(J^\circ\).
For \(a<1\),
\[
 \log|x+se^{i\beta}|=\log\max(x,s)
       +\sum_{n\ge1}\frac{(-1)^{n+1}}n a^n\cos(n\beta).
\]
The identity extends to \(a=1\) in \(L^2(0,2\pi)\) by Parseval.
Thus
\[
 \fint_0^{2\pi} e^{-i\beta}\log|x+se^{i\beta}|\,\dd\beta
    =\frac a2 .
\]
Shift the angle by \(\arg P\) where \(P\ne0\). Since
\(P'=x'=0\) a.e. on \(\{P=0\}\), the mixed term is
\[
 \begin{aligned}
 -2s'\fint_0^{2\pi}\Re(P'e^{-i\beta})\log|q|\,\dd\beta
 &=-s'x'a=-\frac{ss'xx'}{\max(x,s)^2}\\
 &=-ss'\partial_z G(x/s)
       -(s')^2\frac{(x/s)^2}{\max(1,x/s)^2},
 \end{aligned}
\]
where \(G(v)=v^2/2\) for \(0\le v\le1\) and
\(G(v)=1/2+\log v\) for \(v\ge1\). On either linear ramp \(I\),
\(sG(x/s)\to0\) at the outer endpoint and the inner boundary term
is nonpositive. Hence
\[
 -\int_I ss'\partial_zG(x/s)\,\dd z
 \le\int_I (s')^2G(x/s)\,\dd z\le C_Mt^2\ell .
\]
The pure \((s')^2\) term is bounded by
\(\int_I(s')^2\log(\rho/s)\,\dd z\le C_Mt^2\ell\).
Since \(\eta^2R^{\alpha_*}=o_M(t^2)\), \eqref{eq:orders-one-upper} yields
\[
 \int_J |P'|^2\log\frac{\max(|P|,t\psi)}{\max(|P|,\nu)}
                                      \,\dd z\le C_Mt^2\ell .
\]
The negative part is supported in \(d_0<C\nu/t\). Split at \(R^8\), using first \(\|P'\|_\infty\) and then the endpoint estimate in \eqref{eq:orders-smooth}. Uniformly for fixed \(M\),
\[
 \int_J|P'|^2\log^+\frac{\nu}{t\psi}\,\dd z
 \le C_M\eta^2\ell(R^2+\nu/t+h)=o_M(t^2),\qquad
 \nu/t\le R^{\alpha_*}\ell^M.
\]
On \([-1,1]\cap\{|P|\le t/3\}\) the logarithm in the preceding comparison is at least \(\log3\) for large \(i\). This proves \eqref{eq:orders-phase}.

For \(t<\eta\) choose admissible \(t_j\downarrow t\). Since \(P\)
is independent of \(t\),
\[
 \int_{[-1,1]\cap\{|P|\le t/3\}}|P'|^2\,\dd z
 \le \liminf_{j\to\infty} C_M t_j^2\ell=C_M t^2\ell .
\]
At \(t=\eta\) use \(\|P'\|_2\le C\eta\). Thus the integral bound
holds throughout the stated interval.
\end{proof}

\subsection{Exclusion of a simple pole and completion of the induction}
\label{sec:orders-finish}

For \(m=1\) and \(c\ne0\), compare the normalized residue on
the short interval \(|z|<T\) with the profile of the retained mode.
Write \(P^{\rm av}\) for the function in Lemma~\ref{lem:orders-phase}
and \(P_0^W,P_0^V\) for the annular readings in the two frames.
Fix \(1<\tau_*<1/(2\vartheta_+)\) and set
\[
             T=L_i^{-\tau_*},\qquad R=\eta_i^\sigma .
\]
Use the small coordinate \(f\) of \(W_i\) on \(R^2<r<2R,\ |z|<T\).
The cubic error in replacing \(f\) by \((W_i-N)^\perp/2\)
has \(L^2\) norm \(o(\delta_i L_i^{-A})\) for every fixed \(A\)
by \eqref{eq:orders-away}. The choice of \(\sigma\) ensures
\(R^2>\delta_i^{1/10}\) and \(2R<T\) for large \(i\).
From \(\partial_r A_f=r\fint\mathcal D f\,\dd\vartheta\)
and \eqref{eq:orders-window}, for \(R^2<r<R\),
\[
 \|A_f(r,\cdot)-P_0^W\|_{2;(-T,T)}
                   \le CR\delta_i T^{p+1/2-b}.
\]
First-mode projection in the squared map term also gives
\[
 \int_{R^2}^R\|A_f(r,\cdot)-\delta_i c_i z^k\|_{2;(-T,T)}^2\,
           \frac{\dd r}r
 \le C\delta_i^2 T^{2p+3-2b}+o(\delta_i^2 L_i^{-A}).
\]
The two frames give
\(\|P_0^V-P_0^W\|_\infty\le CR\eta_i\).
Average in logarithmic radius, using
\(\log(1/R)\asymp L_i\) and \eqref{eq:orders-phase}. It follows that
\begin{equation}\label{eq:orders-nonconstant}
 \left\|\frac{P^{\rm av}(T\,\cdot)}{\delta_i T^k}
                  -c_i(\,\cdot\,)^k\right\|_{2;(-1,1)}
      \le CL_i^{-1/2}T^{-b}+o(1)\longrightarrow0 ,
\end{equation}
since \(\tau_* b\le\tau_*\vartheta_+<1/2\).

Put \(d_i^*=\delta_i T^k\). Fix \(A_0>6(1+|c|)\) and \(M>1+\tau_*k\).
By the definitions of \(\eta_i\) and \(\ell\),
\[
 \ell\asymp L_i,\qquad
 \frac{\eta_i\ell^{-M}}{d_i^*}\le C L_i^{1+\tau_*k-M}\to0,\qquad
 \frac{d_i^*}{\eta_i}\to0,\qquad T\ell\to0 .
\]
Thus \(t_i=A_0d_i^*\in[\eta_i\ell^{-M},\eta_i]\) for large \(i\).
Use the integral inequality of \eqref{eq:orders-phase} at \(t_i\).
By \eqref{eq:orders-nonconstant}, the truncated normalized
residue has a nonconstant limit,
\[
 g_i(v)=\min\left(\frac{|P^{\rm av}(Tv)|}{d_i^*},
                           \frac{t_i}{3d_i^*}\right)
                 \longrightarrow |c||v|^k\quad\text{in }L^2(-1,1).
\]
Indeed truncation is Lipschitz and \(A_0/3>|c|\). The chain rule gives
\[
           \int_{-1}^1|g_i'|^2\dd v\le C_{M,A_0}T\ell\to0 .
\]
Poincar\'e's inequality makes the limit constant, a contradiction.
This excludes the last type of record.

\begin{proof}[Proof of Proposition~\ref{prop:all-orders}]
\emph{Fixing the axis at order zero.}
The three comparisons give \(d_0(s)=O(s^{\vartheta_0})\).
Section~\ref{sec:neighbor} controls ratios in \([1/2,1]\), so the
axes and target constants converge with error
\[
 C\sum_{j\ge0}(2^{-j}s)^{\vartheta_0}=O(s^{\vartheta_0}).
\]
Change axes on a doubled cylinder. By the mass bound the error
is \(O(s^{\vartheta_0})\). For the restored field use
\(\delta_s\le Cs^{\vartheta_0}\) and the monotonicity of
\(x\sqrt{\log(1/x)}\) near zero to bound its cost by
\[
 C\delta_s\sqrt{\log(1/\delta_s)}
 \le Cs^{\vartheta_0}\sqrt{1+|\log s|}=O(s^{\vartheta_0/2}).
\]
Thus in fixed coordinates
\begin{equation}\label{eq:orders-start}
                         \Ecal(u;s)=O(s^{\vartheta_0/2}).
\end{equation}

\emph{The decay bound before projection.}
Suppose the first two conditions in \eqref{eq:background}
hold and \(\Ecal(O_H^{-1}u;s)=O(s^\beta)\) with
\(p-1<\beta<p-\vartheta_1\). Write \(v=O_H^{-1}u\) and
\(A(s)=Z(v,0;s)\). By \eqref{eq:oriented} and \eqref{eq:zz},
\[
  A(s)^2\le\Ecal(v;s)^2
   = A(s)^2 +s^{-3}\int_{C_s}r^2|v_z|^2\,\dd x
   \le 2A(s)^2.
\]
If the bound with exponent \(p-\vartheta_1\) fails, use the supremum
argument of \eqref{eq:orders-record} on \(A(s)\) with denominator
\(s^\beta\max(s,h)^{p-\vartheta_1-\beta}\). We obtain
\[
 \delta_i=A(s_i),\qquad
 \frac{\delta_i}{s_i^{p-\vartheta_1}}\to\infty,\qquad
 A(ts_i)\le2\delta_i\max(t^\beta,t^{p-\vartheta_1})
                 \quad(0<ts_i\le s_0).
\]
Take \(W_i=v(s_i\,\cdot)\) and rescale the connection by the
same factor. Then \(Z(W_i,0;t)=A(ts_i)\) exactly. For
\(h_i=H(s_i\,\cdot)\) the tension in \(C^1\) and the axial
defect in \(C^0\) are \(O_t(s_i^{p+1})\). The scaled rotation
derivatives are \(O_t(s_i)\). Since
\[
 L_i\le(p-\vartheta_1)\log(1/s_i),\qquad
 s_i^{p+1}/\delta_i=O(s_i^{1+\vartheta_1}),
\]
these estimates give \eqref{eq:frame-axis} with \(P_i=0\).
With \(E_i=0\), the distributional argument of
Lemma~\ref{lem:orders-away} gives an entire harmonic limit \(U\)
of \((W_i-N)/\delta_i\) before any projection at order \(p\).
For each \(t>0\),
\[
 t^{-3/2}\|U\|_{2;B_t}
    \le 2\max(t^\beta,t^{p-\vartheta_1}).
\]
Interior estimates give
\[
 |\partial^\alpha U(0)|\le C_\alpha
 \begin{cases}
 t^{\beta-|\alpha|}\to0 & (t\downarrow0,\ |\alpha|\le p-1),\\
 t^{p-\vartheta_1-|\alpha|}\to0 & (t\to\infty,\ |\alpha|\ge p).
 \end{cases}
\]
Hence \(U=0\). The difference equation gives \(C^1_{\rm loc}\)
convergence off the axis. Section~\ref{sec:orders-zero} with zero
field and exponent \(\beta>0\) contradicts \(Z(W_i,0;1)=\delta_i\).
This proves the last bound in \eqref{eq:background} before projection
at order \(p\). For \(p=1\) use \(H=N,\ \beta=\vartheta_0/2\) from
\eqref{eq:orders-start}.

\emph{Completion of the positive-order step.}
Apply \eqref{eq:coefficient-choice} at order \(p\ge1\).
A failure of \eqref{eq:orders-target} would give
\eqref{eq:orders-record}. For \(c=0\) this contradicts
Section~\ref{sec:orders-zero}, for \(c\ne0,\ m\ge2\) it
contradicts Section~\ref{sec:orders-high}, and for \(c\ne0,\ m=1\)
it contradicts \eqref{eq:orders-nonconstant} and the last
derivative estimate. Thus \(d_p(s)=O_p(s^{p+\vartheta_1})\).
For \(1/2\le t\le1\), \eqref{eq:orders-neighbor} gives
\[
 \|(ts)^{-p}Q_{ts}-s^{-p}Q_s\|\le C_p s^{\vartheta_1}.
\]
Summing yields \(Q_s=s^pQ_*+O_p(s^{p+\vartheta_1})\). Moreover
\[
 |d(Q_s)|\le2k(k-1)\delta_s\log(1/\delta_s)
             \le C_ps^{p+\vartheta_1}(1+|\log s|),
\]
so \(d(Q_*)=0\). Add back the field and use the homogeneous
polynomial \(Q_*\) in the original coordinates. We obtain
\begin{equation}\label{eq:orders-inductive}
 \Ecal((O_H\mathcal R(Q_*))^{-1}u;s)
 \le C_p s^{p+\vartheta_1}\sqrt{1+|\log s|}=O_p(s^{p+\vartheta_1/2}).
\end{equation}

Put \(\widehat H=O_H\mathcal R(Q_*)N\). Since
\(\widehat H-H=Q_*+O(|x|^{p+1})\), its leading linear changes
in tension and axial defect are \(\Delta Q_*=0\) and
\(d(Q_*)z^{p-1}=0\). For the next step cancel the homogeneous
term of degree \(p-1\) in the tension and the term of degree
\(p\) in the axial defect. Both leading
terms are horizontal by orthogonality to the background and
vanishing of the lower terms. Write the negative of the first
as a sum of \(|x|^{2j}Y_d\) with \(Y_d\) homogeneous harmonic.
Use
\[
 \Delta(|x|^{2j+2}Y_d)=(2j+2)(2d+2j+3)|x|^{2j}Y_d
\]
to obtain a horizontal polynomial of degree \(p+1\).
If the remaining axial term is \(v z^p\), add the harmonic
correction \(-v\,\operatorname{Im}(z+i x_1)^{p+1}/(p+1)\).
Projection onto the background tangent plane and normalization
preserve the correction of degree \(p+1\) and the jet through
degree \(p\). Their cost in scaled \(C^1\) is \(O_p(s^{p+1})\).
For the change of section, let \(A\) denote the relative
rotation fixing \(N\). The additional derivative acting on a
rotated map \(V\) is \((\partial_j A)(V-N)\), since \(AN=N\).
Thus \eqref{eq:orders-inductive} provides the entry bound
\(\beta=p+\vartheta_1/2\) for the step at \(p+1\).

All steps use the same map, center and domain coordinates after
order zero. A zero infimum at any step already gives a regular
neighborhood. Otherwise the stabilized coefficients give a
formal series \(T=\sum H_j\) satisfying \eqref{eq:formal}.
For a fixed \(n\), first obtain \eqref{eq:orders-inductive}
at \(p=n+1\). Its exponent is greater than \(n+1\).
Then truncate the background back to \(h_n=T_n/|T_n|\).
The two backgrounds share the \(n\)-jet, so their frames in the
same smooth section differ by \(O_n(s^{n+1})\) in scaled \(C^1\).
Using \(r\le s\) and the linear mass bound in \eqref{eq:excess}
gives
\begin{equation}\label{eq:orders-complete}
                 \Ecal(O_n^{-1}u;s)=O_{a,n}(s^{n+1}).
\end{equation}
This includes the tilt and the position moment of the connection.
It also gives \(\|u(a+s\,\cdot)-T_n(s\,\cdot)\|_{2;B_1}
\le C_{a,n}s^{n+1}\) in the chosen coordinates, by the formal
unit length identity. At a regular point the same map estimate
follows from Taylor's theorem. By the minimizing property of
the projection onto polynomials of degree at most \(n\),
\[
 D_n(a,s)\le
 \|u(a+s\,\cdot)-T_n(s\,\cdot)\|_{2;B_1}\le C_{a,n}s^{n+1}
                          \qquad (0<s<s_{a,n}).
\]
Thus \eqref{eq:all-orders} holds, and \(s^{-n-\vartheta_1}D_n(a,s)=O_{a,n}(s^{1-\vartheta_1})\) for each fixed \(n\).
\end{proof}

\begin{proof}[Proof of Theorem~\ref{thm:all-data}]
Let \(\deg g=0\) and \(g\in C^\infty(\partial B;\ssph)\).
Choose a minimizing pair \((u,J)\) by \eqref{eq:relaxation} and
Proposition~\ref{prop:pair}. For each \(a\in\Sigma\),
Proposition~\ref{prop:all-orders} gives either regularity or
\eqref{eq:formal} and \eqref{eq:orders-complete}. In the latter case
Proposition~\ref{prop:common} gives \(r_*(a)=\vartheta_*a_*(a)>0\)
and, in the coordinates at \(a\),
\[
 u(a+x)=\sum_{j\ge0}H_j(x)
        \quad\text{for almost every }x\in B_{r_*}(0).
\]
This series gives an analytic representative at \(a\).
Lemma~\ref{lem:epsilon} gives a smooth representative on
\(B\setminus\Sigma\), and Theorem~\ref{thm:structure} does so
up to the boundary. The representatives agree on overlaps,
yielding \(u\in C^\infty(\overline B;\ssph)\cap\Ccal_g\). Thus
\[
              m(g)\le E(u)\le E(u)+8\pi\Mmass(J)=m(g).
\]
Hence \(J=0\) and \(E(u)=m(g)\). Section~\ref{sec:prelim} gives \eqref{eq:first} and therefore \eqref{eq:main-D}. These conclusions answer Open Problems 4.2 and 4.1 of Brezis~\cite{Brezis}, respectively.
\end{proof}

\section{Smooth attainment near holomorphic traces}\label{sec:attainment}

\subsection{The vertical calibration}

For \((v,J)\) of trace \(g\), testing \eqref{eq:full-trace} with \(z\)
gives
\begin{equation}\label{eq:vertical-calibration}
 E(v)+8\pi\Mmass(J)-2\int_{\partial B}z\,g^*\omega
 =\int_B\big(|v_z|^2+|\partial_1v+v\times\partial_2v|^2\big)\dd x
                  +8\pi(\Mmass(J)-J(e_3)).
\end{equation}
Indeed \( |v_1+v\times v_2|^2=|v_1|^2+|v_2|^2-2D_3(v)\).
Stokes's theorem and the first-order equation for \(U(w,z)=H(w)\) give
\[
 L_g(U)=0,\qquad E(U)=2\int_{\partial B}z\,g^*\omega .
\]
For any \(v\in H^1_g\), the test \(x\mapsto z\) is admissible in
\eqref{eq:relaxation}. It gives
\[
 R_g(v)-E(U)\ge E(v)-2\int_B D_3(v)\dd x
  =\int_B\big(|v_z|^2+|v_1+v\times v_2|^2\big)\dd x
  \ge \|v_z\|_2^2 .
\]

For a smooth harmonic map \(W\) and sphere-valued \(W+e\) with
\(e\in H^1_0(B;\RR^3)\),
\begin{equation}\label{eq:quadratic-energy}
 E(W+e)-E(W)=\norm{\nabla e}_2^2
                         -\int_B|\nabla W|^2|e|^2\,\dd x .
\end{equation}
In fact \(2\int_B\nabla W:\nabla e=2\int_B|\nabla W|^2 W\cdot e\)
and \(2W\cdot e=-|e|^2\). Take \(W=U,\ e=v-U\). The Dirichlet
inequality on each vertical chord gives
\[
 \|e\|_2^2\le\frac4{\pi^2}\|v_z\|_2^2
       \le\frac4{\pi^2}\big(R_g(v)-E(U)\big).
\]
Substitution in \eqref{eq:quadratic-energy} yields
\begin{equation}\label{eq:base-coercivity}
 R_g(v)-E(U)\ge
   \frac{\norm{\nabla(v-U)}_2^2+8\pi L_g(v)}
        {1+(4/\pi^2)\norm{\nabla U}_\infty^2}.
\end{equation}
For a smooth zero-trace tangent vector field \(X\) along \(U\), apply
\eqref{eq:base-coercivity} to \((U+tX)/|U+tX|\) and take the
second-order limit. The Dirichlet Jacobi form
\[
 Q_U(X)=\int_B\big(|\nabla X|^2-|\nabla U|^2|X|^2\big)\dd x
\]
is coercive in \(H^1_0\) on tangent fields, by density.

\subsection{A harmonic extension for uniformly perturbed traces}

Write \(d(x)=1-|x|\). We first explain the weighted bound
\begin{equation}\label{eq:weighted-harmonic}
 \norm{U_f-U}_\infty+\norm{d\,\nabla(U_f-U)}_\infty
                 \le C_U\norm{f-g}_\infty .
\end{equation}
The constant can be chosen without control of derivatives of \(f\).

\begin{lemma}\label{lem:small-cap}
If \(k\in C^\infty(\partial B;\ssph)\) and
\(\|k-e_3\|_\infty\le\epsilon\) for sufficiently small \(\epsilon\),
then \(k\) has a harmonic extension \(H_0\in C^\infty(\overline B;\ssph)\)
with
\[
      \|H_0-e_3\|_\infty+\|d\,\nabla H_0\|_\infty\le C\epsilon .
\]
\end{lemma}

\begin{proof}
Hildebrandt, Kaul and Widman~\cite{HildebrandtKaulWidman} give a
smooth extension \(H_0\) into the closed geodesic cap of radius
\(2\arcsin(\epsilon/2)\) about \(e_3\). In particular
\(\|H_0-e_3\|_\infty\le\epsilon\).
Rescale \(B_{d(x)/2}(x)\) to the unit ball and apply
Jost's gradient estimate~\cite{JostHarmonic} to obtain
\(d(x)|\nabla H_0(x)|\le C\epsilon\). The enclosing regular target
ball can be fixed independently of \(\epsilon\).
\end{proof}

Choose a smooth frame \(O\) with \(Oe_3=U\). Such a frame is obtained
by parallel transport along \(s\mapsto U(sx)\), \(0\le s\le1\).
Apply Lemma~\ref{lem:small-cap} to \(k=(O^{-1}f)|_{\partial B}\).
Write
\[
 Y(q)=(q_1,q_2,\sqrt{1-|q|^2}),\qquad
 H_0=Y(h),\qquad U_f=O\,Y(h+\zeta).
\]
Thus \(\zeta\) has zero trace. In the frame let \(C_i=O^{-1}\partial_iO\)
and \(D_0=O^{-1}\Delta O\), and let \(\Pi\) project to the first two
coordinates. The equation for \(q=h+\zeta\) is
\begin{equation}\label{eq:frame-pde}
 \begin{split}
 -\Delta q &=N(q,\nabla q)+G(x,q,\nabla q),\\
 N(q,p)&=q\sum_i|Y'(q)p_i|^2,\\
 G(x,q,p)&=
     q\sum_i\left(2Y'(q)p_i\cdot C_iY(q)+|C_iY(q)|^2\right)
       +\Pi\left(2\sum_i C_iY'(q)p_i+D_0Y(q)\right).
 \end{split}
\end{equation}
The first two components determine the equation because the tension
is tangent and \(Y_3>0\). We have \(-\Delta h=N(h,\nabla h)\) and
\(G(x,0,0)=0\).

Fix \(3<p_0<6\) and \(1-1/(2p_0)<\beta<1\).
The zero-trace and right-hand-side norms are
\[
 \norm{\zeta}_{X_\beta}
      =\sup_B d^{-\beta}|\zeta|+\sup_B d^{1-\beta}|\nabla\zeta|,
 \qquad
 \norm{F}_{Y_\beta}=\sup_B d^{2-\beta}|F|.
\]
Use \(C^1_{\rm loc}\) and \(C^0_{\rm loc}\) functions of finite norm,
respectively. Since \(2\beta-2>-1\), \(X_\beta\subset H^1_0(B)\).
For \(G_0=(-\Delta_D)^{-1}\), comparison and interior gradient
estimates on \(B_{d(x)/2}(x)\) give
\[
 -\Delta(1-|x|^2)^\beta\ge c_\beta d^{\beta-2},\qquad
 |G_0F|+d|\nabla G_0F|\le C_\beta d^\beta\|F\|_{Y_\beta}.
\]
Apply these bounds first to truncated data, then pass to the limit
by local elliptic compactness.

In this frame the Jacobi operator is \(\mathcal J=-\Delta-B_1\), where
\[
 B_1\zeta=D_{(q,p)}G(x,0,0)[\zeta,\nabla\zeta].
\]
The linearization of \(N\) at the origin vanishes, and
\(\langle\mathcal J\zeta,\zeta\rangle=Q_U(O(\zeta_1,\zeta_2,0))\).
For \(F\in Y_\beta\) put \(a=G_0 F\). Since
\(d^{\beta-1}\in L^{p_0}(B)\), the bound on \(a\) gives
\(\|B_1a\|_{L^{p_0}}\le C_U\|F\|_{Y_\beta}\).
Coercivity gives the zero-trace solution \(b\) of
\(\mathcal J b=B_1a\). Apply the Dirichlet \(W^{2,p}\) estimate
of~\cite{AgmonDouglisNirenberg} componentwise to
\(-\Delta b=B_1b+B_1a\), first with \(p=2\) and then with
\(p=p_0<6\). The first step gives \(\nabla b\in L^6\).
Hence \(b\in W^{2,p_0}\subset C^1(\overline B)\) and
\[
 \mathcal J(a+b)=F,\qquad
 \|a+b\|_{X_\beta}
   \le C\big(\|a\|_{X_\beta}+\|b\|_{W^{2,p_0}}\big)
   \le C_U\|F\|_{Y_\beta}.
\]
Coercivity on \(H^1_0\) gives uniqueness in \(X_\beta\).

Set \(\epsilon=\|f-g\|_\infty\), and abbreviate
\(N(q)=N(q,\nabla q)\), \(G(q)=G(x,q,\nabla q)\). Subtract the
equation for \(h\) from \eqref{eq:frame-pde} to obtain
\[
  \mathcal J\zeta=\mathcal N_h(\zeta)
     :=N(h+\zeta)-N(h)+G(h+\zeta)-B_1\zeta .
\]
For \(\|\zeta\|_{X_\beta}\le r\), \(q=h+\zeta\), we have
\[
 \begin{aligned}
 |q|+d|\nabla q|&\le C(\epsilon+r),\\
 d^{2-\beta}|D\mathcal N_h(\zeta)[\xi]|
 &\le C_U(\epsilon+r)
          (d^{-\beta}|\xi|+d^{1-\beta}|\nabla\xi|),\\
 |\mathcal N_h(0)|&\le C_U\epsilon(1+d^{-1}).
 \end{aligned}
\]
The derivative bound follows by differentiating the quadratic term
in \(N\) and the affine dependence on \(\nabla q\) in \(G\).
Thus \(\mathcal J^{-1}\mathcal N_h\) is a contraction on the
closed ball \(r=C_U'\epsilon\) for \(C_U'\) large and \(\epsilon\)
small. This proves the uniform estimate \eqref{eq:weighted-harmonic}.
For fixed smooth \(f\), \(h\) is smooth and
\(-\Delta\zeta=O_f(1+d^{2\beta-2})\in L^{p_0}(B)\) by
\eqref{eq:frame-pde}. Dirichlet \(W^{2,p_0}\) regularity and
Schauder bootstrapping give smoothness on \(\overline B\).

\begin{proof}[Proof of Theorem~\ref{thm:open}]
Let \(A\) be the shortest rotation from \(U\) to \(U_f\), pointwise
on the closed ball. It is smooth for fixed smooth \(f\), and
\eqref{eq:weighted-harmonic} gives
\[
 \norm{A-\Id}_\infty+\norm{d\,\nabla A}_\infty\le C_U\epsilon .
\]
For \(v=Aw\), put \(e=w-U\). The convex-domain Hardy
inequality \(\norm{e/d}_2\le2\norm{\nabla e}_2\)~\cite{BrezisMarcus}
and orthogonality of \(A\) give
\[
 \big|\norm{\nabla(Ae)}_2-\norm{\nabla e}_2\big|
 \le\norm{(\nabla A)e}_2
 \le\norm{d\,\nabla A}_\infty\norm{e/d}_2
 \le C_U\epsilon\norm{\nabla e}_2 .
\]
Also \(d^2\big||\nabla U_f|^2-|\nabla U|^2\big|\le C_U\epsilon\)
by \eqref{eq:weighted-harmonic}. Consequently \eqref{eq:quadratic-energy} at the two harmonic maps
and \eqref{eq:length-invariance} give
\begin{equation}\label{eq:perturbed-cost}
 \left|
   \big(R_f(Aw)-E(U_f)\big)-\big(R_g(w)-E(U)\big)
 \right|\le C_U\epsilon\norm{\nabla(w-U)}_2^2 .
\end{equation}
Absorb the error in \eqref{eq:base-coercivity}. This gives
\eqref{eq:main-gap-ineq}, with constants for a fixed neighborhood.
The smooth map \(U_f\) has zero connection, and the relaxed minimum
equals \(m(f)\). To preserve the strict inequality, choose one \(w_*\in H^1_g\)
with \(E(w_*)<E(U)\). By \eqref{eq:length-invariance} the difference
on the left of \eqref{eq:perturbed-cost} equals the difference of the
Dirichlet energy gaps. Hence
\(E(Aw_*)<E(U_f)=m(f)\) when \(\epsilon\) is small enough.
\end{proof}

\begin{proof}[Proof of Corollary~\ref{cor:examples}]
Put \(P(w)=\prod_{j=1}^N(w-a_j)\) and choose \(b_0\) near \(a_1\)
with \(0<|P(b_0)|<(1-|b_0|)^N\). For \(F(w)=P(w)/(w-b_0)\) and
\(\eta\in\CC\), monicity gives
\[
 P(w)-\eta(w-b_0)=\prod_{j=1}^N(w-w_j),\qquad
 \min_j|w_j-b_0|\le |P(b_0)|^{1/N}<1-|b_0|.
\]
Thus \(F(D_1)=\CC\cup\{\infty\}\), with the pole at \(b_0\).
On the northern hemisphere every target value has a preimage of
nonzero local degree. This degree persists on a target neighborhood
under small uniform perturbations. A finite subcover gives stable
surjectivity. The extension \(U_\varepsilon\) gives degree zero.

The planar energy density is
\[
 e_\varepsilon(w)=
       \frac{8\varepsilon^2|F'(w)|^2}
            {(\varepsilon^2+|F(w)|^2)^2}.
\]
Using \(F/\varepsilon\) near each simple zero and \(1/F\) near the
pole gives
\[
 \int_{\CC}\frac{8\,\dd A(\xi)}{(1+|\xi|^2)^2}=8\pi,\qquad
 e_\varepsilon\,\dd A\rightharpoonup8\pi\sum_{j=1}^N\delta_{a_j}.
\]
Testing against \(w\mapsto\int_{-\sqrt{1-|w|^2}}^{\sqrt{1-|w|^2}}
\phi(w,z)\,\dd z\) yields \eqref{eq:chord-limit}. For \(\phi=1\),
\eqref{eq:base-coercivity} gives the limit of \(m(g_\varepsilon)\).

For the other infimum set \(c_\infty=\mathcal S(\infty)\).
Near each of the two lifts of a zero to the boundary sphere,
the horizontal projection is a smooth chart with uniformly
bounded inverse on a fixed neighborhood. If \(\rho\) is the
distance in that chart to the lift, the trace difference and
its tangential derivative satisfy respectively
\[
 |g_\varepsilon-c_\infty|\le C_F\frac{\varepsilon}{\rho+\varepsilon},
 \qquad
 |d g_\varepsilon|\le C_F\frac{\varepsilon}{(\rho+\varepsilon)^2}.
\]
Off these charts both are \(O_F(\varepsilon)\).
Decompose \(g_\varepsilon-c_\infty\) near each lift into smooth
dyadic pieces \(h_r\), \(r=2^j\varepsilon\lesssim1\), including the
inner disk at \(j=0\). The preceding estimates imply
\[
 \|h_r\|_2+r\|h_r\|_{H^1}\le C_F\varepsilon,\qquad
 \sum_r\|h_r\|_{H^{1/2}}\le C_F\sum_r\varepsilon r^{-1/2}
                           \le C_F\sqrt\varepsilon .
\]
Let \(v\) be the Euclidean harmonic extension of \(g_\varepsilon\).
The trace-preserving sphere projection used in
\eqref{eq:shell-energy} and the trace estimate give
\[
 m_{H^1}(g_\varepsilon)\le C E(v)
 \le C\|g_\varepsilon-c_\infty\|_{H^{1/2}}^2\le C_F\varepsilon .
\]
The conclusion follows from Theorem~\ref{thm:open} and stable
surjectivity.
\end{proof}

\section{Angular comparisons at different multiplicities}\label{sec:multiplicity}

For a graph trace \(f\) and a finite signed integer zero-current \(S\)
on \(\ssph\), assume \(\deg f+S(1)=0\). Write
\[
 b=E_{\ssph}(f)+8\pi\Mmass(S),\qquad
 \theta_h=\theta_1+i\theta_2 .
\]
Let \(\Hcal(f,S)\) be the infimum in \eqref{eq:angular-inf} with
the full boundary flux fixed.

\begin{theorem}\label{thm:multi}
For \(0<\varepsilon<1\) and an integer \(m\ge1\), let
\begin{equation}\label{eq:angulardata}
 f_\varepsilon(\theta)=\mathcal S(\varepsilon\theta_3/\theta_h),
 \qquad S_m=(m-1)(\delta_{e_3}-\delta_{-e_3}),
 \qquad b_{\varepsilon,m}
       =E_{\SSph^2}(f_\varepsilon)+8\pi\Mmass(S_m).
\end{equation}
There are constants \(c,C>0\) independent of \(\varepsilon\) such
that, for all sufficiently small \(\varepsilon\),
\begin{align}
 b_{\varepsilon,m}-16\pi m &\sim 8\pi\varepsilon^2, \label{eq:angularexcess}\\
 c\varepsilon^2\ \le\ b_{\varepsilon,m}-\Hcal(f_\varepsilon,S_m)
    &\le C\varepsilon^2\qquad (m\ge2), \label{eq:angularhigh}\\
 \frac{c\varepsilon^2}{\log(1/\varepsilon)}
  \ \le\ b_{\varepsilon,1}-\Hcal(f_\varepsilon,0)
    &=o(\varepsilon^2). \label{eq:angularone}
\end{align}
The lower estimates for the improvement are realized by competitors
with integer connections. The upper estimates hold even when the
fillings are allowed to use finite vector measures as connections.
\end{theorem}

In particular the ratio of the improvement to the excess tends to zero
at multiplicity one and stays bounded away from zero for \(m\ge2\).

\subsection{A crossing calculation for rational maps}

Let \(I\) be a bounded interval containing zero, and set
\(P(z)=c z^k\), \(k\ge1\), \(c\in\CC\setminus\{0\}\).
Choose a nonnegative \(\psi\in C^\infty_c(I)\) that is one near
zero, let \(H=h\psi^2\), and put
\[
 F_h(\zeta,z)=\frac{P(z)}{\zeta-H(z)/\zeta},\qquad
 F_0(\zeta,z)=\frac{P(z)}{\zeta}.
\]
When \(H=0\), the two-root representation of \(F_h\) includes
one marker at zero. With the same outer radius cutoff for
both maps, their leading logarithmic longitudinal costs
coincide. The quadratic rational family occurs in the
geometry of lump moduli spaces~\cite{LechtenfeldMaceda}. Here the
comparison is a longitudinal energy difference along a path whose
common residue vanishes at an interior height.

\begin{proposition}\label{prop:crossing}
Let \(\mathcal K_h(R)=\int_{D_R\times I}|\partial_z\mathcal S(F_h)|^2\).
For \(\sigma=1/(2k)\) set
\[
 A_k=\int_0^\infty\frac{t^{2k-2}}{(1+t^{2k})^2}\,\dd t,\qquad
 B_k=\int_{\CC}
  (|v|^{\sigma-1}-|v-1|^{\sigma-1})
  (|v|^{-2\sigma}-|v-1|^{-2\sigma})\,\dd A(v).
\]
Both constants are finite and strictly positive, and
\begin{equation}\label{eq:crossing}
 \lim_{R\to\infty}(\mathcal K_h(R)-\mathcal K_0(R))
  =-2k^2 |c|^{1/k} A_k B_k\,h^{1-\sigma}+O(h)
                  \qquad (h\downarrow0).
\end{equation}
The marker is stationary where it is present. The full area traces
remain continuous through both changes of degree and \(z=0\).
\end{proposition}

\begin{proof}
In \eqref{eq:complete-area} the two roots are those of
\[
 \zeta^2-\frac{P(z)}{y}\,\zeta-H(z)=0 .
\]
When \(H=0\) and \(P\ne0\), the roots are \(0\) and \(P/y\).
The root at zero contributes the stationary unit. At \(z=0\) the
two roots are \(\pm\sqrt h\) for every \(y\ne0\). Continuity of
the unordered roots gives the full trace on both sides of each
transition and of \(z=0\). Write \(g_H(\zeta)=\zeta-H/\zeta\).
The pointwise longitudinal density is
\begin{equation}\label{eq:crossing-density}
 4\,\frac{|P'g_H+PH'/\zeta|^2}{(|g_H|^2+|P|^2)^2}.
\end{equation}
First freeze \(H=h\) and integrate in \(z\) on the entire real line.
Writing \(s=|g_h|\), change variables by \(z=(s/|c|)^{1/k}t\) to obtain
\[
 \int_{\RR}\frac{4|P'|^2s^2}{(|P|^2+s^2)^2}\,\dd z
                   =8k^2 |c|^{1/k} A_k\,s^{-1/k}.
\]
On \(|\zeta|\le2\sqrt h\), both height integrals are integrable
at \(0,\pm\sqrt h\). Outside this disk,
\(\big||g_h|-|\zeta|\big|\le h/|\zeta|\) and \(|g_h|\asymp|\zeta|\).
The derivative bound \(2s/(|P|^2+s^2)^2\) for
\(s^2/(|P|^2+s^2)^2\) bounds the height integral of the absolute
difference by \(C h|\zeta|^{-2-1/k}\). Thus Fubini applies.

The remaining planar integral is
\(\int_{\CC} (|\zeta-h/\zeta|^{-1/k}-|\zeta|^{-1/k})\,\dd A\).
Set \(\zeta=\sqrt h\,u\), then \(v=u^2\), counting both
preimages. It equals
\[
 \frac{h^{1-\sigma}}2
  \int_{\CC}|v|^{\sigma-1}(|v-1|^{-2\sigma}-|v|^{-2\sigma})
             \,\dd A(v)
     =-\tfrac14 h^{1-\sigma}B_k .
\]
The last equality follows by averaging under \(v\mapsto1-v\).
Both factors in \(B_k\) have sign \(\operatorname{sgn}(|v-1|-|v|)\).
Their product is positive off the perpendicular bisector and bounded by
\[
 C\begin{cases}
 |v|^{-1-\sigma}+|v-1|^{-1-\sigma},& |v|\le2,\\
 |v|^{-3-\sigma},& |v|>2 .
 \end{cases}
\]
Hence \(0<B_k<\infty\).

On the complement of a fixed interval \(I_0\) where \(H=h\),
\(|P|\) is bounded below. Split at \(2\sqrt H\), using
\(1/(4|P|^2)\) on the inner disk and the derivative bound outside,
to obtain
\[
 \int_{\CC}
 \left|\frac{|g_H|^2}{(|P|^2+|g_H|^2)^2}
       -\frac{|\zeta|^2}{(|P|^2+|\zeta|^2)^2}\right|\dd A
                   \le C H/|P|^2 .
\]
The truncation error from this term is bounded by
\(Ch\int_{\RR\setminus I_0}|P'/P|^2\,\dd z=O(h)\).
On the transition set split at \(|\zeta|=H/2,2\), using
\(|g_H|\ge H/(2|\zeta|)\) in the innermost disk.
The mixed term and last square of \eqref{eq:crossing-density}
have spatial integrals bounded respectively by
\[
 C|H'|,\qquad C|H'|^2(1+\log^+(1/H)).
\]
Both vanish at \(H=0\). Since \(|H'|^2\le ChH\),
\[
 \int_{\{H>0\}}\big(|H'|+|H'|^2(1+\log^+(1/H))\big)\,\dd z
 \le Ch .
\]
This proves \eqref{eq:crossing}.
\end{proof}

\subsection{A family of exact spherical traces}

We give the full three-dimensional comparison for
Theorem~\ref{thm:multi}. Put
\[
 U_\varepsilon(w,z)=\mathcal S(\varepsilon z/w)
\]
and add \(m-1\) copies of the upward diameter. Its graph is
the radial extension of \(f_\varepsilon\), and the endpoint
flux agrees with \eqref{eq:angulardata}. Set
\[
 p_{\varepsilon,m}
   =2\left(\int_{\partial B} z f_\varepsilon^*\omega
                              +4\pi S_m(z)\right),\qquad
 q_\varepsilon=b_{\varepsilon,m}-p_{\varepsilon,m}.
\]
The horizontal slices are holomorphic and the connection points
upward. With \(4\pi S_m\) in the boundary functional,
\eqref{eq:vertical-calibration} gives
\(q_\varepsilon=\int_B |(U_\varepsilon)_z|^2\).
In the coordinates
\(\theta=(\sin s\cos\alpha,\sin s\sin\alpha,\pm\cos s)\),
\(0<s<\pi/2\), the target coordinate is
\(\pm\varepsilon\cot s\,e^{-i\alpha}\).
The source orientation is \(\pm\sin s\,\dd s\wedge\dd\alpha\),
so the two hemispheres give signed areas \(4\pi\) and \(-4\pi\),
respectively. For fixed \(s_0>0\) the absolute area on \(s\ge s_0\)
is \(O_{s_0}(\varepsilon^2)\), so each signed area concentrates
at its pole as \(\varepsilon\downarrow0\).
The difference of the absolute principal stretches has magnitude
\(2\varepsilon/((1+\cos s)(1+\varepsilon^2\cot^2s))\).
Squaring this difference and integrating gives
\[
 b_{\varepsilon,m}-16\pi m
 =16\pi\varepsilon^2
      \int_0^{\pi/2}
        \frac{\sin s}{(1+\cos s)^2(1+\varepsilon^2\cot^2s)^2}
                    \,\dd s
 \sim 8\pi\varepsilon^2 .
\]
The smoothness of \(f_\varepsilon\) at its poles follows by
using the reciprocal target coordinate.

Set \(r=|w|,\ l=\sqrt{1-r^2},\ a=\varepsilon/r\).
Cauchy--Schwarz on each chord of an admissible filling \(v\) gives
\[
 \int_{-l}^l|v_z|^2\,\dd z
 \ge \frac{|U_\varepsilon(w,l)-U_\varepsilon(w,-l)|^2}{2l}
 =\frac{8la^2}{(1+a^2l^2)^2}=:Q(r).
\]
For the cone, direct integration when \(a>1\) and Taylor expansion
when \(a\le1\) give
\[
 0\le\int_{-l}^l\frac{4a^2\,\dd z}{(1+a^2z^2)^2}-Q(r)
 \le C\begin{cases}a,&r<\varepsilon,\\ a^4,&r\ge\varepsilon.\end{cases}
\]
The error integrates to \(O(\varepsilon^2)\), while
\[
 2\pi\int_0^1 Q(r)r\,\dd r
 =16\pi\varepsilon^2\int_\varepsilon^1\sqrt{1-r^2}\,\frac{\dd r}{r}
    +O(\varepsilon^2).
\]
The calibration now yields
\begin{equation}\label{eq:angular-common}
 q_\varepsilon=16\pi\varepsilon^2\log(1/\varepsilon)
                         +O(\varepsilon^2),\qquad
 0\le b_{\varepsilon,m}-\Hcal(f_\varepsilon,S_m)
                         \le C\varepsilon^2 .
\end{equation}

\subsection{The two-pole filling for higher multiplicity}

Apply Proposition~\ref{prop:crossing} with \(k=1,\ P(z)=z\) and
\(\psi=1\) near zero, positive on one interval and supported in
\((-1/4,1/4)\). Fix \(h>0\) small enough for \eqref{eq:crossing}
to be negative. For \(0<d<1/4\) take a smooth radial cutoff
\({\bf1}_{D_{d/2}}\le\chi\le{\bf1}_{D_d}\). Put
\[
 \zeta=w/\varepsilon,\qquad
 V_\varepsilon=\mathcal S\big(F_0+\chi(w)(F_h-F_0)\big).
\]
On \(A=\{d/2<|w|<d\}\) the shared residue is \(\varepsilon z\) and
\[
 F_h-F_0=\frac{zH}{\zeta(\zeta^2-H)},\qquad
 \|F_h-F_0\|_{C^1(A\times\operatorname{supp}\psi)}
 \le C_{d,h}\varepsilon^3 .
\]
Thus the cutoff costs \(O_{d,h}(\varepsilon^6)\) in transverse defect
and \(O_{d,h}(\varepsilon^4)\) in longitudinal energy. Outside the
slab \(V_\varepsilon=U_\varepsilon\), so
\[
 \lim_{\varepsilon\downarrow0}\varepsilon^{-2}\!
 \int_B\big(|\partial_z V_\varepsilon|^2-|\partial_z U_\varepsilon|^2\big)
 =\lim_{R\to\infty}(\mathcal K_h(R)-\mathcal K_0(R))<0 .
\]

Write \((a,b)=\{H>0\}\). The new connection on the diameter
has upward multiplicity \(m-1-{\bf1}_{(a,b)}\).
By \eqref{eq:complete-area}, the upward graph flux through a
horizontal slice gains \(4\pi\delta_0\) at \(a\) and loses it at \(b\).
For a test \(\phi\), the graph flux across these two interfaces
therefore contributes \(4\pi(\phi(0,b)-\phi(0,a))\). Removing one
upward segment over \((a,b)\) cancels it. At \(z=0\) the
two one-sided graph fluxes of the trial map both tend to
\(4\pi(\delta_{\varepsilon\sqrt h}+\delta_{-\varepsilon\sqrt h})\)
near the axis. The cap interpolation has an exact area form and the
same boundary trace. Thus \(V_\varepsilon\in H^1\), and the pair
preserves the full flux.
All remaining markers point vertically upward, so their oriented
cost is zero. By \eqref{eq:vertical-calibration},
\[
 \Hcal(f_\varepsilon,S_m)
 \le p_{\varepsilon,m}+q_\varepsilon-c\varepsilon^2
 = b_{\varepsilon,m}-c\varepsilon^2
\]
for small \(\varepsilon\), proving the lower bound in \eqref{eq:angularhigh}.

\subsection{The obstruction at multiplicity one}

Choose a sequence \(\varepsilon_i\downarrow0\) and admissible
pairs \((v_i,J_i)\) for \(m=1\) within \(o(\varepsilon_i^2)\)
of the filling infimum, of cost at most the cone.
The cone itself can be used if needed to ensure this last
condition. In horizontal coordinates \(\xi=w/\varepsilon_i\)
their domains are \(|z|<l_i(\xi)=(1-\varepsilon_i^2|\xi|^2)^{1/2}\).
Write \(V_i(\xi,z)=v_i(\varepsilon_i\xi,z)\),
\(U(\xi,z)=\mathcal S(z/\xi)\), and let
\[
 A_i(\xi)=\frac{U(\xi,l_i)-U(\xi,-l_i)}{2l_i},\qquad
 \Jcal_i(V)=\int_{|z|<l_i(\xi)}|V_z-A_i(\xi)|^2\,\dd A(\xi)\dd z .
\]
On almost every chord the two maps have the same endpoints.
Orthogonal subtraction of the constant mean velocity on
each chord, followed by the calibration, gives
\begin{equation}\label{eq:one-compact}
 0\le \frac{b_{\varepsilon_i,1}-E(v_i)-8\pi\Mmass(J_i)}
               {\varepsilon_i^2}
      \le\Jcal_i(U)-\Jcal_i(V_i).
\end{equation}
Here \(\Jcal_i(U)\to\Jcal(U)<\infty\), with \(\Jcal\)
defined on \(\CC\times(-1,1)\) and \(A_i\) replaced by
\(A(\xi)=(U(\xi,1)-U(\xi,-1))/2\). The dominance after chord
integration is \(C/|\xi|\) on \(|\xi|<1\) and \(C/|\xi|^4\)
on \(|\xi|\ge1\), from the chord calculation above.

On \(D_R\times(-1,1)\), put \(W_i(\xi,t)=V_i(\xi,l_i(\xi)t)\).
Since \(l_i\to1\) in \(C^1(D_R)\), \eqref{eq:one-compact} gives
\[
 \|\partial_tW_i\|_2^2\le C_R(1+\Jcal_i(V_i)),\qquad
 \|\nabla_\xi W_i\|_2^2\le C_R(E(v_i)+\|\partial_t W_i\|_2^2).
\]
By Rellich compactness, trace continuity and exhaustion,
\[
 \begin{gathered}
 W_i\rightharpoonup V\ \text{in }H^1,\qquad W_i\to V\ \text{in }L^2
     \quad\text{on each fixed cylinder},\\
 V(\xi,\pm1)=U(\xi,\pm1),\qquad
 \Jcal(V)\le\liminf_i\Jcal_i(V_i).
 \end{gathered}
\]
The transverse defect has squared norm at most \(q_{\varepsilon_i}\)
in the rescaled coordinates before the change in height. The change
adds \(o_R(1)\) to its norm. Hence
\(\partial_1 V+V\times\partial_2 V=0\) almost everywhere.

We bound the slice degree without assuming any symmetry of
the competitors. For a nonnegative smooth \(\phi(z)\), take
\(\Xi'=\phi\) in the full trace condition. Since
\(0\le\mm_i-2\Pcal_{i,3}\) and its total mass is at most
\(q_{\varepsilon_i}\), it follows that
\[
 \int\phi(z)\,\dd\mm_i
  = 2\int_{\partial B}\Xi\, f_{\varepsilon_i}^*\omega+o(1)
       \longrightarrow 8\pi\int_{-1}^{1}\phi(z)\,\dd z .
\]
Here the limits of the two signed hemisphere areas give
\(f_{\varepsilon_i}^*\omega\rightharpoonup4\pi(\delta_{e_3}-\delta_{-e_3})\).
On each fixed \(D_R\), the weight \(l_i(\xi)\phi(l_i(\xi)t)\)
converges uniformly to \(\phi(t)\). The horizontal gradient in the
new variables differs from the rescaled horizontal gradient by
\(l_i^{-1}t\,\partial_t W_i\otimes\nabla_\xi l_i\), which tends to zero
in \(L^2\) there. Lower semicontinuity, followed by \(R\uparrow\infty\),
gives
\[
 \int_{-1}^1\phi(z)\int_{\CC}|\nabla_\xi V|^2\,\dd A\,\dd z
 \le 8\pi\int_{-1}^1\phi(z)\,\dd z .
\]
Almost every slice has energy at most \(8\pi\) and extends in \(H^1\)
through infinity by the zero \(W^{1,2}\) capacity of a point.
The first-order equation gives
\[
 V\times\partial_1 V=\partial_2 V,\qquad
 V\times\partial_2 V=-\partial_1 V,\qquad
 \Div_\xi(V\times\nabla_\xi V)=0 .
\]
The conservation law gives weak harmonicity, hence
smoothness by H\'elein~\cite{Helein}. A nonconstant slice is
holomorphic with energy \(8\pi\deg V(\cdot,z)\), so its degree is one.

The \(L^2\) antiderivative bound in height gives for almost
every \(z\)
\[
 \int_{\CC}|V(\xi,z)-B(\xi,z)|^2\,\dd A
                      \le 2\Jcal(V),\qquad
 B(\xi,z)=\tfrac12\big(U(\xi,1)+U(\xi,-1)\big)+z A(\xi).
\]
This follows first on bounded disks, then by exhaustion.
The horizontal leading term of \(B\) at infinity is
\(2z/\xi\), and its vertical component tends to one.
A constant term or a nonzero difference in the \(1/\xi\)
coefficient is incompatible with this \(L^2\) bound. Consequently,
for almost every \(z\ne0\),
\[
                   V(\xi,z)=\mathcal S\big(z/(\xi-b(z))\big)
\]
for a finite \(b(z)\).
On any closed height interval away from zero, the centers
are essentially bounded. Otherwise the maps tend on compact
sets to the north pole along a sequence of heights with a
nonzero limit, contradicting the \(L^2\) bound by Fatou.
The formula
\[
 \overline{b(z)}=-\frac{z}{|D_1|}\int_{D_1}
       \frac{V^1+iV^2}{1-V^3}\,\dd A
\]
gives \(H^1_{\rm loc}\) regularity in those intervals, where
\(1-V^3\) is bounded from below on \(D_1\).
The vertical density is
\(4|\xi-b+z b'|^2/(|\xi-b|^2+z^2)^2\).
On the disk with center \(b\) and radius \(|z|\), the mixed
term has zero angular integral and the translation term is
\(2\pi|b'|^2\). Since \(A\) is bounded and
\(\Jcal(V)<\infty\), this proves \(b'\in L^2\) on the two
open half-intervals, and the centers remain uniformly bounded
there. Let \(M\) be a common bound.

On \(D_R\) subtract the chord mean for both \(V\) and \(U\).
The cross term cancels because of their common end traces.
For each \(z\ne0\) the disk with center \(b(z)\) and radius
\(R-M\) is contained in \(D_R\). The residue contribution
there is the conical vertical energy on \(D_{R-M}\), and
the translation contribution is nonnegative by angular
integration. Therefore
\[
 \int_{D_R\times(-1,1)}\!\!\!
       \big(|V_z-A|^2-|U_z-A|^2\big)
      \ge -\int_{(D_R\setminus D_{R-M})\times(-1,1)} |U_z|^2
      \ge -CM/R .
\]
Let \(R\to\infty\) to obtain \(\Jcal(V)\ge\Jcal(U)\).
Lower semicontinuity and \eqref{eq:one-compact} then give
\[
  \limsup_{i\to\infty}
  \frac{b_{\varepsilon_i,1}-E(v_i)-8\pi\Mmass(J_i)}
       {\varepsilon_i^2}=0
\]
along the extracted subsequence. The argument applies to a
subsequence realizing any positive limit superior of the scaled
improvement. Hence the improvement is \(o(\varepsilon^2)\)
for all \(\varepsilon\downarrow0\).

Finally consider the smooth competitor
\[
 V_{\varepsilon,h}(w,z)=
       \mathcal S\big(\varepsilon(z+i h\psi(z)\chi(r))/w\big)
\]
with cutoffs equal to one near the origin and supported in
\(|z|,r<1/2\). The reciprocal chart on the axis proves
smoothness there, since \(z+i h\psi(z)\) does not vanish for
real \(z\). There is no extra connection. On the inner disk
of radius \(s_0\) on which \(\chi=1\), put
\(p=z+i h\psi(z)\). Direct radial integration gives the
vertical energy at height \(z\) as
\[
 8\pi\varepsilon^2|p'|^2
 \left(\log\frac{\sqrt{s_0^2+\varepsilon^2|p|^2}}{\varepsilon|p|}
       +\frac{\varepsilon^2|p|^2}{2(s_0^2+\varepsilon^2|p|^2)}
       -\frac12\right).
\]
Put \(L=\log(1/\varepsilon)\). On the plateau \(|z|\le c\),
\[
 \int_{-c}^{c}\log(1+h^2/z^2)\,\dd z
 =2c\log(1+h^2/c^2)+4h\arctan(c/h)=2\pi h+O_c(h^2).
\]
On \(\spt\psi'\), \(|p'|^2-1=h^2|\psi'|^2\) and \(|z|\) is bounded
below. On the fixed cutoff annulus the transverse defect is
\(O(\varepsilon h)\) and the vertical energy changes by
\(O(\varepsilon^2h^2)\). Consequently
\[
 E(V_{\varepsilon,h})-b_{\varepsilon,1}
 \le\varepsilon^2\big(-8\pi^2h+Ch^2(1+L)\big).
\]
Taking \(h=c_0/L\) with \(c_0>0\) sufficiently small proves
\eqref{eq:angularone} and completes the proof of
Theorem~\ref{thm:multi}.\hfill\(\square\)

\section*{Acknowledgements}
\begingroup
\raggedright
\noindent\hspace*{2em}Wenming Zou is supported by National Key R\&D
Program of China (Grant~2023YFA1010001) and National Natural Science
Foundation of China (No.~12571123 and No.~12671139).\par
\endgroup

\section*{Data Availability}
\noindent\hspace*{2em}No data was used for the research described in
this paper.

\section*{Statements and Declarations}
\noindent\textbf{Conflict of interest.} On behalf of all authors, the
corresponding author states that there is no conflict of interest.

\smallskip
\noindent\textbf{Generative AI disclosure.}
ChatGPT was used in discussing research, examining
proofs and references, and drafting the manuscript. The authors cautiously referenced the AI-generated materials, independently wrote the manuscript, and revised it repeatedly.
The authors are responsible for the verification of all arguments,
references and statements in the manuscript.

\end{document}